\pdfoutput=1
\documentclass{article}

\usepackage{iclr2027_conference,times}
\iclrfinalcopy
\newcommand{\preprintheader}{Accepted at ICLR 2027}

\usepackage[utf8]{inputenc}
\usepackage[T1]{fontenc}
\usepackage{hyperref}
\usepackage{url}
\providecommand{\doi}[1]{}\renewcommand{\doi}[1]{doi: \href{https://doi.org/#1}{\nolinkurl{#1}}}
\usepackage{booktabs}
\usepackage{amsmath,amssymb,amsthm,bm,mathtools}
\usepackage{amsfonts}
\usepackage{nicefrac}
\usepackage{microtype}
\usepackage{xcolor}
\usepackage{subcaption}
\usepackage{algorithm}
\usepackage[noend]{algorithmic}

\newtheorem{theorem}{Theorem}
\newtheorem{lemma}{Lemma}
\newtheorem{proposition}{Proposition}
\newtheorem{corollary}{Corollary}
\theoremstyle{definition}

\newtheorem{assumption}{Assumption}
\newtheorem{remark}{Remark}

\title{PAPF: Phase-Aware Polynomial Filtering for Fixed-Point Acceleration}

\author{%
  Shixin Zheng$^{1,*}$ \quad Ling Liang$^{2,*}$ \quad Haizhao Yang$^{1,\dagger}$ \\
  $^{1}$Department of Mathematics, University of Maryland, College Park\\
  $^{2}$Department of Mathematics, University of Tennessee, Knoxville\\
  \texttt{siuzheng@umd.edu}, \texttt{liang.ling@u.nus.edu}, \texttt{hzyang@umd.edu}\\
  $^{*}$Equal contribution. \quad $^{\dagger}$Corresponding author.
}

\begin{document}
\maketitle
\ifdefined\preprintheader\lhead{\preprintheader}\fi

\begin{abstract}
We study phase-aware polynomial filtering (PAPF), a simple method for accelerating fixed-point iterations by exploiting the phases of local Jacobian eigenvalues. PAPF applies the degree-two filter $S_\alpha=\alpha I+(1-\alpha)T^2$, with $\alpha\in(0,1)$, using two evaluations of the original operator per iteration; for a deterministic map it is the Lookahead update with two inner steps. For firmly nonexpansive operators with a nonempty fixed-point set, the filter preserves averagedness and fixed points, guaranteeing global convergence for every fixed mixing parameter. Beyond this setting, the improvement of the local convergence factor over the equal-cost baseline $T^2$ is governed by a criterion known from the analysis of Lookahead: for a differentiable map with Jacobian $G=J_T(z^\star)$ and spectral radius $\rho\in(0,1)$, an improvement is possible if and only if every dominant eigenvalue $\rho e^{i\theta_j}$ satisfies $\cos(2\theta_j)<\rho^2$. We show that for firmly nonexpansive operators this limits the asymptotic speedup in operator evaluations to less than $3/2$, compare the filter with relaxed Krasnosel'skii--Mann iteration at equal cost, and formulate parameter selection for the full spectrum as a one-dimensional convex problem. When the spectrum is unavailable, the parameter is selected from residuals alone, by a search over short residual probes or, with no additional operator evaluations, by re-estimating it in every step from the residuals of three consecutive steps. We apply the framework to primal–dual hybrid gradient iterations for quadratically regularized optimal transport and to the power method for nonsymmetric eigenvalue problems. Experiments on these applications and synthetic operators demonstrate reductions in operator evaluations in favorable spectral regimes and support the predicted dependence of acceleration on eigenvalue phase.
\end{abstract}

\section{Introduction}
Fixed-point iterations of firmly nonexpansive (FNE) operators are a foundational building block of modern optimization and machine learning: proximal point~\citep{rockafellar1976monotone}, Douglas--Rachford (DR) splitting~\citep{lions1979splitting}, ADMM~\citep{boyd2011distributed}, and the primal--dual hybrid gradient (PDHG) method~\citep{chambolle2011first} power optimal transport~\citep{PeyreCuturi2019} and image recovery~\citep{combettes2007proximal}, and they converge under remarkably mild assumptions~\citep{bauschke2011convex,ryu2016primer}.
Their local behavior is another story: residual trajectories often decay slowly and non-monotonically.

This behavior has a structural origin: when $T$ is FNE and differentiable at a fixed point~$z^\star$, the Jacobian $G=J_T(z^\star)$ has all eigenvalues in the \emph{FNE disk} $\{\lambda:|\lambda-\tfrac12|\le\tfrac12\}$~\citep[see Section~\ref{sec:prelim};][]{bauschke2011convex}, which contains complex conjugate pairs; when the dominant eigenvalue is such a pair, the local iteration rotates while it contracts, and measured residuals can oscillate when the geometry is nonnormal, the norm is not adapted to the rotation, or several modes superpose. The same disk limits how far the nonnegative degree-2 filters studied here can help (Proposition~\ref{prop:fne-cap}).

The minimal-degree filter for such modes is $\mathsf S_\alpha = \alpha I+(1-\alpha)T^2$, which for a deterministic map is the Lookahead update of \citet{zhang2019lookahead} with two inner steps and slow step $1-\alpha$. When it strictly accelerates beyond the equal-cost baseline $T^2$ is known: for any differentiable map with $\rho(J_T(z^\star))<1$, $\mathsf S_\alpha$ beats $T^2$ for some $\alpha\in(0,1)$ iff every dominant Jacobian eigenvalue $\rho\,e^{i\theta_j}$ satisfies $\cos(2\theta_j) < \rho^2$, the two-step case of the spectral-contraction criterion that \citet{ha2022convergence} proved for Lookahead in smooth games (Theorem~\ref{thm:ns}). What this criterion implies for the fixed-point maps of optimization, which are typically nonexpansive, is the subject of this paper.
When $T$ is FNE the filter also preserves averagedness and global convergence, but the FNE disk caps its asymptotic $T$-call speedup at $B(\rho)<3/2$ ($\to9/8$ as $\rho\to1$; Proposition~\ref{prop:fne-cap}), so the large accelerations arise for convergent maps whose dominant modes lie outside the disk.
On a nonsymmetric power-method instance ($\theta=\pi/3$, $\rho=0.99$) the best fixed $\alpha$ needs $30\times$ fewer $T$-calls than $T^2$ and a rule that sets the parameter from residuals alone (Section~\ref{sec:adaptive}) $25\times$ fewer; no-extrapolation PDHG instances for optimal transport yield savings of $1.2$--$1.9\times$, while on the FNE Chambolle--Pock map the best filter degenerates to $T^2$, as Theorem~\ref{thm:ns} and the cap predict; that extrapolated map remains the faster OT iteration, and OT serves here as a controlled test of the theory, not as a solver comparison.

\paragraph{Related work} (extended discussion in App.~\ref{app:related}).
Lookahead~\citep{zhang2019lookahead} interpolates between the current iterate and the result of $k$ steps of a base optimizer; \citet{ha2022convergence} characterize through the Jacobian spectrum when it stabilizes or accelerates a differentiable dynamics (their Proposition~1; Theorem~\ref{thm:ns} is its case $k=2$), \citet{pethick2023stable} relate it to KM iterations, and \citet{sanyal2026frequency} tune it from Jacobian eigenvalues (App.~\ref{app:related}).
Two-stage KM constructions, from the Ishikawa scheme~\citep{ishikawa1974fixed} to two-evaluation KM with adaptive momentum (TKMA;~\citealp{He2025}), and inertial or perturbed KM~\citep{cortild2025km} converge under method-specific conditions but do not characterize when a static blend of $T$ and $T^2$ beats $T^2$. Nesterov/FISTA~\citep{nesterov1983,beck2009fista}, inertial methods for monotone inclusions~\citep{alvarez2001inertial}, Halpern acceleration~\citep{park2022halpern}, and Anderson acceleration~\citep{anderson1965iterative,walker2011anderson,toth2015convergence} target objective gaps, global residual complexity, or local $R$-linear rates under their own assumptions. Classical Chebyshev constructions~\citep{golub1961chebyshev,varga1962matrix,daspremont2021acceleration} exploit real spectral intervals, whereas polynomial and Krylov methods also treat complex spectra and nonsymmetric systems~\citep{saad2011eigenvalue,saad1986gmres}, Chebyshev over-relaxation factors have been applied to nonlinear fixed-point maps with real Jacobian spectra~\citep{wadayama2021chebyshev}, and regularized nonlinear acceleration to nonsymmetric primal--dual iterations~\citep{bollapragada2019nonlinear}; none of these studies the stationary blend of $T$ and $T^2$ (App.~\ref{app:related}). Linear convergence of splitting methods under error bounds or partial smoothness~\citep{liang2017local,davis2017faster,boley2013local} does not by itself give the differentiability we assume; adaptive stepsize rules~\citep{malitsky2018primal,fercoq2024monitoring} change the operator, whereas PAPF tunes a filter coefficient that preserves fixed points and averagedness.

\subsection{Contributions}
The filter is a KM relaxation of $T^2$, equivalently Lookahead with $k=2$; our contribution is neither a new acceleration principle nor the improvement criterion (Theorem~\ref{thm:ns}, due to \citealp{ha2022convergence}) but an account of what this minimal nonnegative family can and cannot do for nonexpansive fixed-point maps, where it stands against relaxed KM, and how far its parameter can be chosen from residuals.
\begin{enumerate}
\item \textbf{What FNE allows.} By the known criterion (Theorem~\ref{thm:ns}; \citealp{ha2022convergence}), $\mathsf S_\alpha$ improves the linearized factor over the equal-cost baseline $T^2$ iff every dominant Jacobian eigenvalue $\rho\,e^{i\theta_j}$ satisfies $\cos(2\theta_j)<\rho^2$; the optimum over a full spectrum is a one-dimensional convex problem (strongly convex after squaring) with a unique minimizer in $[0,\rho^2/(1+\rho^2)]$ (Corollary~\ref{cor:optimal}, Lemma~\ref{lem:search-interval}). For FNE $T$ the filter is averaged for every $\alpha\in(0,1)$ by standard KM calculus (Theorem~\ref{thm:global}) but, as we show, capped at the per-step factor ratio $q/\rho^2\ge2\rho/\sqrt{1+3\rho^2}$, i.e., at $B(\rho)<3/2$ in asymptotic $T$-calls (Proposition~\ref{prop:fne-cap}); the bound is sharp and holds for every convex degree-two filter.

\item \textbf{The equal-cost degree-2 family.} Compared mode by mode with convex relaxed KM ($\beta\in[0,1)$; Lookahead with $k=1$), the degree-1 member of the convex family $\{aI+bT+cT^2:\,a,b,c\ge0,\ a+b+c=1\}$, PAPF is never worse for a dominant pair in the right half-plane and wins up to a crossover angle tending to $\arccos(-1/3)\approx109.5^\circ$, beyond which relaxed KM wins (Proposition~\ref{prop:km}; the full-spectrum winner can differ, Remark~\ref{rem:permode-vs-full}).

\item \textbf{Residual-only parameter selection.} A rule without search or tunable constant sets $\alpha_k$ in every step from the residuals of three consecutive steps, at no additional $T$-call (Section~\ref{sec:adaptive}). It converges globally for FNE $T$ and locally under Assumption~\ref{assump:local}; for an affine map it returns the optimum of Lemma~\ref{lem:single-mode} when one conjugate pair carries the residual ($0$ if the pair violates the criterion) and $0$ when the Jacobian is symmetric (Proposition~\ref{prop:residual-rule}). It has no acceleration guarantee; in $484$ runs it never needed more than $1.63\%$ more $T$-calls than $T^2$ ($12.2\%$ in stress tests). A golden-section search over residual probes serves as a baseline, with a consistency result for locally affine maps (a smooth nonlinear map misleads it, Remark~\ref{rem:nonlinear-counterexample}), a finite-window bound, and two documented failure modes (Propositions~\ref{prop:ratio-consistency} and~\ref{prop:finite-window}, Remark~\ref{rem:acceptance-failure}).

\item \textbf{Applications and experiments.} We instantiate the filter for PDHG on quadratically regularized optimal transport with explicit stepsizes (Theorem~\ref{thm:quad-ot-explicit}) and for the power method on nonsymmetric matrices (Theorem~\ref{thm:pm-papf}). On nine instances PAPF is compared per $T$-call with $T^2$, tuned relaxed KM, and (on subsets) TKMA, Anderson, Halpern, inertial, and GMRES, with matched-accuracy, equal-budget, and repeated-initialization controls; a boundary sweep confirms the criterion's sharpness in both directions.
\end{enumerate}

\begin{figure*}[t]
  \centering  \includegraphics[width=\textwidth]{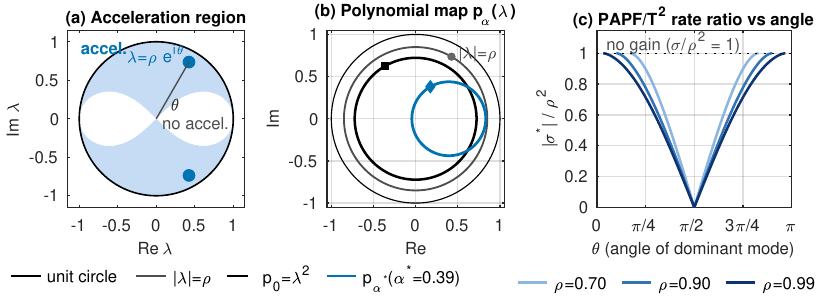}
  \caption{\textbf{Theory of phase-aware polynomial filtering.}
    (a)~The PAPF acceleration region $\cos(2\theta)<\rho^2$ (shaded) for a dominant eigenvalue $\lambda=\rho\,e^{i\theta}$, together with the FNE disk: FNE maps are confined to the disk, where the region is thin (Proposition~\ref{prop:fne-cap}); the large gains lie outside it.
    (b)~$p_\alpha$ maps the circle $|\lambda|=\rho$ to the circle of radius $(1-\alpha)\rho^2$ centered at~$\alpha$ (the rotate-and-pull picture of \citealp{ha2022convergence}, Fig.~1, for $k=2$) (solid blue, $\alpha=\alpha^\star$; thick black: the $T^2$ image, radius $\rho^2$): squaring doubles the phase and the convex combination with~$1$ shifts the image toward the real axis, so it lies outside the black circle near the positive real axis and inside it near $\pm\pi/2$, where the phase-doubled mode is nearly canceled.
    (c)~Per-step factor ratio $|\sigma^\star|/\rho^2$ (lower is better) vs.\ angle~$\theta$ for $\rho\in\{0.7,0.9,0.99\}$: the ratio decreases toward $\theta=\pi/2$ and tends to $|\cos\theta|$ as $\rho\to 1$ (Corollary~\ref{cor:asymptotic}); the corresponding asymptotic $T$-call speedup is $\log|\sigma^\star|/\log\rho^2$.}
  \label{fig:theory}
\end{figure*}

\section{Preliminaries and the PAPF Iteration}
\label{sec:prelim}

An operator $T:\mathbb{R}^d\to\mathbb{R}^d$ is \emph{nonexpansive} (NE) if $\|Tz - Tw\| \leq \|z - w\|$ for all $z,w$; \emph{firmly nonexpansive} (FNE) if
$\|Tz-Tw\|^2\le \langle z-w,\,Tz-Tw\rangle$ for all $z,w$; and $\kappa$-\emph{averaged} ($\kappa\in(0,1)$) if $T=(1-\kappa)I+\kappa R$ with an NE~$R$.
FNE is equivalent to $\tfrac12$-averagedness, which in turn is equivalent to the reflector $2T-I$ being NE~\citep{bauschke2011convex}.
We write $\operatorname{Fix}T=\{z:Tz=z\}$, $\rho(\cdot)$ for spectral radius, and $J_T(z)$ for the Jacobian of~$T$ at~$z$.
All of these notions may be taken with respect to any inner product on $\mathbb R^d$. For primal--dual splitting maps such as PDHG, FNE holds---when it holds at all---in a preconditioned inner product: the extrapolated Chambolle--Pock map is the resolvent of a maximally monotone operator in such a metric~\citep{chambolle2011first,he2012convergence} (Section~\ref{sec:exp-pdhg}). The eigenvalues of $J_T(z^\star)$ do not depend on the inner product, so the FNE-disk constraint below is a metric-independent \emph{necessary} condition; the no-extrapolation PDHG map used in Section~\ref{sec:experiments} violates it: it converges there but is not FNE in any metric.

\paragraph{Calculus of averaged operators.}
If $T_1$ is $\kappa_1$-averaged and $T_2$ is $\kappa_2$-averaged, then $T_1\circ T_2$ is $\kappa$-averaged with $\kappa=(\kappa_1{+}\kappa_2{-}2\kappa_1\kappa_2)/(1{-}\kappa_1\kappa_2)$~\citep{combettes2015compositions}, and convex combinations $\sum_i\omega_iT_i$ are $\sum_i\omega_i\kappa_i$-averaged. Hence $T^2$ is $\tfrac23$-averaged for FNE~$T$ and, treating $I$ as $0$-averaged, $\mathsf S_\alpha=\alpha I+(1-\alpha)T^2$ is $\tfrac{2(1-\alpha)}{3}$-averaged for $\alpha\in(0,1)$.

\paragraph{Global convergence (KM theory).}
If $T$ is averaged with $\operatorname{Fix}T\neq\emptyset$, the Picard iteration is Fej\'er-monotone w.r.t.\ $\operatorname{Fix}T$ and asymptotically regular, and Opial's lemma yields convergence to a point of $\operatorname{Fix}T$~\citep{opial1967weak,bauschke2011convex}.

\begin{assumption}[Local regularity and linearization]
\label{assump:local}
There exists $z^\star\in\operatorname{Fix}T$ and a neighborhood $U$ such that $T$ is Fr\'echet differentiable on $U$ with Jacobian $G=J_T(z^\star)$ satisfying $\rho(G)<1$.
\end{assumption}

Under Assumption~\ref{assump:local}, the Picard iteration is locally $R$-linearly convergent at rate $\rho(G)+\varepsilon$ for any $\varepsilon>0$ (\citealp{ortega1970iterative}; see also \citealp{kelley1995iterative}).

\paragraph{FNE disk.}
If $T$ is FNE with respect to some inner product $\langle\cdot,\cdot\rangle_M$ and differentiable at $z^\star$, every eigenvalue of $G=J_T(z^\star)$ lies in the closed disk $\{\lambda\in\mathbb{C}:|\lambda-\tfrac12|\le\tfrac12\}$ (write $T=\tfrac12(I+R)$ with $R$ nonexpansive in $\|\cdot\|_M$; then $G=\tfrac12(I+J_R(z^\star))$ with $\|J_R(z^\star)\|_M\le 1$).
In polar form, $\lambda=re^{i\theta}$ lies in the disk iff $r\le\cos\theta$; in particular $\operatorname{Re}(\lambda)\in[0,1]$, and (since $G$ is real) non-real eigenvalues come in conjugate pairs: complex modes are compatible with firm nonexpansiveness, and Proposition~\ref{prop:fne-cap} shows why the nonnegative PAPF family cannot remove them cheaply.

\paragraph{The PAPF iteration.}
Given a fixed-point map $T$, choose a mixing parameter $\alpha\in(0,1)$ and iterate
\begin{equation}\label{alg:papf}
z^{k+1} \;=\; \mathsf S_{\alpha}(z^k)
\;=\; \alpha\, z^k + (1-\alpha)\, T\!\big( T(z^k)\big),
\qquad\text{stopping when } \|T(z^k)-z^k\|\le\varepsilon .
\end{equation}
Each step costs two evaluations of $T$ ($T$-calls), and $T(z^k)$ yields the residual for free.
The parameter~$\alpha$ is set from the Jacobian spectrum (Section~\ref{subsec:optimal-params}) or, if it is unknown, from residuals (Section~\ref{sec:adaptive}).

\begin{proposition}[Averagedness and fixed points]
\label{prop:averaged}
Let $T$ be FNE. Then $T^2$ is averaged, and for any $\alpha\in(0,1)$ the map $\mathsf S_\alpha=\alpha I+(1-\alpha)T^2$ is averaged with $\operatorname{Fix}\mathsf S_\alpha=\operatorname{Fix}T$.
\end{proposition}

\begin{theorem}[Global convergence]
\label{thm:global}
Let $T$ be FNE with $\operatorname{Fix}T\neq\emptyset$, and let $\alpha\in(0,1)$.
Then the sequence generated by~\eqref{alg:papf} converges to some $z^\star\in\operatorname{Fix}T$.
\end{theorem}

By Proposition~\ref{prop:averaged} this is a KM iteration of an averaged map with $\operatorname{Fix}\mathsf S_\alpha=\operatorname{Fix}T$~\citep{bauschke2011convex,combettes2021fixed}. Under Assumption~\ref{assump:local} this limit is $z^\star$ (App.~\ref{app:proofs}); the local results apply once iterates enter $U$. We restrict the analysis to $\alpha\in[0,1)$ (Remark~\ref{rem:cap-scope}).

\section{Local Rate Analysis}
\label{sec:local-rate}

Let $z^\star\in\operatorname{Fix}T$ and suppose Assumption~\ref{assump:local} holds with Jacobian $G=J_T(z^\star)$.
By the chain rule, $J_{T^2}(z^\star)=G^2$ and
\begin{equation}
\label{eq:localjac}
J_{\mathsf S_\alpha}(z^\star) \;=\; \alpha I + (1-\alpha) G^2 \;=\; p_\alpha(G),\qquad p_\alpha(\lambda)=\alpha+(1-\alpha)\lambda^2.
\end{equation}
We call $q(\alpha):=\rho(p_\alpha(G))=\rho(J_{\mathsf S_\alpha}(z^\star))$ the \emph{linearized asymptotic spectral factor}: when $q(\alpha)<1$, iterates started close enough to $z^\star$ converge $R$-linearly with any rate above $q(\alpha)$, while the root rate of a particular trajectory can differ from $q(\alpha)$ (Remark~\ref{rem:nonlinear-counterexample}).
The cost-honest comparison is against $T^2$: both schemes use two $T$-evaluations per step, $T^2$ already attains rate $\rho^2<\rho$, and the meaningful question is when $q(\alpha)<\rho^2$.
The answer is known from the analysis of Lookahead \citep[Proposition~1 with $k=2$]{ha2022convergence}; we restate it in our notation and keep the short proof for completeness.
Let $\{\mu_j = r_j e^{i\theta_j}\}$ denote the eigenvalues of~$G$ and let $\mathcal D = \{j : r_j = \rho\}$ be the set of \emph{dominant modes}, where $\rho=\rho(G)$.

\subsection{When does PAPF beat \texorpdfstring{$T^2$}{T\texttwosuperior}?}\label{sec:when-papf}

\begin{theorem}[Necessary and sufficient condition for PAPF to beat $T^2$; \citealp{ha2022convergence}, Proposition~1 with $k=2$]
\label{thm:ns}
Let $G$ have spectral radius $\rho\in(0,1)$. The following are equivalent:
\textup{(i)} $\exists\;\alpha\in(0,1)$ such that $\rho\!\bigl(\alpha I + (1-\alpha)G^2\bigr) < \rho^2$;
\textup{(ii)} $\cos(2\theta_j) < \rho^2$ for every $j\in\mathcal D$.
\end{theorem}

\paragraph{Proof sketch (full proof in Appendix~\ref{app:proofs}).}
For an eigenvalue $\mu=\rho\,e^{i\theta}$ of~$G$, the corresponding eigenvalue of $\mathsf S_\alpha$ is $\sigma(\alpha)=\alpha+(1-\alpha)\mu^2$, and direct expansion gives
\begin{equation}\label{eq:key-factor-body}
  |\sigma(\alpha)|^2 - \rho^4
  \;=\; \alpha\bigl[\,\alpha\,A + B\,\bigr],
  \qquad
  A := |1-\rho^2 e^{2i\theta}|^2 > 0,
  \qquad
  B := 2\rho^2\bigl(\cos 2\theta - \rho^2\bigr).
\end{equation}
If $\cos2\theta\ge\rho^2$ then $B\ge0$ and $|\sigma(\alpha)|\ge\rho^2$ for every $\alpha$, so one dominant mode failing~(ii) rules out~(i); if $\cos2\theta<\rho^2$ then $B<0$, the bracket is negative on $(0,-B/A)$ with minimizer $\alpha^\star=-B/(2A)$, and subdominant modes are uniformly contracted for small $\alpha$, giving~(i).

\begin{lemma}[Single-mode improvement over $T^2$]
\label{lem:single-mode}
Let $\mu = \rho\,e^{i\theta}$ with $0<\rho<1$ be an eigenvalue of~$G$ and $\sigma(\alpha) = \alpha + (1-\alpha)\mu^2$ the corresponding eigenvalue of $\mathsf S_\alpha$. Then
\textup{(a)} $|\sigma(\alpha)| < \rho^2$ for some $\alpha\in(0,1)$ iff $\cos(2\theta) < \rho^2$;
\textup{(b)} when $\cos(2\theta) < \rho^2$, $|\sigma(\alpha)|$ is minimized at
\begin{equation}\label{eq:alpha-opt}
  \alpha^\star(\rho,\theta) = \frac{\rho^2(\rho^2 - \cos 2\theta)}{|1-\rho^2 e^{2i\theta}|^2}\;\in\;(0,1),
\end{equation}
and $|\sigma(\alpha)| < \rho^2$ for all $\alpha\in(0,\,2\alpha^\star)$;
\textup{(c)} at $\alpha=\alpha^\star$ the minimized eigenvalue and its ratio to the $T^2$ eigenvalue $\rho^2$ are
\begin{equation}\label{eq:acc-ratio}
  |\sigma^\star| = \frac{\rho^2\,|\!\sin 2\theta|}{|1-\rho^2 e^{2i\theta}|},
  \qquad
  \frac{|\sigma^\star|}{\rho^2} = \frac{|\!\sin 2\theta|}{|1-\rho^2 e^{2i\theta}|} \;<\; 1.
\end{equation}
\end{lemma}

The optimum in (b)--(c) is the minimizer in the proof of \citet[Proposition~2]{ha2022convergence}, whose bound is exact for a single conjugate pair, and the interval in (b) is the single-pair value of their threshold (Proposition~1); for a general spectrum the exact optimum is the minimax of Corollary~\ref{cor:optimal}.

\subsection{Optimal parameters}
\label{subsec:optimal-params}

For the full operator, the optimal $\alpha$ minimizes a one-dimensional convex minimax over the Jacobian spectrum (Corollary~\ref{cor:optimal} in Appendix~\ref{app:proofs}); when $G$ has a unique dominant conjugate pair and the filtered subdominant modes satisfy the gap condition~\eqref{eq:alpha-sub} of Corollary~\ref{cor:unique-dom}, the minimax reduces to the closed form $\alpha^\star(\rho,\theta)$ in~\eqref{eq:alpha-opt}.
PAPF beats $T^2$ on a whole interval $(0,\bar\alpha)$, whose width has no uniform lower bound (it shrinks to zero as the dominant phase approaches the boundary $\theta_b$).
As $\rho\to1^-$ the ratio~\eqref{eq:acc-ratio} tends to $|\cos\theta|$ (Corollary~\ref{cor:asymptotic}): $0$ at $\theta=\pi/2$, $1/\sqrt2$ at $\pi/4$, $1$ as $\theta\to0$.
The full-spectrum minimizer lies in $[0,\rho^2/(1+\rho^2)]\subset[0,\tfrac12]$ and is unique (Lemma~\ref{lem:search-interval}, App.~\ref{app:proofs}), so $\alpha\in[0,\tfrac12]$ suffices.

\subsection{What the FNE disk allows}\label{sec:fne-cap}
For FNE maps the disk of Section~\ref{sec:prelim} restricts every dominant angle to $\theta\le\arccos\rho$, which with Lemma~\ref{lem:single-mode} caps what the family $\alpha\in[0,1)$ can achieve.

\begin{proposition}[FNE gain cap]
\label{prop:fne-cap}
Let $T$ be FNE with respect to some inner product and let Assumption~\ref{assump:local} hold with $\rho=\rho(G)\in(0,1)$. Then for every $\alpha\in[0,1)$,
\begin{equation}\label{eq:fne-cap}
\frac{q(\alpha)}{\rho^2}\;\ge\;\kappa_{\mathrm{FNE}}(\rho):=\frac{2\rho}{\sqrt{1+3\rho^2}},
\qquad q(\alpha)=\rho\bigl(\alpha I+(1-\alpha)G^2\bigr).
\end{equation}
The bound is sharp: the planar map $T(z)=\rho R(\theta)z$ with $\rho=\cos\theta$ ($R(\theta)$ the rotation by~$\theta$) is FNE and attains equality at $\alpha=\alpha^\star$. Since two schemes with per-step factors $q$ and $\rho^2$ (two $T$-calls each) need asymptotically $\log q/\log\rho^2$ times fewer $T$-calls when both attain their spectral factors, the asymptotic $T$-call speedup is at most $B(\rho):=\log(\rho^2\kappa_{\mathrm{FNE}}(\rho))/\log\rho^2$, with $9/8<B(\rho)<3/2$, $B(\rho)\to9/8$ as $\rho\to1$, $B(0.99)=1.126$, and $B(\tfrac12)=1.202$ (attained by $T=\tfrac12R(\pi/3)$).
\end{proposition}

The per-step factor ratio (bounded below by $\kappa_{\mathrm{FNE}}\to1$), the asymptotic $T$-call speedup (bounded above by $B(\rho)$, assuming both trajectories attain their spectral factors and fixed start-up costs are negligible as the tolerance tends to zero), and the measured speedup of a finite run are distinct quantities. For FNE maps and $\alpha\in[0,1)$ the asymptotic equal-cost advantage is thus bounded by $B(\rho)-1<50\%$, and by about $12.5\%$ in the slow-contraction limit $\rho\to1$, whereas outside the disk it is unbounded: Theorem~\ref{thm:global} is a \emph{safety} guarantee, not a source of large speedups; the cap concerns this family and FNE geometry only (Remark~\ref{rem:cap-scope}). The extremal map $\rho R(\theta)$ with $\rho=\cos\theta$ is the proximal-point iteration of a bilinear game, for which \citet[Example~2, Corollary~C]{ha2022convergence} show that Lookahead improves the rate; by Proposition~\ref{prop:fne-cap} this is, for $k=2$, the largest improvement that an FNE map allows.

\subsection{PAPF versus relaxed KM within the degree-two family}\label{sec:km-compare}
The canonical one-parameter, averagedness-preserving modification of Picard iteration is convex relaxed KM, $\mathsf R_\beta=\beta I+(1-\beta)T$ with $\beta\in[0,1)$ (over-relaxation $\beta<0$ lies outside the convex family; Remark~\ref{rem:cap-scope}), at one $T$-call per step (Lookahead with $k=1$; its condition $\cos\theta<\rho$ is the case $k=1$ of the criterion of \citealp{ha2022convergence}, and the equal-cost comparison with $k=2$ below is ours); PAPF is the $b=0$ member of the convex degree-2 family $\{aI+bT+cT^2:\,a,b,c\ge0,\ a+b+c=1\}$ at two $T$-calls per step (within FNE geometry the cap of Proposition~\ref{prop:fne-cap} holds for the whole family, Remark~\ref{rem:cap-convex-family}). The comparison is made mode by mode at the level of Jacobians (two relaxed-KM steps have Jacobian $(\beta I+(1-\beta)G)^2$, although $\mathsf R_\beta\circ\mathsf R_\beta$ is not a polynomial in $T$). For a dominant pair $\rho e^{\pm i\theta}$, the same sign-of-$B$ argument as in Lemma~\ref{lem:single-mode} gives the per-mode optimal moduli $\kappa_{\mathrm{KM}}(\rho,\theta)$ of relaxed KM and $\kappa_{\mathrm P}(\rho,\theta)$ of PAPF, stated in~\eqref{eq:km-papf-moduli} (App.~\ref{app:proofs}); the equal-cost comparison is $\kappa_{\mathrm{KM}}^2$ (two $T$-calls of relaxed KM) against $\kappa_{\mathrm P}$ (one PAPF step).

\begin{proposition}[Single-pair equal-cost comparison with convex relaxed KM]
\label{prop:km}
Let $\rho\in(0,1)$, $\theta\in(0,\pi)$, $c=\cos\theta$, and $g(\rho,c):=(1+\rho^2)(1-5c^2)+2\rho c+6\rho c^3$.
\begin{enumerate}
\item[\textup{(i)}] \emph{(Nesting.)} For $\theta\in(0,\pi/2]$, $\cos\theta<\rho$ implies $\cos2\theta<\rho^2$: wherever relaxed KM accelerates, so does PAPF, but not conversely.
\item[\textup{(ii)}] \emph{(Right half-plane.)} For $\theta\in(0,\pi/2]$, $\kappa_{\mathrm P}\le\kappa_{\mathrm{KM}}^2$, strictly iff $\cos2\theta<\rho^2$ (where relaxed KM accelerates, $g(\rho,c)\ge(1-\rho^2)^2>0$); at $\theta=\pi/2$, $\kappa_{\mathrm P}=0$ while $\kappa_{\mathrm{KM}}^2=\rho^2/(1+\rho^2)$.
\item[\textup{(iii)}] \emph{(Left half-plane.)} For $\theta\in(\pi/2,\pi)$ relaxed KM always accelerates, and $\kappa_{\mathrm P}<\kappa_{\mathrm{KM}}^2$ iff $c>c_\times(\rho)$, the unique zero of $g(\rho,\cdot)$ on $(-1,0)$; $c_\times(\rho)\to-1/3$ as $\rho\to1$ (crossover angle $\to\arccos(-1/3)\approx109.47^\circ$), and as $\theta\to\pi$ relaxed KM annihilates the real eigenvalue $-\rho$ at $\beta=\rho/(1+\rho)$ whereas PAPF cannot improve on~$T^2$.
\end{enumerate}
\end{proposition}

The two filters are thus complementary mode by mode (Figure~\ref{fig:km-map}, App.~\ref{app:proofs}): sign cancellation (relaxed KM) owns modes near the negative real axis, phase-doubled cancellation (PAPF) the right half-plane and the modes near $\pm\pi/2$. The per-mode comparison does not decide the full-spectrum winner by itself (Remark~\ref{rem:permode-vs-full}); the instances of Section~\ref{sec:experiments}, each filter tuned as stated in Table~\ref{tab:main}, are consistent with it.

Proposition~\ref{prop:annihilator} (App.~\ref{app:proofs}) completes the picture: within $a+b+c=1$ the degree-2 annihilator of a dominant pair is convex iff $\cos\theta\le0$, independently of $\rho$, and at $\theta=\pi/2$ it \emph{is} PAPF's optimal filter; for $\theta<\pi/2$ exact cancellation is incompatible with averagedness-preserving convexity.

\section{Parameter Selection from Residuals}
\label{sec:adaptive}

The optimal $\alpha^\star$ depends on the spectrum of $G=J_T(z^\star)$, typically unknown. When the operator structure makes the spectrum explicit (e.g., PDHG-OT, App.~\ref{app:quad-ot}), $\alpha^\star$ can be set analytically; for black-box operators the parameter is set from residuals alone, and we do \emph{not} claim to recover $\alpha^\star$.

\paragraph{A search baseline.}
Algorithm~\ref{alg:adaptive} (App.~\ref{app:supp-ablation}) samples the iteration once: after a burn-in of $K_{\mathrm{burn}}$ steps of $T^2$, golden-section search on $[0,\tfrac12]$ compares the residuals of probes of $K_{\mathrm{probe}}$ filtered steps from the point reached, and the rest of the run uses its result $\hat\alpha$ if the probe of $\hat\alpha$ beats an $\alpha=0$ probe by the margin $\delta_{\mathrm{acc}}$ (acceptance test), and $T^2$ otherwise (fallback). By default it costs $140$ $T$-calls beyond the burn-in; it can miss a good parameter on flat or transient landscapes or accept an asymptotically worse one (Remark~\ref{rem:acceptance-failure}), Propositions~\ref{prop:ratio-consistency}--\ref{prop:finite-window} do not certify it, and on the OT instances its outcome depends on where it samples (App.~\ref{app:supp-search}).

\paragraph{The residual rule.}
The residuals carry the same information in every step, at no additional $T$-call. Consider the filter with a parameter that may change from step to step,
\begin{equation}\label{eq:papf-variable}
z^{k+1}=\alpha_kz^k+(1-\alpha_k)\,T\bigl(T(z^k)\bigr),\qquad \alpha_k\in[0,1),
\end{equation}
and let $\mathbf r_k:=T(z^k)-z^k$ and $\mathbf s_k:=T(T(z^k))-T(z^k)$ be the two residual vectors that every step computes, stacked as $v_k:=(\mathbf r_k,\mathbf s_k)\in\mathbb R^{2d}$. If $T$ is affine with linear part $G$, then $\mathbf s_k=G\mathbf r_k$ and $T(T(z))-z=(I+G)(T(z)-z)$, and therefore
\begin{equation}\label{eq:res-recursion}
v_{k+1}=\bigl(\alpha_kI+(1-\alpha_k)\mathcal H\bigr)\,v_k,\qquad \mathcal H:=\operatorname{diag}(H,H),\quad H:=G^2.
\end{equation}
The vectors of three consecutive steps and the two parameters already used thus determine $a:=v_{k-2}$, $\mathcal Ha$, and $\mathcal H^2a$:
\begin{equation}\label{eq:krylov-triple}
b:=\frac{v_{k-1}-\alpha_{k-2}v_{k-2}}{1-\alpha_{k-2}}=\mathcal Ha,\quad
h:=\frac{v_{k}-\alpha_{k-1}v_{k-1}}{1-\alpha_{k-1}}=\mathcal Hv_{k-1},\quad
c:=\frac{h-\alpha_{k-2}\,b}{1-\alpha_{k-2}}=\mathcal H^2a .
\end{equation}
Let $(d_1,d_0)$ be the least-squares solution of $c\approx d_1b+d_0a$, and let $\hat w_1,\hat w_2$ be the roots of $w^2=d_1w+d_0$; if $a$ and $b$ are numerically collinear, $b=wa$, the fit determines one eigenvalue only, and we set $\hat w_1=\hat w_2=w:=\langle a,b\rangle/\|a\|^2$. These are eigenvalue estimates of $H$ (a two-term minimal-polynomial, or Prony, fit), exact in the cases of Proposition~\ref{prop:residual-rule}(iii). If both estimates lie in the open unit disk, the parameter is the best one for these two values,
\begin{equation}\label{eq:res-rule}
\alpha_k:=\operatorname*{arg\,min}_{\alpha\ge0}\,\max_{i=1,2}\bigl|\alpha+(1-\alpha)\hat w_i\bigr|
=\begin{cases}
\max\Bigl\{0,\ \dfrac{|\hat w|^2-\operatorname{Re}\hat w}{|1-\hat w|^2}\Bigr\}, & \hat w_{1,2}=\hat w,\overline{\hat w}\ \text{non-real},\\[2.2ex]
\max\Bigl\{0,\ \dfrac{-(\hat w_1+\hat w_2)}{2-\hat w_1-\hat w_2}\Bigr\}, & \hat w_1,\hat w_2\ \text{real}.
\end{cases}
\end{equation}
If $\max_i|\hat w_i|\ge1$, the estimates are not those of two contracting modes and we set $\alpha_k:=0$; also $\alpha_0=\alpha_1=0$. For a non-real pair $\hat w=\hat\rho^2e^{2i\hat\theta}$ the first case is the closed form $\alpha^\star(\hat\rho,\hat\theta)$ of~\eqref{eq:alpha-opt} when $\cos2\hat\theta<\hat\rho^2$ and zero otherwise: the rule evaluates Lemma~\ref{lem:single-mode} at a modulus and a phase estimated from the residuals, and does not filter when the estimated pair violates the criterion of Theorem~\ref{thm:ns}. Each step costs the two $T$-calls of any PAPF or $T^2$ step and $O(d)$ further arithmetic, which makes a step $2.0$--$3.4$ times as long when $T$ is as cheap as a sparse product or a PDHG step (App.~\ref{app:supp-residual}).

\setcounter{algorithm}{1}%
\begin{algorithm}[!ht]
\caption{PAPF with the parameter set from residuals (no search)}
\label{alg:residual}
\begin{algorithmic}[1]
\REQUIRE $T$, $z^0$, $\varepsilon$
\FOR{$k=0,1,2,\dots$}
\STATE $u\gets T(z^k)$,\ \ $\mathbf r_k\gets u-z^k$,\ \ $\mathbf s_k\gets T(u)-u$,\ \ $v_k\gets(\mathbf r_k,\mathbf s_k)$;\ \ \textbf{if} $\|\mathbf r_k\|\le\varepsilon$ \textbf{then return} $z^k$
\STATE \textbf{if} $k\le1$ \textbf{then} $\alpha_k\gets0$ \textbf{else} form $a,b,c$ by~\eqref{eq:krylov-triple}, fit $c\approx d_1b+d_0a$, and set $\alpha_k$ by~\eqref{eq:res-rule}
\STATE $z^{k+1}\gets\alpha_kz^k+(1-\alpha_k)\,T(u)$
\ENDFOR
\end{algorithmic}
\end{algorithm}

\begin{proposition}[Properties of the residual rule]
\label{prop:residual-rule}
\textup{(i) Range.} The rule~\eqref{eq:res-rule} returns $\alpha_k\in[0,\tfrac12)$.

\textup{(ii) Convergence for any parameter sequence.} Let $(\alpha_k)$ be any sequence in $[0,\bar\alpha]$ with $\bar\alpha<1$, possibly chosen from the iterates. If $T$ is FNE with $\operatorname{Fix}T\neq\emptyset$, the iterates of~\eqref{eq:papf-variable} converge to a point of $\operatorname{Fix}T$. Under Assumption~\ref{assump:local}, for every $\gamma\in(\rho(G),1)$ there are a norm $\|\cdot\|_\gamma$ and a ball $B$ of this norm around $z^\star$ such that $z^0\in B$ implies $z^k\in B$ and $\|z^{k+1}-z^\star\|_\gamma\le\bigl(\bar\alpha+(1-\bar\alpha)\gamma^2\bigr)\|z^k-z^\star\|_\gamma$ for all $k$.

\textup{(iii) Exact recovery.} Let $T$ be affine on a set that contains $z^{k-2},z^{k-1},z^k$ and their images under $T$ and $T^2$, and let $\mathbf r_{k-2}$ be an eigenvector of $H$ with eigenvalue $w_1=w_2=w$, or a sum $x_1+x_2$ of eigenvectors of $H$ with eigenvalues $w_1\ne w_2$ (two real eigenvalues, or a conjugate pair with $x_2=\bar x_1$); let $|w_i|<1$. Then, in exact arithmetic, $\hat w_i=w_i$ and $\alpha_k=\alpha^\dagger:=\arg\min_{\alpha\ge0}\max_i|\alpha+(1-\alpha)w_i|$. In particular, if the residual is carried by one conjugate pair $\rho e^{\pm i\theta}$ of $G$, then $\alpha_k=\alpha^\star(\rho,\theta)$ of Lemma~\ref{lem:single-mode} (and $\alpha_k=0$ if $\cos2\theta\ge\rho^2$), without knowledge of $\rho$ or $\theta$. For $\theta\ne\pi/2$ the same holds at every later step in the affine region, so that from then on the iteration is PAPF with the fixed parameter $\alpha^\star(\rho,\theta)$, the optimum for that pair; for $\theta=\pi/2$ the step with $\alpha_k=\rho^2/(1+\rho^2)$ annihilates the residual, as the fixed filter does (Proposition~\ref{prop:annihilator}).

\textup{(iv) Symmetric Jacobians.} If $T$ is affine with a symmetric linear part $G$ on a set that contains all iterates $z^k$ and their images $T(z^k)$, then $\alpha_k=0$ for all $k$: the iteration is $T^2$.
\end{proposition}

Part~(ii) guarantees convergence, not speed: since $\alpha_k<\tfrac12$, its guaranteed local factor is $(1+\gamma^2)/2$, against $\gamma^2$ for $T^2$, and all statements about its speed beyond (iii) and (iv) are empirical (Remark~\ref{rem:variable-limits}). The rule models the residual by two eigenvalues of $G^2$ and assumes a deterministic map: when more modes are active the gain can be missed, and a slow real mode not yet visible in the residual can be slowed for some time (App.~\ref{app:supp-residual}). Its ingredients are known (App.~\ref{app:related}): the fit is the estimation step of the adaptive Chebyshev iteration of \citet{manteuffel1978adaptive} (see also \citealp{poon2019trajectory}), and the rule is an online under-relaxation of $T^2$ in the sense of \citet{iutzeler2019generic}, driven by a complex pair instead of a real eigenvalue. We recommend the rule where operator calls dominate the cost.

\section{Numerical Experiments}\label{sec:experiments}

\paragraph{Setup and conventions.}
All counts are $T$-calls to the stated stopping criterion (the residual, except the state error $\|z-z^\star\|$ on the small OT instance, a \emph{warm-start local test} from $z^\star+10^{-6}\xi$). ``Best fixed $\alpha$'' is the minimax optimum of Corollary~\ref{cor:optimal} on the computed spectrum for the small OT, power-method, and synthetic instances, and the best value on a finite-tolerance full-run grid ($0.01$ step, including $\alpha=0$) for the two $50{\times}50$ OT instances; relaxed KM is tuned the same way. The search uses $(K_{\mathrm{burn}},K_{\mathrm{probe}},\delta_{\mathrm{acc}})=(30,5,0.02)$ and bracket tolerance $0.005$.
For the optimal-transport (OT) instances, $n,m$ are the numbers of source and target points (App.~\ref{app:repro} gives each construction), $\varepsilon$ the quadratic regularization weight, and $a=1/(1+\tau\varepsilon)$ the primal contraction factor ($\sqrt a$ is the modulus of the coupled complex eigenvalues); we use the stability stepsizes $\tau=\sigma=0.99/\|\mathcal K_r\|$ and verify Theorem~\ref{thm:ns} on the computed spectrum of the connected small instance rather than through the (sufficient) centering rule of Theorem~\ref{thm:quad-ot-explicit}; the two $50{\times}50$ instances are empirical tests (App.~\ref{app:ot-diagnostics}). The other seven instances satisfy the assumptions of the local theory; on six of them the predicted speedup $\log q(\alpha)/\log\rho^2$ is within $5\%$ of the measured one (Table~\ref{tab:scope}).
The nine instances (three PDHG-OT problems, four power-method matrices, two synthetic operators) are listed with their spectra in Table~\ref{tab:main} and specified in full in App.~\ref{app:repro}; tolerances: $10^{-14}$ on $\|z-z^\star\|$ (small OT), $10^{-12}$ on the residual (other OT and synthetic), $10^{-14}$ (power-method family, where $T^2$, relaxed KM, all PAPF variants, and TKMA renormalize after every update: the sphere algorithm $\widetilde{\mathsf S}_\alpha$ of App.~\ref{app:power-method}).

\begin{table}[t]  \centering\footnotesize
  \setlength{\tabcolsep}{2.1pt}\renewcommand{\arraystretch}{0.92}
  \caption{$T$-calls to tolerance on the nine non-FNE instances. Relaxed KM and PAPF: best fixed parameter (in parentheses); ``search'': Alg.~\ref{alg:adaptive} ($0$: fallback); ``rule'': Alg.~\ref{alg:residual}. Bold: better one-parameter filter. Best fixed parameters: spectral minimax for the small OT, power-method, and synthetic instances; finite-tolerance full-run grid for the two $50{\times}50$ OT instances (App.~\ref{app:repro}). $^\dagger$Plus $40$ ($36$) eigenvalues at $1$ from non-unique duals (App.~\ref{app:ot-diagnostics}). $^\ddagger$Warm-start local test ($z^0=z^\star+10^{-6}\xi$, stop on $\|z-z^\star\|$).}
  \label{tab:main}
  \resizebox{\textwidth}{!}{%
  \begin{tabular}{llrrrrrr}
    \toprule
    Instance & Spectrum & $T^2$ & rel.\ KM ($\beta$) & PAPF ($\alpha$) & $T^2$/PAPF & rule & search ($\hat\alpha$) \\
    \midrule    Quad-OT ($6{\times}5$)$^{\ddagger}$ & $\sqrt a{=}0.997$, $\theta{\in}[0.23,1]$ & 6516 & 3625 (0.11) & \textbf{3416} (0.06) & $1.9\times$ & 3484 & 5408 (0.39) \\
    Quad-OT ($50{\times}50$) & $\sqrt a{=}0.999$, $\theta{\le}0.24^{\dagger}$ & 33356 & 31008 (0.11) & \textbf{27884} (0.15) & $1.2\times$ & 24674 & 33496 (0) \\
    Iris OT ($50{\times}50$) & $\sqrt a{=}0.999$, $\theta{\le}0.22^{\dagger}$ & 21264 & 16864 (0.13) & \textbf{14970} (0.27) & $1.4\times$ & 14560 & 15392 (0.38) \\
    Power method ($8{\times}8$) & $0.99e^{\pm i\pi/3}$ & 3564 & 245 (0.49) & \textbf{118} (0.38) & $30\times$ & 142 & 368 (0.25) \\
    Markov chain (3 states) & $0.98e^{\pm i2\pi/3}$ & 1558 & \textbf{46} (0.49) & 90 (0.49) & $17\times$ & 94 & 288 (0.49) \\
    PageRank (15 nodes) & $0.98e^{\pm i2\pi/3}$ & 1616 & \textbf{49} (0.49) & 96 (0.49) & $17\times$ & 102 & 290 (0.49) \\    Synthetic $\pi/4$ ($30{\times}30$) & $0.99e^{\pm i\pi/4}$ & 3200 & 386 (0.48) & \textbf{186} (0.49) & $17\times$ & 208 & 382 (0.50) \\
    Toy linear ($\mathbb R^3$) & $0.98e^{\pm i\pi/2}$, real $0.8$ & 1404 & 157 (0.17) & \textbf{156} (0.14) & $9.0\times$ & 160 & 326 (0.48) \\
    Complex-dom.\ ($\mathbb R^{50}$) & $r_je^{\pm i\pi/2}$, $r_j{\in}[0.7,0.99]$ & 2798 & 82 (0.50) & \textbf{32} (0.42) & $87\times$ & 36 & 220 (0.48) \\
    \bottomrule
  \end{tabular}}
\end{table}

\subsection{PDHG for quadratically regularized OT: a non-FNE map and an FNE control}\label{sec:exp-pdhg}
\emph{Spectrum.}
For no-extrapolation PDHG~\eqref{eq:pdhg-quad-ot-reduced} on the small instance the Jacobian at $z^\star$ is computable: the $20$ coupled complex eigenvalues lie on the circle of radius $\sqrt a=0.997$ with angles $\theta\in[0.23,1.00]$, the $18$ null-space modes are real at exactly~$a$, and two are zero. The largest angle violates the FNE disk ($\max_\lambda|\lambda-\tfrac12|-\tfrac12=+0.342$), so this locally convergent map is \emph{not FNE in any metric}; the binding mode $\theta=0.232$ gives $\cos2\theta=0.894<a=0.994$, so Theorem~\ref{thm:ns} holds for every dominant mode; the minimax of Corollary~\ref{cor:optimal} over the computed spectrum gives $\alpha^\star=0.058$ (Table~\ref{tab:main}), balancing the binding coupled mode against the $18$ real modes at~$a$. At $n{=}m{=}50$ the exact Jacobians have the same structure plus $40$ and $36$ eigenvalues exactly~$1$ from non-unique duals (disconnected active-set graph, so Assumption~\ref{ass:rank} fails and $p_\alpha(1)=1$); a diagnostic minimax over the non-unit spectrum gives $0.165$ and $0.276$, while on the full state space $q(\alpha)=1$ for every $\alpha$ (App.~\ref{app:ot-diagnostics}). The extrapolated Chambolle--Pock map $T_{\mathrm{cp}}$ on the same instance (App.~\ref{app:supp-tkma}) is the resolvent of the KKT operator in a preconditioned metric $M\succ0$~\citep{chambolle2011first,he2012convergence}; its computed spectrum lies inside the disk with real dominant modes, so Theorem~\ref{thm:ns} rules out any gain (and Proposition~\ref{prop:fne-cap} would cap it at $B(0.997)-1\approx12.5\%$ for complex modes).

\begin{figure*}[t]
  \centering  \includegraphics[width=\textwidth]{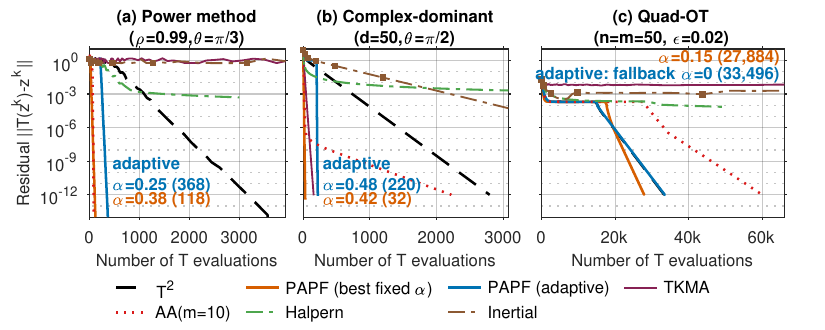}
  \caption{\textbf{Per-$T$-call convergence.}
    (a)~Power method ($\rho{=}0.99$, $\theta{=}\pi/3$): best fixed $\alpha$ reaches $10^{-14}$ in $118$ $T$-calls, adaptive (search) in $368$, $T^2$ in $3{,}564$ (residual rule, not plotted: $142$); AA($m{=}10$) wins ($85$); TKMA stalls.
    (b)~Complex-dominant synthetic ($d{=}50$, $\theta{=}\pi/2$): PAPF with the best fixed $\alpha$ dominates; AA($m{=}10$) reaches only $1.3\times$.
    (c)~Quad-OT ($n{=}m{=}50$): PAPF wins ($1.2\times$); AA, Halpern, and inertial all underperform $T^2$. Speedup summary and wall-clock: Figure~\ref{fig:overview-bottom}.}
  \label{fig:main-empirical}
\end{figure*}

\emph{Results} (Table~\ref{tab:main}, Fig.~\ref{fig:main-empirical}c).
On the non-FNE map PAPF reaches tolerance in $3416$ $T$-calls vs.\ $6516$ for $T^2$ on the small instance (a warm-start local test; $1.9\times$ at the spectral minimax $\alpha^\star=0.058$), $27{,}884$ vs.\ $33{,}356$ at $n{=}m{=}50$ ($1.2\times$), and $14{,}970$ vs.\ $21{,}264$ on Iris ($1.4\times$), at the grid optima $0.15$ and $0.27$, ahead of tuned relaxed KM in all three cases, consistent with the per-mode comparison of Proposition~\ref{prop:km}(ii) for right-half-plane spectra (both filters tuned as stated in Table~\ref{tab:main}: spectral minimax on the small instance, full-run grid at $n{=}m{=}50$). On the FNE control $T_{\mathrm{cp}}$ the best filter is $\alpha=0$ and the search falls back to it, paying only the search overhead ($3354$ vs.\ $3214$ $T$-calls; $22{,}286$ vs.\ $22{,}146$ at $n{=}m{=}50$). $T_{\mathrm{cp}}^2$ is itself faster than PAPF on~$T$ ($3214$ vs.\ $3416$; $22{,}146$ vs.\ $27{,}884$): extrapolation is the better algorithm here, and PAPF recovers most of that gap on the small instance and about half at $n{=}m{=}50$ without extrapolation or memory; the ranking is unchanged at matched KKT accuracy (Table~\ref{tab:matched-kkt}, App.~\ref{app:supp-tkma}). TKMA~\citep{He2025} stalls on the non-FNE map in both the Euclidean and the $M$-metric on all three instances and converges on $T_{\mathrm{cp}}$ in both while trailing $T_{\mathrm{cp}}^2$ (App.~\ref{app:supp-tkma}); TKMA's convergence theorem (\citealp{He2025}, arXiv v3, Thm.~4.4) assumes a $\kappa$-averaged operator, with unrestricted mixing only for $\kappa\le\tfrac12$ (i.e., FNE) and a $\kappa$-dependent restriction otherwise; the no-extrapolation map is not FNE and we have not verified the remaining case, so the comparison is empirical and the stall is not a theoretical counterexample. On an $n{=}m{=}200$ instance ($40{,}399$ variables, tolerance $10^{-10}$) the best fixed-$\alpha$ gain shrinks to $1.08\times$ ($26{,}636$ vs.\ $28{,}904$; relaxed KM $27{,}126$) and the search falls back to $\alpha=0$ ($29{,}044$). The exact Jacobian spectrum of this instance (App.~\ref{app:ot-diagnostics}) has $75$ unit eigenvalues, $70$ at $a$, and $324$ conjugate pairs all of modulus $\sqrt a$ with angles in $[0.003,0.136]$; $19$ pairs lie below $\theta_b=\tfrac12\arccos a=0.022$, so the criterion of Theorem~\ref{thm:ns} fails, the minimax over the non-unit spectrum is $\alpha=0$, the $1.08\times$ is a finite-horizon effect, and the fallback is spectrally correct. KKT residuals track the fixed-point residual on every PAPF run (App.~\ref{app:supp-pdgap}).

\subsection{Non-FNE instances: power method and synthetic operators}\label{sec:exp-nonFNE}
Far outside the disk the gains are large (Table~\ref{tab:main}): $30\times$ over $T^2$ on the power-method matrix ($\theta=\pi/3$; Theorem~\ref{thm:pm-papf}), $17\times$ on the synthetic $\pi/4$ matrix, and $9\times$ and $87\times$ on the two $\theta=\pi/2$ synthetics, where PAPF approaches annihilation while relaxed KM can only halve the dominant pair (Proposition~\ref{prop:km}(ii)). On the toy instance the single-pair closed form gives $\alpha=0.49$ but the filtered real mode $0.8$ becomes dominant, and the full-spectrum minimax $\alpha=0.14$ (Corollary~\ref{cor:optimal}) matches the full-run grid optimum (Table~\ref{tab:main}). The two left-half-plane instances go the other way, consistent with Proposition~\ref{prop:km}(iii) for their dominant pair ($2\pi/3=120^\circ>109.5^\circ$): relaxed KM needs $46$ and $49$ $T$-calls against PAPF's $90$ and $96$.

\subsection{Other accelerators, Krylov methods, and wall-clock}\label{sec:exp-baselines}
Figure~\ref{fig:main-empirical} and Table~\ref{tab:baselines} (App.~\ref{app:supp-baselines}) compare PAPF with safeguarded Anderson acceleration (AA, $m{\in}\{5,10\}$), Halpern, heavy-ball inertial, and TKMA iterations on six instances: on the PDHG-OT problems all four \emph{underperform} $T^2$ ($0.1$--$0.7\times$; TKMA stalls) while PAPF wins; AA($m{=}10$) wins the power method ($85$ calls) and TKMA wins PageRank ($56$ calls against $96$ for the best fixed $\alpha$), whereas on the complex-dominant instance PAPF beats TKMA by $5\times$ and AA by $70\times$. In wall-clock fixed-$\alpha$ PAPF's overhead is below timing noise, whereas AA's least-squares solve costs $50$--$100\,\mu$s per $T$-call on the OT instance and $7\,\mu$s on the $8{\times}8$ power instance ($T$-call: $0.35\,\mu$s), where AA($m{=}10$) takes $0.61$\,ms against $0.054$\,ms for fixed PAPF and $0.24$\,ms for the search (App.~\ref{app:supp-walltime}). On an affine variant $x\mapsto Ax+b$ of the complex-dominant instance (one matrix--vector product per $T$-call; App.~\ref{app:supp-baselines}), full-memory GMRES~\citep{saad1986gmres} needs $24$ products, PAPF $30$, restarted GMRES(5)/(2) $34$/$43$, relaxed KM $76$, $T^2$ $2582$.

\subsection{Parameter selection from residuals and a boundary sweep}\label{sec:exp-boundary}
\emph{The residual rule} (Table~\ref{tab:main}; App.~\ref{app:supp-residual}--\ref{app:supp-real}). At the default starts Algorithm~\ref{alg:residual} needs $3484$, $24{,}674$ and $14{,}560$ $T$-calls on the three OT maps ($1.87\times$, $1.35\times$, $1.46\times$; best fixed $\alpha$: $3416$, $27{,}884$, $14{,}970$); these are savings in $T$-calls, and in wall-clock time the arithmetic of the rule more than offsets them on Quad-OT ($50{\times}50$) (App.~\ref{app:supp-residual}). On the power-method and synthetic instances it is $8.8$--$78\times$ faster than $T^2$. Over $384$ runs, $25$ of them on further OT instances, it never needs more than $0.43\%$ more $T$-calls than $T^2$; on the ten further $50{\times}50$ instances with $\varepsilon=0.02$ the gain itself is small (median $2\%$). In the $100$ runs of App.~\ref{app:supp-real} it costs at most $1.63\%$, equals the power iteration call for call on PageRank (up to $875{,}713$ nodes), where the theory rules out a gain (the $15$-node instance of Table~\ref{tab:main} is not representative of web graphs), and gains where the Jacobian spectrum predicts one (up to $7.7\times$ for heavy ball with over-estimated momentum).

\emph{The search and the boundary sweep.} Sweeping a dominant pair $\rho e^{\pm i\theta}$ ($\rho=0.99$, subdominant real modes $0.6\rho$, $0.3\rho$) across the boundary $\theta_b=\tfrac12\arccos\rho^2$ (Table~\ref{tab:boundary}, App.~\ref{app:supp-boundary}): outside and on the boundary the tuned optimum is $\alpha=0$, as Theorem~\ref{thm:ns} states, and the search falls back at the cost of $140$ $T$-calls; just inside it falls back conservatively; at $\theta=\pi/2$ it selects $\alpha=0.495$ ($210$ $T$-calls vs.\ $2340$). On Quad-OT ($50{\times}50$) the defaults fall back ($+0.4\%$ vs.\ $T^2$, forgoing the $16\%$ fixed-$\alpha$ gain; pre-asymptotic probes, App.~\ref{app:ot-diagnostics}), while a longer search with $(K_{\mathrm{burn}},K_{\mathrm{probe}})=(200,30)$ accepted a harmful $\alpha=0.44$ ($+21\%$). At the Table~\ref{tab:main} starts the accepted $\hat\alpha$ never increased total $T$-calls or the tail rate relative to $T^2$, but the test is no guarantee (Remark~\ref{rem:acceptance-failure}). Over $20$ random starts per instance and $40$ similarity transforms (App.~\ref{app:supp-robustness}) this holds for the power-method and synthetic families (no fallback or harmful selection in $160$ runs, median speedups $4.4$--$12.8\times$) but not for the warm-started small OT instance, where the search is neutral in the median ($1.03\times$; $8$ of $20$ selections cost up to $2.3\%$ more than $T^2$); the Iris acceptance is marginal in every start. Equal-budget selectors are compared in App.~\ref{app:supp-selectors}.

\section{Conclusion}\label{sec:conclusion}
PAPF strictly improves the local rate over $T^2$ iff $\cos(2\theta_j)<\rho^2$ on every dominant mode (the two-step case of the Lookahead criterion of \citealp{ha2022convergence}); for FNE $T$ the gain is globally safe (Theorem~\ref{thm:global}) but capped at an asymptotic $T$-call speedup $B(\rho)<3/2$, $B\to9/8$ as $\rho\to1$ (Proposition~\ref{prop:fne-cap}); PAPF and relaxed KM own complementary phase regimes mode by mode (Proposition~\ref{prop:km}). The experiments agree: $1.2$--$1.9\times$ over $T^2$ on the non-FNE PDHG-OT maps, $9$--$87\times$ on the power-method and synthetic instances, no gain on the FNE map, a loss to relaxed KM at $\theta=2\pi/3$, and no advantage of the rule or the search over the extrapolated Chambolle--Pock map on OT. With the residual rule (Algorithm~\ref{alg:residual}) the parameter needs neither spectrum nor search, and filtering where it cannot help cost at most $1.63\%$ in $484$ runs ($12.2\%$ in separate stress tests). The filter is a specialized accelerator, not a general-purpose one: it pays when operator evaluations dominate the cost and the slow modes rotate (phase in the right half-plane or near $\pm\pi/2$) outside the FNE disk, not for real dominant spectra, beyond the crossover with relaxed KM, or where a faster extrapolated iteration exists, as for OT.

\emph{Limitations.} The analysis is local; PAPF cannot improve real spectra, and its FNE-map advantage is bounded by $B(\rho)$; the residual rule has no acceleration guarantee, and its savings are in $T$-calls, not in time, when $T$ is cheap (App.~\ref{app:supp-residual}); the search can miss a good parameter or accept a worse one (Remark~\ref{rem:acceptance-failure}), the consistency of its probe rate is proved for locally affine maps only, and its gains are instance-dependent (App.~\ref{app:supp-robustness}); apart from the runs of App.~\ref{app:supp-real}, the experiments are small-scale ($n\le200$).
\emph{Outlook:} convex $b>0$ filters (Proposition~\ref{prop:annihilator}; they cannot beat the FNE cap, Remark~\ref{rem:cap-convex-family}), higher-degree averaged filters, and matrix-free iterations such as phase retrieval~\citep{fienup1982phase,bauschke2002phase,marchesini2007unified}.

\subsection*{Acknowledgments}
We thank the anonymous reviewers and the area chair for their comments. One reviewer pointed out the connection with Lookahead and with the analysis of \citet{ha2022convergence}, and the reviewers' questions about the cost and the reliability of the search led to the residual rule (Algorithm~\ref{alg:residual}).
H.Y. and S.Z. were partially supported by the US National Science Foundation under awards IIS-2520978 and CAIG RISE-2530596, DARPA D24AP00325, and DOE (ASCR) Award DE-SC0026052. L.L. was partially supported by the 2027 CAMM IRG1 Seed Award from the University of Tennessee, Knoxville.

\subsection*{AI use statement}
In this work, we used generative AI tools for assisting in checking some closed-form claims (the comparison results of Section~\ref{sec:km-compare}, the cap of Proposition~\ref{prop:fne-cap} and its extension in Remark~\ref{rem:cap-convex-family}, and the finite-window bound of Proposition~\ref{prop:finite-window}), for feedback on the design of the experiments (the boundary sweep and the matched-accuracy, equal-budget, and repeated-initialization controls), for implementing experiment and diagnostic scripts (including the equal-budget selectors of App.~\ref{app:supp-selectors}), and for drafting the interpretation of diagnostic results; every claim, proof, script, and interpretation produced this way was verified line by line, rerun, or checked numerically by the authors. We have not used generative AI tools to generate data sets beyond the documented random instance generators, to assist with translation, or to clean or reformat data, and the remaining tasks with required disclosure (qualitative and thematic data analysis) are not applicable to this work. Additionally, we used generative AI tools to draft and edit parts of the paper for readability, to suggest its structure, to create and modify figure scripts, and to identify and format references. We have reviewed all AI-assisted work; in particular, every bibliography entry was checked by the authors against publisher records, original papers, or authoritative archives, and persistent identifiers or official source URLs are given where available. We take responsibility for the final content of this work, including text, claims, or artifacts produced with the aid of generative AI.

\subsection*{Reproducibility statement}
All theoretical results are stated with their assumptions in Sections~\ref{sec:prelim}--\ref{sec:adaptive} or in the appendices and proved in full in Appendices~\ref{app:quad-ot}, \ref{app:power-method}, and~\ref{app:proofs} (the finite-window bound for the search in App.~\ref{app:supp-ablation}). Appendix~\ref{app:repro} gives every instance generator, seed, stepsize, tolerance, and search setting, and Appendix~\ref{app:supp} tabulates all auxiliary measurements (baselines, TKMA in both metrics, boundary sweep, wall-clock, ablations, the search-cost analysis, the residual rule, and the runs on public data).

\bibliographystyle{iclr2027_conference}
\bibliography{refs}

\appendix
\raggedbottom

\section{Extended Related Work}
\label{app:related}

\paragraph{Lookahead.}
For a deterministic, memoryless base map $T$, the Lookahead optimizer of \citet{zhang2019lookahead}, $\phi\leftarrow\phi+\alpha_{\mathrm{LA}}\,(T^k(\phi)-\phi)$, is the filter $(1-\alpha_{\mathrm{LA}})I+\alpha_{\mathrm{LA}}T^k$: PAPF is the case $k=2$ with $\alpha=1-\alpha_{\mathrm{LA}}$, and relaxed KM the case $k=1$. \citet{zhang2019lookahead} report numerically, for heavy-ball momentum on quadratics, that Lookahead improves the convergence rate in the under-damped regime, where oscillations occur, and slightly degrades it in the over-damped one; they also test a slow step adapted at each slow update from a curvature estimate, and use a fixed one in the rest of their experiments. \citet{chavdarova2021taming} extend Lookahead to min--max problems, compute the contraction factor of Lookahead with two inner steps of gradient descent--ascent on a bilinear game (their Observation~2), and prove local convergence whenever the Jacobian of the base optimizer has spectral radius below one, without rates. \citet{ha2022convergence} give the exact local statement: for a Jacobian $X$ with $\rho_0=\rho(X)<1$, $\rho\bigl((1-\alpha_{\mathrm{LA}})I+\alpha_{\mathrm{LA}}X^k\bigr)<\rho_0^k$ iff $\operatorname{Re}(\lambda^k)<\rho_0^{2k}$ for every dominant eigenvalue $\lambda$ and $\alpha_{\mathrm{LA}}$ exceeds an explicit threshold (their Proposition~1), with upper and lower bounds on the optimal contraction (their Proposition~2) and sufficient conditions on $k$. With $k=2$ this is Theorem~\ref{thm:ns} together with the interval of improvement in Corollary~\ref{cor:optimal}; the single-pair optimum of Lemma~\ref{lem:single-mode} is the minimizer in the proof of their Proposition~2, and its interval is the single-pair value of their threshold. We claim none of these. \citet{pethick2023stable} interpret Lookahead as a KM iteration and obtain its convergence under nonexpansiveness-type assumptions on the base map (their Theorem~7.3 and Corollary~7.5), and a sublinear rate for two inner steps of gradient descent--ascent on comonotone problems (their Theorem~7.1); Theorem~\ref{thm:global} is a statement of the first type for FNE maps and $k=2$. \citet{sanyal2026frequency} select $(k,\alpha_{\mathrm{LA}})$ once, at initialization, from the computed Jacobian eigenvalues, and name matrix-free spectral estimates with updates during the run as future work. The questions studied here are different: how much the two-step filter can gain when the base map is firmly nonexpansive (Proposition~\ref{prop:fne-cap}; the proximal-point map of a bilinear game, which \citet{ha2022convergence} show Lookahead accelerates, is the extremal instance of the cap), how it compares with $k=1$ at equal cost (Proposition~\ref{prop:km}), and how far the parameter can be chosen from residuals alone, without the Jacobian (Section~\ref{sec:adaptive}); we also record the elementary structure of the full-spectrum optimum (Corollary~\ref{cor:optimal}, Lemma~\ref{lem:search-interval}). In this literature we found no upper bound on the gain of Lookahead in the regime where it accelerates a nonexpansive map (the lower bound of \citet[Proposition~2]{ha2022convergence} is the no-gain statement for modes with $|\lambda^k-\tfrac12|<\tfrac12$) and no equal-cost comparison of $k=1$ with $k=2$.

\paragraph{Averaged operator theory and two-step KM schemes.}
Convex combinations and compositions of averaged maps remain averaged and converge under the KM iteration of \citet{krasnoselskii1955} and \citet{mann1953mean}; sharper averagedness constants~\citep{combettes2015compositions} and Opial-type arguments~\citep{opial1967weak} supply the structural toolkit~\citep{bauschke2011convex,ryu2016primer,combettes2021fixed}.
Two-stage fixed-point iterations include the Ishikawa scheme $x_{n+1}=(1-a_n)x_n+a_n\,T\bigl((1-b_n)x_n+b_nTx_n\bigr)$~\citep{ishikawa1974fixed}, which for nonlinear $T$ is not a polynomial in $T$. More recent work studies two-evaluation KM constructions with adaptive momentum (TKMA, \citealp{He2025}) and inertial or perturbed KM iterations~\citep{cortild2025km}; these establish convergence under specific parameter conditions, with rate statements that concern distinct quantities (last-iterate differences vs.\ best-iterate squared residuals, under their respective assumptions), and none of them addresses whether a static blend of $T$ and $T^2$ beats $T^2$ for a given dominant-mode structure.
That question is answered in the Lookahead literature (previous paragraph); we work out its consequences for nonexpansive maps and compare the degree-$2$ blend in closed form with the degree-$1$ member of the same family, relaxed KM $\beta I+(1-\beta)T$ (Section~\ref{sec:km-compare}). TKMA stalls on our no-extrapolation PDHG instances in both the Euclidean and the preconditioned metric (Section~\ref{sec:experiments}); TKMA's convergence theorem (\citealp{He2025}, arXiv v3, Thm.~4.4 of the PDF, Thm.~9 of the HTML rendering) is stated for $\kappa$-averaged operators, with an unrestricted mixing parameter only for $\kappa\le\tfrac12$ (i.e., FNE) and a $\kappa$-dependent restriction otherwise, and its rate theorem requires $\kappa\le\tfrac12$; the no-extrapolation map is not FNE, so it lies outside the $\kappa\le\tfrac12$ class, and we have not verified the remaining case, so we treat the comparison as empirical only.

\paragraph{Inertial, Nesterov, Halpern, and Anderson accelerations.}
Nesterov-type acceleration and FISTA attain $\mathcal O(1/k^2)$ objective-gap bounds under suitable convex-optimization assumptions~\citep{nesterov1983,beck2009fista,chambolle2015convergence}; inertial methods for general monotone inclusions~\citep{alvarez2001inertial,attouch2019convergence,lorenz2015inertial,bot2015inertial} use a two-term recursion that is not in general an averaged map of the original operator and provide convergence guarantees under method-specific assumptions. For nonexpansive operators, Halpern-type acceleration achieves the optimal $\mathcal O(1/k)$ fixed-point residual norm (equivalently $\mathcal O(1/k^2)$ for the squared residual); \citet{park2022halpern} also analyze contractive operators, and their focus is worst-case global complexity rather than the local linear rate. Anderson acceleration~\citep{anderson1965iterative,walker2011anderson,fang2009two,scieur2016regularized,fu2020anderson} mixes past residuals via least squares and is locally $R$-linearly convergent for contractive nonlinear maps under bounded mixing coefficients~\citep{toth2015convergence}; for symmetric contractive linear maps, strict improvement of the convergence factor by windowed AA is established under window-size or spectral conditions by \citet{anderson2023asymptotic}, who also give a qualified nonlinear extension with a modified algorithm, complementary to PAPF's focus on complex (non-self-adjoint) modes.
PAPF instead applies a static operator polynomial that stays in the averaged class for \emph{any} FNE $T$ and $\alpha\in(0,1)$, with fixed overhead and a local theory normalized to the equal-cost baseline $T^2$.

\paragraph{Chebyshev, polynomial filtering, and extrapolation.}
Classical Chebyshev semi-iteration~\citep{golub1961chebyshev,varga1962matrix,gourlay1968chebyshev}, Chebyshev-filtered subspace iteration for Hermitian eigenvalue problems~\citep{zhou2014chebyshev}, and the unified view of momentum and Chebyshev methods on quadratics~\citep{daspremont2021acceleration} are built on real spectral intervals. Polynomial methods also address complex spectra: Chebyshev filters on enclosing ellipses and polynomial-filtered subspace iteration for eigenvalue problems~\citep{saad2011eigenvalue}, Krylov methods such as GMRES for general nonsymmetric linear systems~\citep{saad1986gmres}, and sequence-transformation (extrapolation) methods~\citep{brezinski1991extrapolation}. These are higher-degree or memory-based constructions and carry no averagedness guarantee for nonlinear operators. Two closer works address nonlinear or nonsymmetric fixed-point maps directly. \citet{wadayama2021chebyshev} apply the inverse roots of a Chebyshev polynomial as periodic over-relaxation factors to nonlinear fixed-point iterations, with a local linearization analysis under the assumption that the Jacobian at the fixed point has real eigenvalues; \citet{bollapragada2019nonlinear} apply regularized nonlinear acceleration (an extrapolated nonlinear average of stored iterates, with weights from a small linear system) to nonsymmetric fixed-point operators such as momentum and primal--dual methods, including Chambolle--Pock. Neither considers the stationary degree-two blend of $T$ and $T^2$ or the complex-phase question we ask, and we do not claim that polynomial or nonlinear acceleration of complex-spectrum maps is new; what is new here is the sharp FNE cap, the crossover with convex relaxed KM, and the analysis of residual-based parameter selection; the equal-cost phase criterion for the nonnegative family $\mathsf S_\alpha$ is due to \citet{ha2022convergence}. PAPF is a low-degree ($d=2$) operator polynomial designed for \emph{complex} dominant modes via phase cancellation, with an averagedness guarantee for FNE nonlinear operators; it targets the memory-1, safeguard-free niche, and on our affine benchmark the tested GMRES configurations show the benefit of additional memory (Section~\ref{sec:exp-baselines}).

\paragraph{Parameters from the iterates.}
The residual rule of Section~\ref{sec:adaptive} combines known ingredients. Its design is that of the online relaxation method of \citet{iutzeler2019generic}: a spectral quantity is estimated from residuals that the iteration has already computed, a closed-form optimal parameter is evaluated at the estimate in every step, and global convergence holds because every admissible parameter gives a Krasnosel'skii--Mann step of an averaged operator. They treat a real dominant eigenvalue, the relaxation and the inertia of the operator, and an alternated inertia, a non-convex two-step scheme tuned online with a restart test; \citet{falt2017optimal} adapt the relaxation of alternating projections to an online estimate of the Friedrichs angle in the same way. The estimate itself, a least-squares fit of a short linear recurrence to residuals of the running iteration with complex pairs read off its roots, is the estimation step of the adaptive Chebyshev iteration of \citet{manteuffel1978adaptive}. For ADMM, \citet{poon2019trajectory} show that the fixed-point sequence is eventually governed, to first order, by a linear recursion when both functions are partly smooth, and that for locally polyhedral functions the recursion is exact and its matrix is normal with eigenvalues $\cos\theta_j\,e^{\pm i\theta_j}$, so that the sequence follows a spiral (for general partly smooth functions they report spirals numerically). They give examples in which inertial acceleration fails on such trajectories, and they use such a fit, with a test that the fitted roots lie in the unit disk, for an extrapolation that follows the trajectory and that they relate to minimal polynomial and reduced rank extrapolation (see \citealp{brezinski1991extrapolation} for vector extrapolation). The spiral is the rotating dominant pair of Section~\ref{sec:fne-cap}. Such extrapolations are not convex combinations of iterates, and their global convergence relies on safeguards. Restricting the combination to a convex one makes convergence independent of how the weights are chosen, an argument used for the EDIIS variant of Anderson acceleration by \citet{chen2019convergence} (for contractions); this is why the rule needs no safeguard, and its price is the cap of Proposition~\ref{prop:fne-cap}. Since $\alpha I+(1-\alpha)T^2$ is a relaxation of the averaged operator $T^2$, the rule is an online under-relaxation of $T^2$, driven by an estimated complex pair where the works above use a real eigenvalue or extrapolate. We did not find this combination in them; we make no claim of priority over the older literature on the automatic extrapolation of first-order iterations, which we have not surveyed completely, and we have not compared the rule with the method of \citet{iutzeler2019generic}. In the Lookahead literature the slow step is adapted from a curvature estimate~\citep{zhang2019lookahead}, set heuristically from the alignment of iterate displacements in a sharpness-aware variant~\citep{mordido2024lookbehind}, or selected from Jacobian eigenvalues~\citep{sanyal2026frequency}; \citet{chavdarova2021taming} name adaptive schemes for it as a direction for future work.

\paragraph{Local rates and adaptive parameters in operator splitting.}
Linear convergence of DR/ADMM has been established globally under strong convexity and smoothness~\citep{giselsson2014linear,davis2017faster} and locally under error bounds, metric subregularity, partial smoothness, or polyhedrality~\citep{liang2017local,aspelmeier2015local,yuan2020discerning,boley2013local}, with extensions to three-operator splitting~\citep{davis2017three}. Our spectral analysis additionally assumes differentiability at the fixed point (Assumption~\ref{assump:local}); this does not follow from an error bound alone, although in the polyhedral setting the iteration becomes locally affine once the active manifold is identified, and in the partly smooth setting it then linearizes to first order~\citep{boley2013local,liang2017local}.
Adaptive parameter rules for splitting include Malitsky--Pock~\citep{malitsky2018primal}, spectral penalty rules for ADMM~\citep{xu2017adaptive}, spectral-radius-based PDHG step search~\citep{fercoq2024monitoring}, and adaptive stochastic PDHG~\citep{chambolle2024stochastic}.
These tune parameters that \emph{change the underlying operator}; PAPF instead tunes a filter coefficient inside a fixed operator polynomial, preserves fixed points and averagedness for all $\alpha\in(0,1)$, and selects this scalar from residuals alone (Section~\ref{sec:adaptive}). Relocated fixed-point iterations~\citep{relocated2025a,relocated2025b,relocated2026} iterate a parameter-varying family of averaged (in \citealp{relocated2026}, conically averaged) operators (e.g., resolvent splittings with variable stepsizes) and insert a ``relocator'' that maps the fixed points of one operator onto those of the next, so that global convergence survives the variation; this goal is orthogonal to PAPF's local spectral cancellation.

\section{Notation}
\label{app:notation}

For convenience we collect the major symbols used throughout the paper. We disambiguate the uses of the letter ``a'': the bold OT marginals $\mathbf a,\mathbf b$, the PAPF mixing weight $\alpha$, the scalar $a:=1/(1+\tau\varepsilon)$ governing the OT spectral analysis in App.~\ref{subsec:quad-ot-sc}, the coefficients $a,b,c$ of the convex family of Section~\ref{sec:km-compare}, and the vectors $a,b,c$ of the residual rule in~\eqref{eq:krylov-triple}. In the appendices, and in the legends and headers of figures and tables, ``adaptive PAPF'', ``the adaptive rule'', and the label ``adaptive'' of a PAPF run denote the search of Algorithm~\ref{alg:adaptive}; Algorithm~\ref{alg:residual} is called the residual rule or, where no confusion can arise, the rule.

\begin{center}
\small
\begin{tabular}{ll}
\toprule
\multicolumn{2}{l}{\emph{PAPF and spectral analysis (\S\ref{sec:prelim}--\S\ref{sec:local-rate})}}\\
\midrule
$T$ & FNE (or differentiable) operator on $\mathbb R^d$ \\
$T^2$ & two-step Picard map, $T\circ T$ \\
$\mathsf S_\alpha$ & PAPF map $\alpha I+(1-\alpha)T^2$ \\
$\alpha\in(0,1)$ & PAPF mixing weight (free parameter) \\
$\alpha^\star(\rho,\theta)$ & per-mode optimal $\alpha$, Eq.~\eqref{eq:alpha-opt} \\
$\hat\alpha$ & parameter selected by the search, Alg.~\ref{alg:adaptive} \\
$\alpha_k$ & parameter of step $k$ set by the residual rule, Alg.~\ref{alg:residual} \\
$G=J_T(z^\star)$ & Jacobian of $T$ at the fixed point \\
$\mu_j=r_j e^{i\theta_j}$ & eigenvalues of $G$ \\
$\rho=\rho(G)$ & spectral radius of $G$ \\
$\theta$ & dominant-mode angle, $\theta\in[0,\pi]$ \\
$p_\alpha(\lambda)$ & filter polynomial $\alpha+(1-\alpha)\lambda^2$ \\
$\sigma(\alpha)$ & filtered eigenvalue $p_\alpha(\mu)$ \\
$q(\alpha)$ & contraction factor $\rho(p_\alpha(G))$ \\
$\hat q_k(\alpha)$ & empirical contraction rate $(r_k/r_0)^{1/k}$ \\
$r_k$ & residual $\|T(z^k)-z^k\|$ \\
\midrule
\multicolumn{2}{l}{\emph{Quad-reg OT and PDHG (App.~\ref{app:quad-ot})}}\\
\midrule
$\mathbf a,\mathbf b$ & OT marginals (boldface, vectors)\\
$X$ & transport plan $\in\mathbb{R}^{n\times m}_+$ \\
$C$ & cost matrix \\
$\varepsilon$ & quadratic OT regularization parameter \\
$\tau,\sigma$ & PDHG primal/dual stepsizes \\
$\mathcal K_r,\mathcal K_\Omega$ & reduced / restricted constraint operators \\
$a:=1/(1+\tau\varepsilon)$ & PDHG primal-prox shrinkage scalar (non-bold) \\
$s_{\min},s_{\max}$ & smallest/largest singular values of $\mathcal K_\Omega$ \\
$\kappa=s_{\max}^2/s_{\min}^2$ & restricted condition number \\
\midrule
\multicolumn{2}{l}{\emph{Parameter selection (\S\ref{sec:adaptive}; search: App.~\ref{app:supp-ablation})}}\\
\midrule
$\mathbf r_k,\ \mathbf s_k$ & residual vectors $T(z^k)-z^k$ and $T(T(z^k))-T(z^k)$; $v_k=(\mathbf r_k,\mathbf s_k)$ \\
$\hat w_1,\hat w_2$ & eigenvalue estimates of $H=G^2$ used in~\eqref{eq:res-rule} \\
$K_{\mathrm{burn}}$ & burn-in length (default $30$) \\
$K_{\mathrm{probe}}$ & probe length per $\alpha$ (default $5$) \\
$\delta$ & golden-section bracket tolerance (default $0.005$) \\
$\delta_{\mathrm{acc}}$ & acceptance margin of the search (default $0.02$) \\
$\varphi$ & golden ratio $(1{+}\sqrt 5)/2$ \\
\bottomrule
\end{tabular}
\end{center}

\section{PDHG for Quadratically Regularized OT}
\label{app:quad-ot}

We derive \emph{explicit} conditions on the regularization (through $a=1/(1+\tau\varepsilon)$) and on the conditioning of the active-set coupling operator (through $\kappa$) that guarantee PAPF beats the equal-cost
baseline~$T^2$ when applied to no-extrapolation PDHG for
quadratically regularized optimal transport.
(Throughout this appendix the boldface vectors $\mathbf a,\mathbf b$
denote the OT marginals; the unrelated scalar $a:=1/(1+\tau\varepsilon)$
introduced in Section~\ref{subsec:quad-ot-sc} is non-bold and reserved
for the spectral analysis.)

\subsection{Problem formulation and PDHG iteration}
\label{subsec:quad-ot-formulation}

Let $C\in\mathbb{R}^{n\times m}$ be a cost matrix,
$\mathbf a\in\mathbb{R}^n_+$ and $\mathbf b\in\mathbb{R}^m_+$ marginal
distributions with $\mathbf{1}_n^\top \mathbf a=\mathbf{1}_m^\top \mathbf b$
(equal total mass), and $\varepsilon>0$ a regularization parameter.
The quadratically regularized optimal transport problem is
\begin{equation}
\label{eq:quad-ot-full}
\min_{X\in\mathbb{R}^{n\times m}_+}
\ \langle C,X\rangle+\frac{\varepsilon}{2}\|X\|_F^2
\quad\text{s.t.}\quad
X\mathbf{1}_m=\mathbf a,\qquad X^\top\mathbf{1}_n=\mathbf b.
\end{equation}
Here $X_{ij}$ represents the mass transported from source~$i$ to target~$j$,
the marginal constraints enforce that the row and column sums match
$\mathbf a$ and $\mathbf b$, and the quadratic term makes the objective
strictly convex (ensuring a unique optimal plan).

\paragraph{Constraint reduction.}
The $n+m$ marginal constraints are linearly dependent: summing all
row-sum equations and all column-sum equations both yield
$\sum_{i,j}X_{ij}$ (using $\mathbf{1}_n^\top \mathbf a=\mathbf{1}_m^\top \mathbf b$),
so the system has rank at most $n+m-1$.
Dropping the last column-sum constraint (which is implied by the
remaining $n+m-1$), we define the \emph{reduced constraint operator}
$\mathcal{K}_r:\mathbb{R}^{n\times m}\to\mathbb{R}^{n+m-1}$ by
\[
\mathcal{K}_r(X)=
\binom{X\mathbf{1}_m}{(X^\top\mathbf{1}_n)_{1:m-1}},
\qquad
c_r=\binom{\mathbf a}{\mathbf b_{1:m-1}},
\]
with adjoint
$\mathcal{K}_r^\ast(u,v)=u\,\mathbf{1}_m^\top+\mathbf{1}_n\,[v^\top,0]$.
Since $\mathcal{K}_r$ has full row rank, the normal operator
$\mathcal{K}_r\mathcal{K}_r^\ast$ is invertible, enabling
closed-form projections onto the affine constraint set.
Problem~\eqref{eq:quad-ot-full} is equivalently
\begin{equation}
\label{eq:quad-ot-primal}
\min_{X\in\mathbb{R}^{n\times m}}
\ \langle C,X\rangle+\frac{\varepsilon}{2}\|X\|_F^2+\delta_{\mathbb{R}^{n\times m}_+}(X)
\quad\text{s.t.}\quad
\mathcal{K}_r(X)=c_r.
\end{equation}

\paragraph{PDHG iteration.}
We solve~\eqref{eq:quad-ot-primal} with no-extrapolation PDHG.
For stepsizes $\tau,\sigma>0$, each iteration updates a dual
variable $y\in\mathbb{R}^{n+m-1}$ (enforcing the marginal constraints)
and a primal variable $X\in\mathbb{R}^{n\times m}_+$ (the transport plan):
\begin{equation}
\label{eq:pdhg-quad-ot-reduced}
\begin{aligned}
y^{k+1}
&=y^k+\sigma\big(\mathcal{K}_rX^k-c_r\big)
&&\text{(dual: penalize constraint violation)},\\
X^{k+1}
&=\Big[\frac{X^k-\tau\big(\mathcal{K}_r^\ast y^{k+1}+C\big)}{1+\tau\varepsilon}\Big]_+
&&\text{(primal: gradient step + projection)},
\end{aligned}
\end{equation}
where $[\cdot]_+$ denotes entrywise projection onto $\mathbb{R}_+$.
We write $T$ for the induced fixed-point map on $z:=(X,y)$.

\subsection{Linearization at the fixed point}
\label{subsec:quad-ot-sc}

To apply PAPF, we need the Jacobian $G=J_T(z^\star)$ at a fixed
point $z^\star=(X^\star,y^\star)$.
The dual update in~\eqref{eq:pdhg-quad-ot-reduced} is affine, hence
automatically differentiable.
The primal update involves the entrywise projection $[\cdot]_+$,
which is \emph{not} differentiable at entries equal to zero.
The following assumption ensures differentiability.

\begin{assumption}[Strict complementarity]
\label{ass:SC}
Define the pre-projection matrix
$W^\star := (X^\star-\tau(\mathcal{K}_r^\ast y^\star + C))/(1+\tau\varepsilon)$,
so that $X^\star=[W^\star]_+$.
We assume there exists $\delta>0$ such that every entry satisfies
either $W^\star_{ij}\ge \delta$ (active: $X^\star_{ij}\ge\delta$)
or $W^\star_{ij}\le -\delta$ (inactive: $X^\star_{ij}=0$).
\end{assumption}

In the OT context, this means every route either carries strictly
positive mass or has a strictly positive reduced cost (multiplier).
The assumption is standard in linear/quadratic programming and holds
generically (e.g., when $C$ and the marginals are in general position).

Under Assumption~\ref{ass:SC}, the active set
$\Omega:=\{(i,j):X^\star_{ij}>0\}$
is locally constant and $[\cdot]_+$ is differentiable near~$W^\star$
with Jacobian $P_\Omega$ (the diagonal projector onto~$\Omega$).
We now linearize the full PDHG iteration.

\paragraph{Step 1: linearize each update.}
Write $X^k=X^\star+\delta X^k$, $y^k=y^\star+\delta y^k$.
The dual step is already affine; since
$\mathcal{K}_rX^\star=c_r$, it linearizes exactly to
\[
\delta y^{k+1}=\delta y^k+\sigma\,\mathcal{K}_r\,\delta X^k.
\]
For the primal step, expanding the argument of~$[\cdot]_+$ gives
the perturbation
$\delta W^k = a(\delta X^k-\tau\,\mathcal{K}_r^\ast\,\delta y^{k+1})$,
where
\[
a:=\frac{1}{1+\tau\varepsilon}\in(0,1).
\]
Applying $J_{[\cdot]_+}(W^\star)=P_\Omega$:
\[
\delta X^{k+1}
=P_\Omega\,\delta W^k
=a\,P_\Omega\bigl(\delta X^k-\tau\,\mathcal{K}_r^\ast\,\delta y^{k+1}\bigr).
\]

\paragraph{Step 2: Restrict to the active set.}
The primal projection confines perturbations to the active set:
$P_\Omega\,\delta X^k=\delta X^k$ (inactive entries stay zero).
Define the \emph{restricted coupling operator}
$\mathcal{K}_\Omega:=\mathcal{K}_r\circ P_\Omega$,
which maps $\mathbb{R}^{|\Omega|}$ (active primal entries) to
$\mathbb{R}^{n+m-1}$ (dual space).
Then $\mathcal{K}_r\,\delta X^k=\mathcal{K}_\Omega\,\delta X^k$
and $P_\Omega\,\mathcal{K}_r^\ast=\mathcal{K}_\Omega^\ast$, so the
linearized system becomes
\begin{equation}
\label{eq:pdhg-linearized}
\begin{aligned}
\delta y^{k+1}
&= \delta y^k + \sigma\,\mathcal{K}_\Omega\,\delta X^k,\\
\delta X^{k+1}
&= a\bigl(\delta X^k - \tau\,\mathcal{K}_\Omega^\ast\,\delta y^{k+1}\bigr).
\end{aligned}
\end{equation}

\paragraph{Step 3: Combined Jacobian.}
Substituting the dual equation into the primal equation and writing
the system in matrix form:
\begin{equation}
\label{eq:pdhg-lin-combined}
\begin{pmatrix}\delta X^{k+1}\\\delta y^{k+1}\end{pmatrix}
=
\underbrace{\begin{pmatrix}
a(I-\tau\sigma\,\mathcal{K}_\Omega^\ast\mathcal{K}_\Omega) &
  -a\tau\,\mathcal{K}_\Omega^\ast\\[4pt]
\sigma\,\mathcal{K}_\Omega & I
\end{pmatrix}}_{=:\,G}
\begin{pmatrix}\delta X^k\\\delta y^k\end{pmatrix}.
\end{equation}

\paragraph{Step 4: SVD block-diagonalization.}
The coupling operator $\mathcal{K}_\Omega$ is \emph{rectangular}
($|\Omega|$ columns, $n+m-1$ rows), so it does not have eigenvalues.
Its SVD $\mathcal{K}_\Omega=U\Sigma V^\top$, however, simultaneously
diagonalizes the products $\mathcal{K}_\Omega^\ast\mathcal{K}_\Omega$
and $\mathcal{K}_\Omega\mathcal{K}_\Omega^\ast$ that appear in~$G$,
block-diagonalizing the Jacobian.

We assume that $\mathcal{K}_\Omega$ has full row rank $p:=n+m-1$
(Assumption~\ref{ass:rank}); Lemma~\ref{lem:connectivity} characterizes
this condition combinatorially and shows that a per-vertex condition
is not enough.

\begin{assumption}[Full row rank of the active coupling operator]
\label{ass:rank}
$\mathcal K_\Omega$ has full row rank $n+m-1$.
\end{assumption}

\begin{lemma}[Connectivity characterization of Assumption~\ref{ass:rank}]
\label{lem:connectivity}
Let $B_\Omega$ be the bipartite graph with vertex set
$\{1,\dots,n\}\sqcup\{1,\dots,m\}$ (sources and targets) and edge set
$\Omega$, and let $k$ be its number of connected components. Then
$\operatorname{rank}\mathcal K_\Omega=n+m-k$. In particular,
Assumption~\ref{ass:rank} holds iff $B_\Omega$ is connected.
The condition ``every source and every one of the first $m-1$ targets
has an active route'' is \emph{not} sufficient: for $n=m=2$ and
$\Omega=\{(1,1),(2,2)\}$ (an example we owe to an anonymous reviewer),
$\mathcal K_\Omega=\bigl[\begin{smallmatrix}1&0\\0&1\\1&0\end{smallmatrix}\bigr]$
has rank $2<3$, and indeed $B_\Omega$ has $k=2$ components.
Conversely, any $\Omega$ containing a spanning tree of the complete
bipartite graph---for instance the support of a nondegenerate basic
feasible transport plan---satisfies the assumption.
\end{lemma}

\begin{proof}
In coordinates, for $x=(x_{ij})_{(i,j)\in\Omega}$,
$(\mathcal K_\Omega x)_i=\sum_{j:(i,j)\in\Omega}x_{ij}$ for $i\le n$ and
$(\mathcal K_\Omega x)_{n+j}=\sum_{i:(i,j)\in\Omega}x_{ij}$ for
$j\le m-1$: $\mathcal K_\Omega$ is the unsigned vertex--edge incidence
matrix $N\in\mathbb R^{(n+m)\times|\Omega|}$ of $B_\Omega$ with the row
of target $m$ deleted. A vector $(u,v)\in\mathbb R^n\times\mathbb R^m$
lies in the left null space of $N$ iff $u_i+v_j=0$ for every edge
$(i,j)\in\Omega$; following paths, this forces $u$ to equal a constant
$c_\ell$ on the sources and $v$ to equal $-c_\ell$ on the targets of
each component $\ell$, and every such vector is a left null vector.
Hence the left null space of $N$ has dimension $k$ and
$\operatorname{rank}N=n+m-k$. The left null vectors of
$\mathcal K_\Omega$ are the left null vectors of $N$ with $v_m=0$;
this pins the constant of the component containing target $m$ to
$0$ and leaves the other $k-1$ constants free, so the left null space
of $\mathcal K_\Omega$ has dimension $k-1$ and
$\operatorname{rank}\mathcal K_\Omega=(n+m-1)-(k-1)=n+m-k$.
\end{proof}

When $B_\Omega$ is disconnected, $\mathcal K_\Omega^*$ has a nontrivial
kernel, and every $(\delta X,\delta y)=(0,u)$ with $\mathcal K_\Omega^*u=0$ is
fixed by the linearized iteration~\eqref{eq:pdhg-linearized}: $G$ has the
eigenvalue~$1$ and Assumption~\ref{assump:local}
fails (the dual solution is then non-unique); Theorem~\ref{thm:quad-ot-explicit}
excludes this case. Such a dual direction need not be paired with a primal
null direction (in the example of Lemma~\ref{lem:connectivity},
$|\Omega|=\operatorname{rank}\mathcal K_\Omega=2$ and $p=3$); the multiplicities
for general rank are given in Section~\ref{app:ot-diagnostics}.
Let $\Sigma=\operatorname{diag}(s_1,\dots,s_p)$
with $s_{\min}:=\min_i s_i>0$, $s_{\max}:=\max_i s_i$.
Writing $\delta X=V\xi+V_\perp\xi_\perp$ and $\delta y=U\eta$
in the SVD basis:
\begin{itemize}
\item \textbf{Null-space modes} ($\xi_\perp$, primal directions
  invisible to the constraints):
  $\xi_\perp^{k+1}=a\,\xi_\perp^k$, contracting at rate~$a$.
\item \textbf{Coupled modes} ($\xi_i,\eta_i$ for $i=1,\dots,p$):
  each pair evolves via the $2\times 2$ matrix
\end{itemize}
\begin{equation}
\label{eq:mode-matrix}
M(s_i)=
\begin{pmatrix}
a(1-\tau\sigma s_i^2) & -a\tau s_i\\
\sigma s_i & 1
\end{pmatrix}.
\end{equation}
The eigenvalues of~$G$ are therefore $\{a\}$ (multiplicity
$|\Omega|-p$) together with the $2p$ eigenvalues of
$M(s_1),\dots,M(s_p)$. This is the spectrum of the active block; the
full Jacobian on all $nm+n+m-1$ coordinates, with $I$ the inactive
indices, has a zero row block for $X_I$ (the projection maps inactive
entries to zero), so after permuting the coordinates to $(X_\Omega,y,X_I)$
it is block upper triangular: its spectrum is that of the restriction to
$\{\delta X_I=0\}$, i.e., the active-block spectrum above, together with
$nm-|\Omega|$ zeros. PAPF maps
these zeros to~$\alpha$, and they are included in the full-spectrum
minimax; the affine representation of $T$ near $z^\star$ must hold for
both $T$-calls of a filtered step, which a smaller neighborhood
guarantees by continuity.

\paragraph{Eigenvalues of each coupled mode.}
Each $2\times 2$ block has
\begin{equation}
\label{eq:t-and-det}
\mathrm{tr}\bigl(M(s)\bigr)=:t(s)=1+a-a\tau\sigma s^2,
\qquad
\det\bigl(M(s)\bigr)=a.
\end{equation}
When $|t(s)|<2\sqrt{a}$ (the discriminant is negative), the
eigenvalues form a complex conjugate pair
\[
\lambda_\pm(s)=\sqrt{a}\,e^{\pm i\theta(s)},
\qquad
\cos\theta(s)=\frac{t(s)}{2\sqrt{a}}.
\]
A key structural property: every complex mode has the \emph{same
modulus} $\sqrt{a}$ (since $\det M(s)=a$), regardless of the singular
value~$s_i$.
Only the \emph{angle} $\theta(s)$ varies across modes, determined by
the trace~$t(s)$.
Consequently, when all coupled modes are complex, the spectral radius of the coupled part is $\sqrt{a}$,
the baseline $T^2$ contracts each mode by~$a$, and PAPF can improve
over $T^2$ when the angles satisfy the condition of
Theorem~\ref{thm:ns}.

\begin{remark}[The null-space eigenvalue $a$ is subdominant]
\label{rem:null-space-a}
The real eigenvalue $a$ from the null-space modes does not obstruct
PAPF: since $a<\sqrt{a}$ for $a\in(0,1)$, it lies strictly below
the spectral radius $\rho(G)=\sqrt{a}$ (all coupled modes being complex) and is not a dominant mode.
The PAPF-filtered value $p_\alpha(a)=\alpha+(1-\alpha)a^2$ satisfies
$p_\alpha(a)<a$ whenever $\alpha<a/(1+a)$, which is guaranteed by
the bound $\alpha^\star\le a/(1+a)$ from Remark~\ref{rem:alpha-bounds}
(with equality only at $\theta=\pi/2$, excluded here). The null-space
modes, present iff $|\Omega|>p$, do, however, bound the attainable gain: $q(\alpha)\ge\alpha+(1-\alpha)a^2$
for every $\alpha$, which is why on the small instance of
Section~\ref{sec:exp-pdhg} the minimax optimum is $\alpha\approx0.058$
rather than the coupled-mode value $0.47$.
\end{remark}

\subsection{Explicit stepsize and mixing-parameter design}
\label{subsec:quad-ot-modes}

We now choose the PDHG stepsizes $(\tau,\sigma)$ and the PAPF mixing
parameter~$\alpha$ to ensure that \emph{every} coupled mode satisfies
the condition of Theorem~\ref{thm:ns}.
The key idea is a \emph{centering} stepsize rule that symmetrizes the
range of traces $t(s)$ across modes, followed by verifying the PAPF
condition uniformly.

\begin{theorem}[Explicit $(\tau,\sigma)$ and $\alpha$ guaranteeing PAPF beats $T^2$]
\label{thm:quad-ot-explicit}
Assume Assumptions~\ref{ass:SC} and~\ref{ass:rank} hold at $z^\star$ (by
Lemma~\ref{lem:connectivity}, the latter means that the active-route
graph $B_\Omega$ is connected), and let $s_{\min}>0$ and $s_{\max}$
be the extreme singular values of~$\mathcal{K}_\Omega$.
Assume the non-degeneracy condition $\kappa:=s_{\max}^2/s_{\min}^2>1$
(equivalently, $\mathcal{K}_\Omega$ is not a multiple of an isometry on
its row space).
Fix any $\tau>0$ and set $a:=1/(1+\tau\varepsilon)\in(0,1)$.
Choose $\sigma>0$ by the \emph{centering} rule
\begin{equation}
\label{eq:sigma-centering}
\tau\sigma
=\frac{2(1+a)}{a\,(s_{\min}^2+s_{\max}^2)}.
\end{equation}
Then $t(s_{\min})=-t(s_{\max})$ and $\max_i|t(s_i)|\le\gamma$, where
\begin{equation}
\label{eq:gamma-explicit}
\gamma
:=
\frac{(1+a)\,(s_{\max}^2-s_{\min}^2)}{s_{\max}^2+s_{\min}^2}>0.
\end{equation}
If in addition
\begin{equation}
\label{eq:gamma-condition}
\gamma \ <\ \sqrt{2a(1+a)},
\end{equation}
then all coupled modes are complex and there exists $\alpha\in(0,1)$ with
$\rho(J_{\mathsf{S}_\alpha}(z^\star))<a$,
i.e., PAPF is locally strictly faster than the two-call baseline~$T^2$.

An explicit valid choice of $\alpha$ is
\begin{equation}
\label{eq:alpha-explicit}
\alpha
=\frac{a^2-a\,c}{\,1-2ac+a^2\,},
\qquad
c:=\frac{\gamma^2}{2a}-1.
\end{equation}
\end{theorem}

\begin{remark}[Degenerate case $\kappa=1$]
\label{rem:kappa-equal-1}
The assumption $\kappa>1$ excludes the edge case $s_{\min}=s_{\max}$
($\mathcal{K}_\Omega$ acts isometrically on its row space), where all
coupled modes are $\pm i\sqrt a$, $\gamma=0$, $c=-1$, and
formula~\eqref{eq:alpha-explicit} gives $\alpha=a/(1+a)$. This particular
$\alpha$ annihilates the coupled pair but maps a primal null-space mode
(present iff $|\Omega|>p$) to $p_\alpha(a)=a$, so it does not improve
strictly on $T^2$; the degeneracy is that of this formula, not of the
problem. A smaller parameter such as $\alpha=a/(2(1+a))$ gives
$|p_\alpha(\pm i\sqrt a)|=a/2$, $p_\alpha(a)=a(1+a)/2<a$, and
$p_\alpha(0)=\alpha<a$, hence a strict full-spectrum improvement, and
when $|\Omega|=p$ there is no null-space mode and $\alpha=a/(1+a)$ itself
improves strictly. Theorem~\ref{thm:quad-ot-explicit} therefore extends
to $\kappa=1$ with this choice of~$\alpha$. The experimental instance
satisfying Assumption~\ref{ass:rank} (the small OT instance) has
$\kappa=17.3>1$; for the disconnected $50{\times}50$ instances $\kappa$ is
undefined (Section~\ref{app:ot-diagnostics}).
\end{remark}

\begin{proof}
Under Assumption~\ref{ass:SC}, the Jacobian of the primal prox is $aP_\Omega$
and the coupled spectrum is governed by~$\mathcal{K}_\Omega$; hence the
$2\times2$ mode matrices are $M(s)$ with~\eqref{eq:t-and-det}.
With the centering choice~\eqref{eq:sigma-centering}, $t(s)$ is affine in~$s^2$
and satisfies $t(s_{\min})=-t(s_{\max})$, giving
$\max_i|t(s_i)|=|t(s_{\max})|=\gamma$ as in~\eqref{eq:gamma-explicit}.

Condition~\eqref{eq:gamma-condition} implies $|t(s)|<2\sqrt{a}$ for all modes,
hence each has a complex conjugate pair
$\lambda_\pm(s)=\sqrt{a}\,e^{\pm i\theta(s)}$.
Moreover, $\gamma<\sqrt{2a(1+a)}$ is equivalent to $\cos(2\theta(s))<a$
for every coupled mode (using $\cos(2\theta)=t^2/(2a)-1$).
By Theorem~\ref{thm:ns}, there exists $\alpha\in(0,1)$ with strict
spectral-radius improvement.

Since $\cos(2\theta(s))\le c:=\gamma^2/(2a)-1<a$ for all modes, the worst-case
angle has $\cos(2\theta)=c$.  Choosing $\alpha$ as in~\eqref{eq:alpha-explicit}
(the per-mode minimizer at $\cos(2\theta)=c$) yields strict contraction
uniformly over all coupled modes. The real null-space modes at~$a$ (and the
zero modes) are also contracted below~$a$, because this $\alpha$ equals
$\alpha^\star(\sqrt a,\theta)$ at $\cos2\theta=c>-1$ and therefore satisfies
$\alpha<a/(1+a)$ (Remark~\ref{rem:alpha-bounds}, strict since $\kappa>1$),
which gives $p_\alpha(a)=\alpha+(1-\alpha)a^2<a$ and $p_\alpha(0)=\alpha<a$.
\end{proof}

\begin{remark}[Condition-number interpretation]
\label{rem:kappa-threshold}
Let $\kappa:=s_{\max}^2/s_{\min}^2\ge 1$. Then
$\gamma=(1+a)(\kappa-1)/(\kappa+1)$ and
condition~\eqref{eq:gamma-condition} is equivalent to
\begin{equation}
\label{eq:kappa-threshold}
\kappa<\kappa_{\max}(a):=\frac{1+\omega(a)}{1-\omega(a)},
\qquad
\omega(a):=\sqrt{\frac{2a}{1+a}}\in(0,1).
\end{equation}
The threshold $\kappa_{\max}(a)$ increases with~$a$:
when $a\approx 1$ (weak regularization, slow convergence), the condition
allows a fairly ill-conditioned restricted operator;
when $a$ is small, it demands good conditioning.
In the regime $a=1-\delta$ with $\delta\ll 1$,
$\kappa_{\max}(a)\approx 8/(1-a)+O(1)$,
so the condition can accommodate large~$\kappa$ provided $a$ is sufficiently
close to~$1$.
\end{remark}

\begin{remark}[Admissible $\varepsilon$ under stability stepsizes]
\label{rem:epsilon-range}
With the standard (non-centering) choice $\tau=\sigma=\eta/L$, where
$L\ge s_{\max}$ (the experiments use $L=\|\mathcal K_r\|$) and
$\eta\in(0,1)$, set $h:=\eta^2s_{\min}^2/L^2$ and $b:=\eta\varepsilon/L$,
so that $a=1/(1+b)$ and the bottleneck trace is $t(s_{\min})=1+a-ah>0$.
The condition $t(s_{\min})<\sqrt{2a(1+a)}$ is equivalent to
$(2+b-h)^2<2(2+b)$, i.e., to
\begin{equation}
\label{eq:eps-bound-kappa}
0<b<h-1+\sqrt{1+2h}
\qquad\Longleftrightarrow\qquad
\varepsilon<\frac{L}{\eta}\bigl(h-1+\sqrt{1+2h}\bigr),
\end{equation}
which can be checked directly. For small $h$ the right-hand side equals
$2\eta s_{\min}^2/L+O(h^2L/\eta)$; with $L=s_{\max}$, so that
$h=\eta^2/\kappa$ with $\kappa=s_{\max}^2/s_{\min}^2$, this is the
asymptotic ceiling $\varepsilon\lesssim2\eta s_{\max}/\kappa$. The relevant
$\kappa$ is that of the reduced active operator, not of the full marginal
operator: for full support and $m\ge2$,
$\mathcal K_r\mathcal K_r^*=\bigl[\begin{smallmatrix}mI_n&\mathbf 1_n\mathbf 1_{m-1}^\top\\ \mathbf 1_{m-1}\mathbf 1_n^\top&nI_{m-1}\end{smallmatrix}\bigr]$
has eigenvalues $m$ (multiplicity $n-1$), $n$ (multiplicity $m-2$), and
$\lambda_\pm=\tfrac12\bigl(n+m\pm\sqrt{(n+m)^2-4n}\bigr)$, so
$\kappa=\lambda_+/\lambda_-\approx4N$ for $n=m=N$ ($198.0$ at $N=50$);
for $m=1$, $\mathcal K_r=I_n$. Smaller stepsize fractions~$\eta$ admit
smaller~$\varepsilon$.
\end{remark}

\begin{remark}[Estimating $s_{\min},s_{\max}$, and what the centering rule does not tolerate]
\label{rem:lanczos-estimation}
The centering rule and the ceiling~\eqref{eq:eps-bound-kappa} depend on
the extreme singular values of $\mathcal{K}_\Omega$.
(i)~$s_{\max}$ can be estimated by power iteration on the row-space
Gram operator $\mathcal K_\Omega\mathcal K_\Omega^*$ (or \texttt{svds});
the number of iterations needed depends on the spectral gap and on the
accuracy sought, and we make no general count.
(ii)~$s_{\min}$ must be the smallest \emph{positive} singular value:
since $|\Omega|>p$ in general, $\mathcal K_\Omega^*\mathcal K_\Omega$ has a
nontrivial null space and a smallest-magnitude eigenvalue solver applied
to it returns (near) zero; after verifying full row rank
(Lemma~\ref{lem:connectivity}) one should instead take the square root
of the smallest eigenvalue of the $p\times p$ operator
$\mathcal K_\Omega\mathcal K_\Omega^*$. (On the small instance of
Section~\ref{sec:experiments}, where $|\Omega|=28>p=10$, \texttt{eigs} with
\texttt{'smallestabs'} on $\mathcal K_\Omega^*\mathcal K_\Omega$ returns
$-2.5\cdot10^{-18}$ with an ill-conditioning warning, whereas the smallest
eigenvalue of $\mathcal K_\Omega\mathcal K_\Omega^*$ gives $s_{\min}=0.756$.)
(iii)~Robustness: the centering rule is \emph{not} forgiving of scale
errors. With $a=0.99$, $s_{\min}=1$, $s_{\max}=10$, the exact centering
product $\tau\sigma=2(1+a)/(a(s_{\min}^2+s_{\max}^2))\approx0.0398$
satisfies condition~\eqref{eq:gamma-condition}; underestimating both
singular values by $10\%$ leaves $\kappa$ unchanged but inflates the
product to $\approx0.0491$, and the true extreme block then has trace
$\approx-2.875$ and eigenvalues $\approx-2.475$ and $-0.400$: the
iteration is unstable, and no $\alpha\in[0,1)$ repairs a real eigenvalue
below~$-1$. If certified bounds $0<\ell\le s_{\min}^2\le s_{\max}^2\le u$
are available, then $\tau\sigma=2(1+a)/(a(\ell+u))$ together with
$[(1+a)(u-\ell)/(u+\ell)]^2<2a(1+a)$ certifies
$|t(s)|\le(1+a)(u-\ell)/(u+\ell)$ for every true coupled mode, because
$t(s)=(1+a)(1-2s^2/(\ell+u))$; without such bounds the estimates are
heuristic, and the selected stepsizes should be checked on the computed
spectrum, as we do in Section~\ref{sec:experiments}.
\end{remark}

\subsection{Active-set diagnostics on the experimental instances}
\label{app:ot-diagnostics}

For each PDHG-OT instance of Table~\ref{tab:main} we computed $z^\star$ by
running PAPF to residual $10^{-13}$, reading off the active set
$\Omega=\{(i,j):X_{ij}>10^{-10}\}$ (no entry lies in $(0,10^{-10}]$ on any
instance), and solving the active-set KKT system exactly (the minimum-norm
KKT correction of the iterate when $\mathcal K_\Omega$ is rank deficient, which
keeps $y^\star$ in the dual class the iteration converged to); the result
satisfies $\|T(z^\star)-z^\star\|\le4\cdot10^{-17}$ and lies within
$2\cdot10^{-11}$ of the iterate. The exact block-triangular Jacobian of
Section~\ref{app:quad-ot} was checked against directional differences of the
implemented $T$ at $z^\star$ (agreement to $3\cdot10^{-7}$ with step
$10^{-9}$, i.e., rounding level), and its spectrum was computed by dense
\texttt{eig} ($\dim z=nm+n+m-1\le2599$). Table~\ref{tab:ot-diagnostics} lists
the results; the counts obey $\#\{\lambda{=}1\}=p-\operatorname{rank}\mathcal K_\Omega$,
$\#\{\lambda{=}a\}=|\Omega|-\operatorname{rank}\mathcal K_\Omega$,
$\#\{\lambda{=}0\}=nm-|\Omega|$, $\#\{\text{coupled}\}=2\operatorname{rank}\mathcal K_\Omega$,
and $\operatorname{rank}\mathcal K_\Omega=n+m-\#\{\text{components of }B_\Omega\}$
(Lemma~\ref{lem:connectivity}) exactly. On the small instance $28$ of the $30$
entries are active; stationarity on a fully active rectangle forces
$C_{ij}+C_{kl}-C_{il}-C_{kj}=-\varepsilon(X^\star_{ij}+X^\star_{kl}-X^\star_{il}-X^\star_{kj})$,
which holds to $10^{-18}$ on all $114$ such rectangles, with
$\max|C_{ij}+C_{kl}-C_{il}-C_{kj}|=2.5\cdot10^{-3}<2\varepsilon\min(1/n,1/m)=6.7\cdot10^{-3}$;
this near-additive cost structure is possible because the costs are scaled
by $10^{-3}$ (App.~\ref{app:repro}). For the $n{=}m{=}200$ instance of Section~\ref{sec:exp-pdhg} ($40{,}399$ variables) we found $|\Omega|=394$, $76$ components, $\operatorname{rank}\mathcal K_\Omega=324<399$, and $\delta=7.4\cdot10^{-8}$ (smallest active entry $1.7\cdot10^{-6}$). Dense \texttt{eig} is unnecessary there: the rows of $J$ off $\Omega$ vanish, so the spectrum reduces to a $793{\times}793$ block, and an SVD of $\mathcal K_\Omega$ splits it into the $2{\times}2$ blocks of Section~\ref{app:quad-ot}. The exact spectrum is $1$ ($\times75=p-\operatorname{rank}\mathcal K_\Omega$; the unit eigenspace $\{(0,\delta y):\mathcal K_\Omega^*\delta y=0\}$ was built explicitly and $J$ fixes it to $10^{-16}$), $a$ ($\times70$), $0$ ($\times39{,}606$), and $324$ conjugate pairs of modulus exactly $\sqrt a=0.99951$ with angles in $[0.0034,0.136]$ (dense \texttt{eig} of the reduced block agrees to $3\cdot10^{-14}$). An earlier Arnoldi call on the full $J$ requesting six eigenvalues had returned six eigenvalues from these pairs (three conjugate pairs with angles $0.129$, $0.130$, $0.136$; Ritz residuals $\le3\cdot10^{-11}$); they are genuine eigenvalues but not the largest ones, since all pairs share one modulus and the unit modes are larger. Because $19$ pairs have angles below $\theta_b=\tfrac12\arccos a=0.022$, the criterion of Theorem~\ref{thm:ns} fails on them and the minimax over the non-unit spectrum is $\alpha=0$ ($q(0.02)=0.99903>a=0.99901$): the $1.08\times$ fixed-$\alpha$ gain of Section~\ref{sec:exp-pdhg} at tolerance $10^{-10}$ is a finite-horizon effect, and the fallback of the search to $\alpha=0$ is spectrally correct. Assumption~\ref{assump:local} fails at this fixed point as well.

\begin{table}[h]
\centering\scriptsize
\setlength{\tabcolsep}{2.5pt}
\caption{Active-set diagnostics at $z^\star$ ($p=n+m-1$). $\delta$: strict-complementarity margin of Assumption~\ref{ass:SC}; $s_{\min}$: smallest \emph{positive} singular value of $\mathcal K_\Omega$; coupled modes have modulus exactly $\sqrt a$, angles in radians; ``at $a$/$1$/$0$'': multiplicities of the real eigenvalues; $\alpha^\star_G$: minimax of Corollary~\ref{cor:optimal} over the non-unit spectrum ($10^{-3}$ grid) with its rate, a diagnostic where unit modes exist (Table~\ref{tab:main} uses $0.058$ from this minimax and the full-run grid optima $0.15$, $0.27$).}
\label{tab:ot-diagnostics}
\begin{tabular}{lccccccccc}
\toprule
Instance & $|\Omega|$ & comp. & rank$/p$ & $\delta$ & $s_{\min}$, $s_{\max}$ & coupled: \#, $|\theta|$ & at $a$ / $1$ / $0$ & $\alpha^\star_G$ (rate) \\
\midrule
Quad-OT ($6{\times}5$)   & 28 & 1  & 10/10 & $1.0\cdot10^{-4}$ & 0.756, 3.14 & 20, $[0.23,1.00]$  & 18 / 0 / 2    & 0.058 (0.9886) \\
Quad-OT ($50{\times}50$) & 67 & 41 & 59/99 & $2.5\cdot10^{-7}$ & 0.781, 2.39 & 118, $[0.08,0.24]$ & 8 / 40 / 2433 & 0.165 (0.9967) \\
Iris OT ($50{\times}50$) & 70 & 37 & 63/99 & $9.3\cdot10^{-7}$ & 0.475, 2.22 & 126, $[0.05,0.22]$ & 7 / 36 / 2430 & 0.276 (0.9977) \\
\bottomrule
\end{tabular}
\end{table}

\paragraph{Consequences.}
Assumption~\ref{ass:rank} holds on the small instance only. On the two
$50{\times}50$ instances the active-set graph has $41$ and $37$ connected
components, $\operatorname{rank}\mathcal K_\Omega=59$ and $63<p=99$, and $\kappa$
is undefined ($s_{\max}^2/s_{\min}^2=9.3$ and $21.9$ on the range of
$\mathcal K_\Omega$); Theorem~\ref{thm:quad-ot-explicit} is therefore not
invoked for them. Their Jacobians have $p-\operatorname{rank}\mathcal K_\Omega=40$
and $36$ eigenvalues exactly $1$ with eigenvectors $(0,\delta y)$,
$\mathcal K_\Omega^*\delta y=0$: the directions of non-unique duals, along which
$T$ is locally the identity; $p_\alpha(1)=1$ for every $\alpha$, so no filter
moves them, and Assumption~\ref{assump:local} ($\rho(G)<1$) does not hold at
these fixed points. The remaining spectrum has the same structure as on the
small instance, and the minimax of Corollary~\ref{cor:optimal} over it
($0.165$, $0.276$), a diagnostic only (on the full state space
$q(\alpha)=1$ for every $\alpha$), is within $16$ $T$-calls of the
full-run grid optima used in Table~\ref{tab:main} ($27{,}900$ vs.\ $27{,}884$;
$14{,}986$ vs.\ $14{,}970$). We report these
two rows as empirical results with this consistency check and do not claim
that Theorem~\ref{thm:ns} certifies them. Strict complementarity is also
weak there ($\delta\approx10^{-7}$ vs.\ $10^{-4}$ on the small instance); the
visible consequence, in Figure~\ref{fig:pdgap}, is that on Quad-OT
($50{\times}50$) the residual plateaus near $10^{-4}$ until the active set is
identified after roughly $15{,}000$ $T$-calls, so the probes of
Algorithm~\ref{alg:adaptive} at $T$-call $60$ see a pre-asymptotic iteration
and the acceptance test rejects $\hat\alpha$ (the ``$0$'' in
Table~\ref{tab:main}), whereas on Iris the search locks $\hat\alpha=0.38$.

\section{Power Method Jacobian Analysis}
\label{app:power-method}

We analyze the Jacobian of the power method operator and derive
a necessary and sufficient condition for PAPF acceleration
in terms of the matrix spectrum.

\subsection{Setup and Jacobian analysis}
\label{subsec:pm-setup}

Let $A\in\mathbb{R}^{n\times n}$ be diagonalizable with eigenvalues
$\lambda_1,\dots,\lambda_n$ ordered so that
$\lambda_1>|\lambda_2|\ge\cdots\ge|\lambda_n|$, where $\lambda_1>0$
is simple, real, and dominant.
The power method operator is
\begin{equation}
\label{eq:power-method}
T(v)=\frac{Av}{\|Av\|},
\end{equation}
The unit dominant eigenvectors $\pm v^\star$ ($Av^\star=\lambda_1 v^\star$,
$\|v^\star\|=1$) are fixed points; so is every unit eigenvector of a positive
eigenvalue (for $A=\operatorname{diag}(1,\tfrac12)$, $\pm e_2$ are fixed points
too), but only $\pm v^\star$ are locally attracting. From a starting vector
with a nonzero component along the dominant left eigenvector the power method
converges to one of $\pm v^\star$, the sign being selected by that component,
and we work locally near the chosen $v^\star$. The local rate of the baseline
iteration $v^{k+1}=T(v^k)$ is governed by the gap ratio
$\rho:=|\lambda_2|/\lambda_1<1$; we assume $\lambda_2\neq0$, so that the
angles below are defined.

\begin{proposition}[Jacobian of the power method]
\label{prop:pm-jacobian}
Let $A$ be diagonalizable with eigenvalues
$\lambda_1>\nobreak|\lambda_2|\ge\cdots\ge|\lambda_n|$ and
right eigenvectors $p_1=v^\star,p_2,\dots,p_n$.
The Jacobian of the power method operator at $v^\star$ is
\begin{equation}
\label{eq:pm-jacobian}
G=J_T(v^\star)=\frac{1}{\lambda_1}\bigl(I-v^\star {v^\star}^{\!\top}\bigr)A,
\end{equation}
and has eigenvalues $0,\,\lambda_2/\lambda_1,\,\dots,\,\lambda_n/\lambda_1$.
In particular, $\rho(G)=|\lambda_2|/\lambda_1=\rho$.
\end{proposition}

\begin{proof}
Computing the derivative of $T(v)=Av/\|Av\|$ at $v^\star$:
\[
J_T(v^\star)
=\frac{1}{\|Av^\star\|}\Bigl(I-\frac{Av^\star(Av^\star)^\top}{\|Av^\star\|^2}\Bigr)A
=\frac{1}{\lambda_1}\bigl(I-v^\star{v^\star}^{\!\top}\bigr)A,
\]
since $Av^\star=\lambda_1 v^\star$ and $\|v^\star\|=1$.
To determine the eigenvalues, let $A=PDP^{-1}$ where
$P=[v^\star,p_2,\dots,p_n]$ and
$D=\operatorname{diag}(\lambda_1,\dots,\lambda_n)$.
Write $c_j:=v^{\star\top}p_j$ for the inner products between the
dominant eigenvector and the remaining right eigenvectors.
A direct computation gives
\[
P^{-1}GP
=\frac{1}{\lambda_1}
\begin{pmatrix}
0 & -c_2\lambda_2 & \cdots & -c_n\lambda_n\\
  & \lambda_2 & & \\
  & & \ddots & \\
  & & & \lambda_n
\end{pmatrix},
\]
which is upper triangular with diagonal entries
$0,\,\lambda_2/\lambda_1,\dots,\lambda_n/\lambda_1$.
Since similar matrices share eigenvalues, the claim follows.
\end{proof}

\begin{remark}
The triangular form above is diagonal if and only if $c_j\lambda_j=0$
for all $j\ge 2$; when all $\lambda_j\neq0$ this means $c_j=v^{\star\top}p_j=0$
for all $j\ge 2$, i.e., the dominant eigenvector $v^\star$ is orthogonal to
the invariant subspace $\operatorname{span}\{p_2,\dots,p_n\}$.
This is \emph{strictly weaker} than $A$ being normal: it places no
orthogonality constraint among the subdominant eigenvectors $p_2,\dots,p_n$,
which can still be highly non-orthogonal to one another.
Normality of $A$ ($A^\top\!A=AA^\top$) is a sufficient condition (it
makes the entire eigenbasis orthogonal) but not a necessary one.
For general (possibly non-normal)~$A$, $G$ may be non-normal and its
eigenvectors need not coincide with those of~$A$ (though it can also be
diagonal at $v^\star$ for a non-normal $A$, e.g.\ $A=\bigl[\begin{smallmatrix}1&b\\0&0\end{smallmatrix}\bigr]$
gives $G=0$); the \emph{eigenvalues} are always $\lambda_j/\lambda_1$
regardless of the eigenvector geometry.
\end{remark}

\subsection{Two filtered iterations: on the sphere and in the ambient space}
\label{subsec:pm-sphere}

Because $T$ itself normalizes, $T^2$ maps unit vectors to unit vectors,
but the filtered iterate $\mathsf S_\alpha(v)=\alpha v+(1-\alpha)T^2(v)$ does
not. Two filtered algorithms must therefore be distinguished:
\begin{equation}\label{eq:pm-two-filters}
\mathsf S_\alpha(v)=\alpha v+(1-\alpha)T^2(v)
\quad\text{(ambient)},\qquad
\widetilde{\mathsf S}_\alpha(v)=N\bigl(\mathsf S_\alpha(v)\bigr),\quad N(w)=w/\|w\|
\quad\text{(sphere)}.
\end{equation}
All power-method experiments in this paper use the sphere algorithm
$\widetilde{\mathsf S}_\alpha$: every update, including burn-in steps and
probes of Algorithm~\ref{alg:adaptive}, is followed by renormalization
(checked in the code for $T^2$, relaxed KM, PAPF, the search, and
TKMA on the four power maps of Table~\ref{tab:main}; the numerical Jacobian
of the implemented $T$ at $v^\star$ agrees with $G=P_\star A/\lambda_1$ to
$2\cdot10^{-10}$ there). On those four instances the tangent-space and
ambient minimizers coincide ($\alpha=0.378$, $0.487$, $0.487$, $0.490$ on a
$10^{-3}$ grid) because the radial filtered value $\alpha$ stays below the
tangent maximum ($0.534$, $0.490$, $0.490$, $0.700$); the example below
shows that they can differ, and we reproduced it in code: for $\rho=0.9$
the sphere algorithm at $\alpha=\rho^2/(1+\rho^2)$ converges superlinearly
($8$ $T$-calls to $10^{-12}$), whereas without renormalization the same
$\alpha$ converges at the radial rate $\alpha=0.4475$ per step and the
ambient optimum $\rho^2/(2+\rho^2)$ at $0.288$ ($70$ vs.\ $48$ $T$-calls).
Both maps fix $v^\star$; since $\mathsf S_\alpha(v^\star)=v^\star\neq0$,
$N$ is smooth near $\mathsf S_\alpha(v^\star)$ and $\widetilde{\mathsf S}_\alpha$
is well defined and $C^1$ on a neighborhood of $v^\star$ (we make no claim
about a global domain of definition).
Let $P_\star:=I-v^\star v^{\star\top}$ and $H:=(v^\star)^\perp=T_{v^\star}\mathbb S^{n-1}$.
By Proposition~\ref{prop:pm-jacobian}, $G=P_\star A/\lambda_1$ maps $\mathbb R^n$
into $H$, $Gv^\star=0$, and $H$ is $G$-invariant; the eigenvalues of
$G|_H$ are $\lambda_j/\lambda_1$, $j\ge2$, and the eigenvalue $0$ of $G$ with
eigenvector $v^\star$ is the \emph{radial} mode. Since $DN(v^\star)=P_\star$,
\begin{equation}\label{eq:pm-sphere-jacobian}
D\widetilde{\mathsf S}_\alpha(v^\star)=P_\star\bigl[\alpha I+(1-\alpha)G^2\bigr],
\qquad
D\widetilde{\mathsf S}_\alpha(v^\star)\big|_H=\alpha I_H+(1-\alpha)(G|_H)^2,
\qquad
D\widetilde{\mathsf S}_\alpha(v^\star)v^\star=0,
\end{equation}
because $(\alpha I+(1-\alpha)G^2)h\in H$ for $h\in H$ and
$G^2v^\star=0$. Hence the linearized factors of the two algorithms are
\begin{equation}\label{eq:pm-two-factors}
q_{\mathrm{sph}}(\alpha)=\max_{j\ge2}\bigl|\alpha+(1-\alpha)(\lambda_j/\lambda_1)^2\bigr|,
\qquad
q_{\mathrm{amb}}(\alpha)=\max\bigl\{\alpha,\;q_{\mathrm{sph}}(\alpha)\bigr\},
\end{equation}
the ambient algorithm retaining the radial eigenvalue
$\alpha+(1-\alpha)\cdot0^2=\alpha$ of $D\mathsf S_\alpha(v^\star)=\alpha I+(1-\alpha)G^2$.
The radial mode can bind: for $A=\operatorname{diag}(1,\rho R(\pi/2))$ the
single-pair parameter $\alpha_{\mathrm{pair}}=\rho^2/(1+\rho^2)$ gives
$q_{\mathrm{sph}}(\alpha_{\mathrm{pair}})=0$ (the tangent pair is
annihilated), whereas the ambient algorithm has
$q_{\mathrm{amb}}(\alpha_{\mathrm{pair}})=\alpha_{\mathrm{pair}}>0$ and its optimum is
$\alpha=\rho^2/(2+\rho^2)$ with $q_{\mathrm{amb}}=\rho^2/(2+\rho^2)$.
A zero linearized factor does not mean that the nonlinear iteration
terminates in one step.

\subsection{PAPF acceleration theorem}
\label{subsec:pm-theorem}

Since the eigenvalues of~$G|_H$ are the ratios $\mu_j=\lambda_j/\lambda_1$, $j\ge2$,
the set of dominant modes is
$\mathcal{D}=\{j\ge 2:|\lambda_j|=|\lambda_2|\}$, and the
angle of each dominant mode equals the argument of the corresponding
eigenvalue of~$A$: $\theta_j=\arg(\lambda_j)$ (since
$\lambda_1>0$ is real).
Theorem~\ref{thm:ns} therefore specializes as follows.

\begin{theorem}[PAPF for the power method]
\label{thm:pm-papf}
Let $A\in\mathbb{R}^{n\times n}$ be diagonalizable with
$\lambda_1>|\lambda_2|\ge\cdots\ge|\lambda_n|$, $\lambda_1>0$, $\lambda_2\neq0$,
and let $\rho:=|\lambda_2|/\lambda_1$. Statements (a)--(c) concern the
linearized factor $q_{\mathrm{sph}}(\alpha)$ of the sphere algorithm
$\widetilde{\mathsf S}_\alpha$ at $v^\star$, compared with $\rho(G)^2=\rho^2$ for $T^2$.
\begin{enumerate}
  \item[\textup{(a)}]
    $q_{\mathrm{sph}}(\alpha)<\rho^2$ for some $\alpha\in(0,1)$ if and only if
    \begin{equation}\label{eq:pm-condition}
      \cos\bigl(2\arg(\lambda_j)\bigr)<\rho^2
      \qquad\text{for every } j\in\mathcal{D}.
    \end{equation}
  \item[\textup{(b)}]    If some eigenvalue at the subdominant modulus $|\lambda_2|$ is
    real, then no $\alpha\in(0,1)$ improves the linearized factor over~$T^2$.
    In particular, within this family PAPF cannot improve the local factor
    of the power method for any symmetric (or, more generally,
    real-spectrum) matrix.
  \item[\textup{(c)}]
    If the subdominant eigenvalues form a unique complex conjugate pair
    $\lambda_{2,3}=r_2\,e^{\pm i\phi}$ with $\phi\in(0,\pi)$ and
    $\cos(2\phi)<\rho^2$, and the remaining eigenvalues satisfy
    $|\lambda_j|\le r_{\mathrm{sub}}<r_2$ for $j\ge4$, then the per-mode optimal mixing
    parameter and factor ratio are
    \begin{equation}\label{eq:pm-alpha-opt}
      \alpha^\star
      =\frac{\rho^2(\rho^2-\cos 2\phi)}{|1-\rho^2 e^{2i\phi}|^2},
      \qquad
      \frac{|\sigma^\star|}{\rho^2}
      =\frac{|\!\sin 2\phi|}{|1-\rho^2 e^{2i\phi}|}
      <1,
    \end{equation}    and these are the full-spectrum optima of the sphere algorithm
    (i.e., $q_{\mathrm{sph}}(\alpha^\star)=|\sigma^\star|=\min_{\alpha}q_{\mathrm{sph}}(\alpha)$)
    whenever the subdominant gap
    condition~\eqref{eq:alpha-sub} of Corollary~\ref{cor:unique-dom} holds
    for the tangent spectrum $\{\lambda_j/\lambda_1:\,j\ge4\}$. A simple
    closed-form sufficient condition is $r_{\mathrm{sub}}^2/\lambda_1^2<|\sigma^\star|$
    together with
    $\alpha^\star\le(|\sigma^\star|-r_{\mathrm{sub}}^2/\lambda_1^2)/(1-r_{\mathrm{sub}}^2/\lambda_1^2)$.
    As $\rho\to 1^-$ (eigenvalue gap closing), the single-mode factor ratio
    converges to $|\!\cos\phi|$.
  \item[\textup{(d)}]
    For the ambient algorithm $\mathsf S_\alpha$ the criterion of (a) is
    unchanged, but the radial eigenvalue $\alpha$ enters the minimax:
    $q_{\mathrm{amb}}(\alpha)=\max\{\alpha,q_{\mathrm{sph}}(\alpha)\}$, and
    under the gap condition of (c), the closed form of (c) is the ambient
    optimum iff $\alpha^\star\le|\sigma^\star|$.
\end{enumerate}
\end{theorem}

\begin{proof}
By~\eqref{eq:pm-sphere-jacobian}, $q_{\mathrm{sph}}(\alpha)=\rho(\alpha I_H+(1-\alpha)(G|_H)^2)$
and $\rho(G|_H)=\rho(G)=\rho$, so Theorem~\ref{thm:ns}, whose proof uses only
the spectrum of the linearization, applies to $G|_H$ with eigenvalues
$\mu_j=\lambda_j/\lambda_1$, $j\ge2$, and gives~(a); the local $R$-linear
convergence of $\widetilde{\mathsf S}_\alpha$ near $v^\star$ at any rate
above $q_{\mathrm{sph}}(\alpha)$ follows from the general local theory
applied to $\widetilde{\mathsf S}_\alpha$ as a $C^1$ map on $\mathbb R^n$ with
$\rho(D\widetilde{\mathsf S}_\alpha(v^\star))=q_{\mathrm{sph}}(\alpha)$.
For part~(b), if $\lambda_j\in\mathbb{R}$ then
$\arg(\lambda_j)\in\{0,\pi\}$, giving
$\cos(2\arg(\lambda_j))=1>\rho^2$, so condition~\eqref{eq:pm-condition}
fails.
Part~(c) follows from Corollary~\ref{cor:unique-dom} applied to $G|_H$ and
from Corollary~\ref{cor:asymptotic}. For part~(d), $D\mathsf S_\alpha(v^\star)=\alpha I+(1-\alpha)G^2$
has the additional eigenvalue $\alpha$ on the radial eigenvector $v^\star$
(Proposition~\ref{prop:pm-jacobian}), which yields~\eqref{eq:pm-two-factors};
the closed form of (c) minimizes $q_{\mathrm{amb}}$ iff the radial value
$\alpha^\star$ does not exceed $|\sigma^\star|$.
\end{proof}

\paragraph{Classification of matrices.}
Theorem~\ref{thm:pm-papf} yields a simple diagnostic for whether PAPF
can improve the local factor of the power method for a given matrix,
with $\theta_b:=\tfrac12\arccos\rho^2$ the boundary angle of the
acceleration region (modes near $\pi$ are relaxed KM's regime,
Proposition~\ref{prop:km}):

\begin{center}
\renewcommand{\arraystretch}{1.3}
\small
\begin{tabular}{lcc}
  \toprule
  Matrix type & Subdominant spectrum & PAPF outcome \\
  \midrule
  Symmetric / Hermitian
    & All real & No acceleration \\
  Real spectrum (e.g., triangular)
    & All real & No acceleration \\
  Non-symmetric, real $\lambda_2$
    & Real at subdominant modulus & No acceleration \\  Non-sym., complex $\lambda_2$, $\phi\notin(\theta_b,\pi-\theta_b)$
    & outside the region & No improvement \\
  Non-sym., complex $\lambda_2$, $\phi$ just inside
    & near the boundary & Small improvement \\
  Non-sym., complex $\lambda_2$, $\phi$ near $\pi/2$    & $\phi$ near $\pi/2$ & Conditional (see note) \\  \bottomrule
\end{tabular}
\end{center}
The last row is conditional: every dominant mode must satisfy
condition (ii) of Theorem~\ref{thm:ns}, and the single-pair value becomes the
full-spectrum factor only under the gap condition of
Theorem~\ref{thm:pm-papf}(c). For $A=\operatorname{diag}(1,0.99R(\pi/2),0.9899)$
the tangent-space minimax is $\alpha^\star_G=(r-t)/(2+r-t)=9.9\cdot10^{-5}$
with $r=0.99^2$, $t=0.9899^2$, and $q^\star/q(0)=0.9998$: the pair could be
annihilated, but the real mode $0.9899$ leaves almost no full-spectrum gain.
\subsection{Applications and examples}
\label{subsec:pm-examples}

The power method with complex subdominant eigenvalues arises naturally
in several settings:

\begin{enumerate}
  \item \textbf{Non-reversible Markov chains.}
    The stationary distribution of a Markov chain with transition matrix
    $P$ can be computed via the power method on~$P^\top$.
    The dominant eigenvalue is $\lambda_1=1$ (Perron root), and
    $\rho=|\lambda_2|$ is the subdominant modulus, so the baseline
    convergence rate is~$|\lambda_2|$.
    For \emph{reversible} chains (satisfying detailed balance),
    $P$ is self-adjoint with respect to the stationary measure, so all
    eigenvalues are real and PAPF offers no improvement.    For \emph{non-reversible} chains---such as directed random walks on
    cyclic graphs, asymmetric queueing networks, or MCMC with
    non-reversible proposals---the subdominant eigenvalues can be
    complex, and PAPF improves the local factor when
    $\cos(2\phi)<|\lambda_2|^2$ where $\phi=\arg(\lambda_2)$, i.e., when
    $\tfrac12\arccos|\lambda_2|^2<\phi<\pi-\tfrac12\arccos|\lambda_2|^2$.
    The Euclidean normalization of~\eqref{eq:power-method} produces a unit
    vector; the stationary distribution is obtained by fixing the sign and
    renormalizing to unit sum, and intermediate iterates are not
    probability vectors.

  \item \textbf{PageRank computation.}
    The Google matrix $M=d\,S+(1-d)\,\tfrac{1}{n}\mathbf{1}\mathbf{1}^\top$
    (with damping factor $d\approx 0.85$ and column-stochastic link
    matrix~$S$) has $\lambda_1=1$ and all other eigenvalues satisfy
    $|\lambda_j|\le d$.
    For web graphs with cyclic link structure the subdominant eigenvalues
    can be complex.    When the subdominant pair has modulus $|\lambda_2|=d$, the PAPF condition becomes $\cos(2\phi)<d^2$, i.e., $\tfrac12\arccos(d^2)<\phi<\pi-\tfrac12\arccos(d^2)$ ($21.9^\circ<\phi<158.1^\circ$ for $d=0.85$; for $|\lambda_2|<d$, replace $d$ by $|\lambda_2|$); with several dominant modes each must satisfy it.

  \item \textbf{Non-self-adjoint operators.}    Discretizations of convection-diffusion operators, linearized
    Navier--Stokes equations, and stability operators for dynamical
    systems yield non-symmetric matrices whose subdominant eigenvalues
    can be complex. Our experiment for this setting uses a
    synthetic nonnormal matrix with a prescribed spectrum
    (App.~\ref{app:repro}), not a PDE discretization.
\end{enumerate}

Section~\ref{sec:exp-nonFNE} tests instances of the first two settings and
the synthetic surrogate of the third.

\section{Reproducibility Details}
\label{app:repro}

All experiments use MATLAB R2024a on a standard laptop (Intel Core i9-9880H at $2.3$\,GHz, $16$\,GB RAM, macOS); each experiment completes in under 5 minutes.
Random seeds are fixed: seed~42 for power method, Markov chain, PageRank, the nonnormal synthetic matrix, and OT experiments; seed~7 for the complex-dominant operator.
Convergence tolerance is $10^{-12}$ on the residual for the synthetic and OT instances, except the small OT instance, which uses $\|z-z^\star\|\le10^{-14}$, and $10^{-14}$ for the power-method family; each method runs until tolerance or until its budget is exhausted: per-instance iteration budgets for the AA, Halpern, and inertial runners and the instance step budget for TKMA (listed in App.~\ref{app:supp-baselines}); for capped runs the tables report the budget in $T$-calls, marked $\dagger$.
Empirical rates are estimated by log-linear regression on the last 50--200 residual values.
The adaptive search uses $K_{\mathrm{burn}}=30$, $K_{\mathrm{probe}}=5$, $\delta=0.005$, and the acceptance margin $\delta_{\mathrm{acc}}=0.02$ for every Table~\ref{tab:main} run; Section~\ref{sec:exp-boundary} and App.~\ref{app:supp-ablation} vary these settings deliberately and say so. The tail rates $0.475$ on the invariant parabola and $0.867$ off it stated in Remark~\ref{rem:nonlinear-counterexample} are both measured under the residual $r_k=\|T(z^k)-z^k\|$.

\subsection{Instance generation parameters}
\label{subsec:instance-setup}

We list the explicit construction of every operator/instance used
in Section~\ref{sec:experiments}, so that all results can be regenerated
from scratch.

\paragraph{Toy linear ($\mathbb{R}^3$).}
$T(z)=Az$ with
$A=\operatorname{blkdiag}\bigl(r\,R(\theta),\,\rho_{\mathrm{slow}}\bigr)$,
$r=0.98$, $\theta=\pi/2$, $\rho_{\mathrm{slow}}=0.8$, where
$R(\theta)$ is the $2\times 2$ rotation by~$\theta$.
Initial vector $z^0=(1,1,1)^\top$ (deterministic, not normalized).

\paragraph{Complex-dominant ($\mathbb{R}^{50}$).}
$A=\operatorname{blkdiag}\bigl(r_j\,R(\pi/2)\bigr)_{j=1}^{25}$ with
moduli $r_j$ uniformly spaced from $r_1=0.99$ down to $r_{25}=0.70$ (so all 25 conjugate
pairs sit at angle $\pi/2$ with distinct radii).
Initial state drawn from a standard Gaussian under \texttt{rng(7,'twister')},
not normalized.

\paragraph{Generic power method ($\mathbb{R}^{8\times 8}$).}
$A=PD_{\mathrm{real}}P^{-1}$ with
\[
D_{\mathrm{real}}=\operatorname{blkdiag}\bigl(1,\;0.99\,R(\pi/3),\;
\operatorname{diag}(\lambda_4,\dots,\lambda_8)\bigr),\quad
(\lambda_4,\dots,\lambda_8)=(0.5,0.3,0.2,0.1,0.05).
\]
Here $D_{\mathrm{real}}$ is the real Schur (block-diagonal) form
encoding the prescribed eigenvalues
$\{1,\,0.99\,e^{\pm i\pi/3},\,\lambda_4,\dots,\lambda_8\}$;
the complex pair appears as a $2\times 2$ rotation block, not a scalar
diagonal entry. The similarity transform $P$ is drawn from a standard
Gaussian under \texttt{rng(42,'twister')} and resampled until
$|\det P|\ge 0.1$ (the $30{\times}30$ synthetic instance below uses $\operatorname{cond}(P)\le100$).
Initial vector: standard Gaussian unit vector, drawn after $P$ from the same stream.

\paragraph{Non-reversible 3-state Markov chain ($n=3$).}
Cyclic permutation $C$ on three states ($C e_1=e_2$, $C e_2=e_3$,
$C e_3=e_1$), Google-style mixture
$P=(1-d)/n\cdot \mathbf{1}\mathbf{1}^\top + d\,C$ with damping
$d=0.98$.
We run the power method on $A=P^\top$ (left-eigenvector form);
its eigenvalues are $\{1,\,d\,e^{\pm 2\pi i/3}\}$,
so $\rho=d=0.98$ and $\theta=120^\circ$.
Initial state $v_0=|N(0,I_3)|/\|\cdot\|$ under \texttt{rng(42,'twister')}.

\paragraph{Clustered PageRank graph ($n=15$).}
A directed ring of three clusters of $5$~nodes each: every node in
cluster~$c\in\{0,1,2\}$ has an outgoing edge to every node in cluster
$(c+1)\bmod 3$ (so each node has exactly $5$ out-links and the link
matrix is column-stochastic with full block structure).
Google matrix $M=d\,S+(1-d)/n\cdot\mathbf{1}\mathbf{1}^\top$ with
\emph{damping factor $d=0.98$}; the dominant non-Perron pair sits at
$d\,e^{\pm 2\pi i/3}$, giving $\rho=0.98$ and $\theta=120^\circ$.
Initial state $v_0=N(0,I_{15})/\|\cdot\|$ under \texttt{rng(42,'twister')}.
We use $d=0.98$ rather than the commonly cited web-search value
$d\approx 0.85$ of Appendix~\ref{app:power-method}, item~2 in order
to push the dominant modulus close to~$1$ and make the baseline
iteration challenging; PAPF accelerates for any $d$ satisfying $\cos(2\theta)<d^2$, which holds for every $d>0$ at $\theta=120^\circ$ since $\cos2\theta=-\tfrac12$.

\paragraph{Nonnormal synthetic matrix with $\theta=\pi/4$ ($\mathbb{R}^{30\times 30}$; a surrogate for convection--diffusion-type spectra, not a PDE discretization).}
$A=PD_{\mathrm{real}}P^{-1}$ with
$D_{\mathrm{real}}=\operatorname{blkdiag}\bigl(1,\,0.99\,R(\pi/4),\,
\operatorname{diag}(\lambda_4,\dots,\lambda_{30})\bigr)$
and $\lambda_4,\dots,\lambda_{30}$ equispaced from $0.60$ down to $0.10$.
Again $D_{\mathrm{real}}$ is a real Schur (block-diagonal) form so
that the complex pair $0.99\,e^{\pm i\pi/4}$ is realized as a
$2\times 2$ rotation block.
$P$ is drawn from $N(0,I)$ under \texttt{rng(42,'twister')} and
resampled until $\operatorname{cond}(P)\le 100$.
Initial vector as for the $8{\times}8$ matrix.

\paragraph{Quad-OT (small).}
$n=6$, $m=5$; source points $x_i\sim\tfrac12N(0,I_2)$ and target points
$y_j\sim\tfrac12N(0,I_2)+(1,1)$ under \texttt{rng(42,'twister')}; cost
$C_{ij}=10^{-3}\|x_i-y_j\|_2^2$ (entries in $[1.6\cdot10^{-4},7.4\cdot10^{-3}]$);
uniform marginals $\mathbf a=\mathbf 1/6$, $\mathbf b=\mathbf 1/5$;
$\varepsilon=0.02$; stability stepsizes
$\tau=\sigma=0.99/s_{\max}(\mathcal K_r)=0.3066$ ($a=0.9939$).
Warm start $z^0=z^\star+10^{-6}\xi$ with $\xi\sim N(0,I)$ under
\texttt{rng(7)}, where $z^\star$ is the active-set KKT solution
(App.~\ref{app:ot-diagnostics}); this is why the instance stops on
$\|z-z^\star\|\le10^{-14}$ rather than on the residual.

\begin{figure}[htbp]
  \centering
  \includegraphics[width=0.72\textwidth]{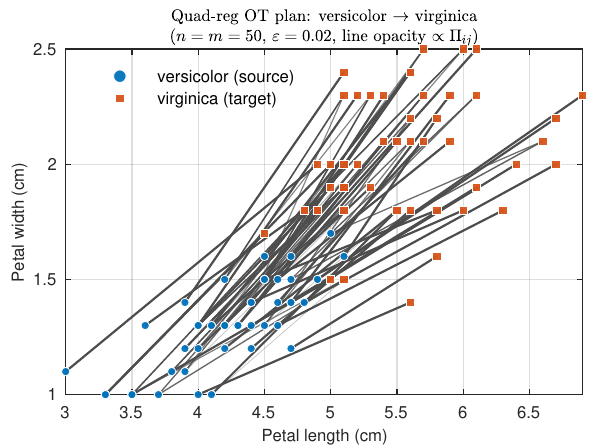}
  \caption{Converged quadratically regularized OT plan (versicolor~$\to$~virginica), projected onto petal features. Each line connects a source sample~$x_i$ to a target sample~$y_j$ with $nX_{ij}\ge 0.10$; line opacity and width scale with $X_{ij}$ (the figure's $\Pi_{ij}$ legend label corresponds to $X_{ij}$ in the main text). The plan concentrates mass on nearby targets in the overlap region; a few extreme virginica samples (upper right) receive only below-threshold mass and therefore have no incoming line.}
  \label{fig:iris-ot-transport}
\end{figure}

\paragraph{Quad-OT (large) and Iris OT.}
Quad-OT (large): $n=m=50$ source points $x_i\sim N(0,I_2)$ and target
points $y_j\sim N(0,I_2)+(3,3)$ under \texttt{rng(42,'twister')};
squared-Euclidean cost normalized to unit maximum,
$C_{ij}=\|x_i-y_j\|_2^2/\max_{kl}\|x_k-y_l\|_2^2$; uniform marginals
$\mathbf a=\mathbf b=\mathbf 1/n$; $\varepsilon=0.02$.
Iris OT: all $50$ \emph{versicolor} samples (source) and all $50$
\emph{virginica} samples (target) of the Fisher Iris
dataset~\citep{fisher1936iris,anderson1935irises} (the converged plan is
shown in Fig.~\ref{fig:iris-ot-transport}); each sample is the $4$-vector of
sepal length, sepal width, petal length, petal width, z-scored across the
pooled $100$ samples; cost $C_{ij}=\|x_i-y_j\|_2^2/\max_{kl}\|x_k-y_l\|_2^2$
in standardized units; $\mathbf a=\mathbf b=\mathbf 1/n$; $\varepsilon=0.02$.
Both instances use the stability stepsizes
$\tau=\sigma=0.99/s_{\max}(\mathcal K_r)$ and the cold start
$X^0=\mathbf 1/(nm)$, $y^0=0$ (the uniform plan, which is feasible).

\paragraph{Search hyperparameters.}
All Table~\ref{tab:main} runs of the search use the defaults
$K_{\mathrm{burn}}=30$, $K_{\mathrm{probe}}=5$, $\delta=0.005$, $\delta_{\mathrm{acc}}=0.02$, with
power-method runs additionally renormalizing the iterate to the unit
sphere after each step (\texttt{renorm=true}).

\begin{figure}[htbp]
  \centering
  \includegraphics[width=\textwidth]{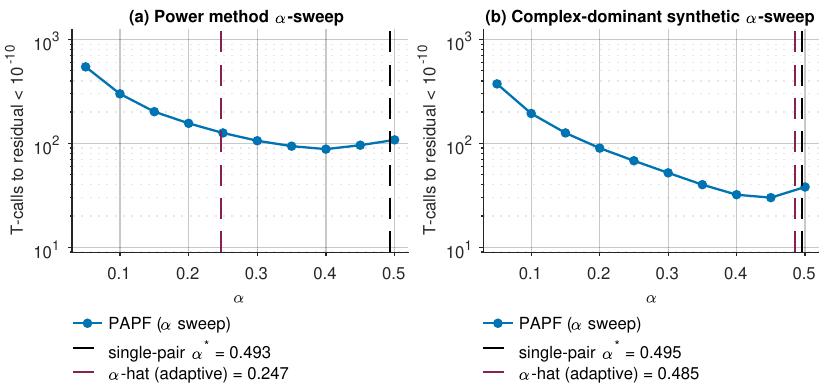}
  \caption{\textbf{$\alpha$-sweep, T-calls to tolerance $10^{-10}$.}
    (a)~Power method ($\rho=0.99$, $\theta=\pi/3$): the empirical minimum sits near $\alpha\approx 0.4$, consistent with the minimax optimum $0.38$ of Table~\ref{tab:main}, between the selection of the search, $\hat\alpha=0.247$ (red dashed; ``adaptive'' in the legend), and the single-pair closed form~\eqref{eq:alpha-opt}, $\alpha=0.493$ (black dashed); the landscape is shallow on the right half, so the choice of the search still beats $T^2$ by nearly $10\times$.
    (b)~Complex-dominant synthetic ($d=50$, $\theta=\pi/2$, $r_j\in[0.70,0.99]$): a descent to a minimum near $\alpha\approx0.45$ (minimax optimum $0.42$), where the $\theta=\pi/2$ structure enables near-perfect annihilation of the dominant pair; the selection of the search lands nearby.}
  \label{fig:alpha-sweep}
\end{figure}

The nine-instance summary (spectra, best fixed parameters, and $T$-call counts) is Table~\ref{tab:main} in the main text. Its ``best fixed $\alpha$'' is the minimax optimum of Corollary~\ref{cor:optimal} over the full computed spectrum for the small OT, power-method, and synthetic instances, and the full-run grid optimum ($0.01$ step) for the two $50{\times}50$ OT instances, whose spectra were computed afterward and give $0.165$ and $0.276$ (App.~\ref{app:ot-diagnostics}); it is not the single-pair closed form~\eqref{eq:alpha-opt}, which ignores subdominant modes; the two differ whenever a subdominant mode becomes dominant after filtering (e.g., $\alpha=0.14$ rather than $0.49$ on the toy instance). Figure~\ref{fig:alpha-sweep} shows full-run sweeps over $\alpha$ on two of the instances.

\section{Proofs of Main Results}
\label{app:proofs}

\begin{proof}[Proof of Proposition~\ref{prop:averaged}]
\textbf{Parts 1--2.} Since $T$ is FNE ($\tfrac12$-averaged), the composition rule for averaged operators gives that $T^2$ is $\tfrac23$-averaged (hence nonexpansive). Then $\mathsf S_\alpha=\alpha I+(1-\alpha)T^2$ is a convex combination of the (vacuously) $0$-averaged identity and the $\tfrac23$-averaged $T^2$, so the convex-combination rule yields averagedness constant $\alpha\cdot 0+(1-\alpha)\cdot\tfrac23=\tfrac{2(1-\alpha)}{3}\in(0,\tfrac23)$.
\textbf{Part 3: $\operatorname{Fix}\mathsf S_\alpha=\operatorname{Fix}T$.} $(\supseteq)$ is immediate: $Tx=x$ implies $T^2x=x$ and $\mathsf S_\alpha x=x$. $(\subseteq)$ If $\mathsf S_\alpha x=x$ then $T^2x=x$. Let $y=Tx$; then $Ty=T^2x=x$. The FNE inequality with $u=x,v=y$ gives $\|y-x\|^2=\|Tx-Ty\|^2\le\langle Tx-Ty,x-y\rangle=-\|y-x\|^2$, so $y=x$, i.e.\ $Tx=x$.
\end{proof}

\paragraph{Uniqueness of the fixed point under Assumption~\ref{assump:local}.}
Let $T$ be nonexpansive in the norm of some inner product (in particular, FNE) and let Assumption~\ref{assump:local} hold. Then $\operatorname{Fix}T=\{z^\star\}$, so the limit in Theorem~\ref{thm:global} is the $z^\star$ of the local analysis. Indeed, let $y\in\operatorname{Fix}T$, $t\in[0,1]$, and $w=z^\star+t(y-z^\star)$. Then $\|Tw-z^\star\|\le\|w-z^\star\|=t\|y-z^\star\|$ and $\|Tw-y\|\le\|w-y\|=(1-t)\|y-z^\star\|$, so equality holds in the triangle inequality $\|y-z^\star\|\le\|y-Tw\|+\|Tw-z^\star\|$ and in both bounds; in the norm of an inner product this places $Tw$ on the segment $[z^\star,y]$ at distance $t\|y-z^\star\|$ from $z^\star$, i.e., $Tw=w$. Differentiating $T\bigl(z^\star+t(y-z^\star)\bigr)=z^\star+t(y-z^\star)$ at $t=0$ gives $G(y-z^\star)=y-z^\star$, and $\rho(G)<1$ forces $y=z^\star$.

\begin{proof}[Proof of Lemma~\ref{lem:single-mode}]
PAPF produces the eigenvalue
$\sigma(\alpha) = \alpha + (1-\alpha)\,\rho^2\,e^{2i\theta}$.
A direct computation gives
\begin{equation}\label{eq:mod-sq}
  |\sigma|^2
  = \alpha^2 + 2\alpha(1-\alpha)\,\rho^2\cos 2\theta
    + (1-\alpha)^2\,\rho^4,
\end{equation}
which factors as
\begin{equation}\label{eq:key-factor}
  |\sigma|^2 - \rho^4
  \;=\; \alpha\!\Bigl[\,
    \alpha\,\underbrace{\bigl|1-\rho^2 e^{2i\theta}\bigr|^2}_{=:\,A\,>\,0}
    + \underbrace{2\rho^2\bigl(\cos 2\theta - \rho^2\bigr)}_{=:\,B}
  \Bigr].
\end{equation}

\medskip\noindent
\textbf{Part~(a).}
For $\alpha > 0$, $|\sigma|^2 < \rho^4$ iff $\alpha A + B < 0$.
If $\cos 2\theta \ge \rho^2$ then $B\ge 0$, so $\alpha A + B > 0$ for
all $\alpha > 0$ and PAPF cannot beat $T^2$.
If $\cos 2\theta < \rho^2$ then $B < 0$, and $\alpha A + B < 0$ for
$\alpha < -B/A > 0$.

\medskip\noindent
\textbf{Part~(b).}
From~\eqref{eq:mod-sq}, $f(\alpha):=|\sigma(\alpha)|^2$ is a quadratic
in~$\alpha$ with positive leading coefficient $A > 0$.
Setting $f'(\alpha)=0$ gives
$\alpha^\star = -B/(2A) = \rho^2(\rho^2-\cos 2\theta)/|1{-}\rho^2 e^{2i\theta}|^2$.
Since $\cos 2\theta < \rho^2$, we have $\alpha^\star > 0$.
To verify $\alpha^\star < 1$: expanding $|1-\rho^2 e^{2i\theta}|^2=1-2\rho^2\cos 2\theta+\rho^4$, the inequality
$\rho^2(\rho^2-\cos 2\theta)<|1-\rho^2 e^{2i\theta}|^2$
simplifies to $0<|1-\rho^2 e^{2i\theta}|^2-\rho^2(\rho^2-\cos 2\theta)=1-\rho^2\cos 2\theta$, which holds since $\rho^2\cos 2\theta\le\rho^2<1$.
From part~(a), $|\sigma|^2 < \rho^4$ iff $\alpha < -B/A = 2\alpha^\star$.

\medskip\noindent
\textbf{Part~(c).}
Substituting $\alpha^\star$ into $f$:
$f(\alpha^\star) = \rho^4 - B^2/(4A)
= \rho^4\bigl(1 - (\rho^2{-}\cos 2\theta)^2/|1{-}\rho^2 e^{2i\theta}|^2\bigr)$.
The numerator simplifies via
$|1{-}\rho^2 e^{2i\theta}|^2 - (\rho^2{-}\cos 2\theta)^2
= \sin^2 2\theta$,
giving $|\sigma^\star| = \rho^2|\sin 2\theta|/|1{-}\rho^2 e^{2i\theta}|$.
Since $\sin^2 2\theta = |1{-}\rho^2 e^{2i\theta}|^2 - (\rho^2{-}\cos 2\theta)^2$ and $\cos2\theta\neq\rho^2$ by hypothesis, $|\sin 2\theta| < |1{-}\rho^2 e^{2i\theta}|$, so the ratio is strictly less than~$1$.
\end{proof}

\begin{proof}[Proof of Theorem~\ref{thm:ns}]
\textbf{(ii)~$\Rightarrow$~(i).}
By Lemma~\ref{lem:single-mode}(b), each dominant mode $j\in\mathcal D$ satisfies $|\alpha + (1-\alpha)\mu_j^2| < \rho^2$ for $\alpha < 2\,\alpha^\star(\rho,\theta_j)$.
For subdominant modes ($r_j < \rho$), the triangle inequality gives
$|\alpha + (1-\alpha)\mu_j^2| \le \alpha + (1-\alpha)r_j^2 < \rho^2$
for $\alpha < (\rho^2 - r_j^2)/(1-r_j^2)$.
Any $\alpha$ smaller than
$\min\bigl(\min_{j\in\mathcal D}2\,\alpha^\star(\rho,\theta_j),\,
\min_{j\notin\mathcal D}(\rho^2 - r_j^2)/(1-r_j^2)\bigr)$
satisfies $\rho(\alpha I + (1-\alpha)G^2) < \rho^2$.

\medskip\noindent
\textbf{$\lnot$(ii)~$\Rightarrow$~$\lnot$(i).}
If some $j_0\in\mathcal D$ has $\cos(2\theta_{j_0}) \ge \rho^2$,
then Lemma~\ref{lem:single-mode}(a) gives
$|\alpha + (1-\alpha)\mu_{j_0}^2| \ge \rho^2$ for all $\alpha > 0$,
so $\rho(\alpha I + (1-\alpha)G^2) \ge \rho^2$.
\end{proof}

\begin{corollary}[Optimal mixing parameter and acceleration ratio]
\label{cor:optimal}
Under the equivalent conditions of Theorem~\ref{thm:ns}, the optimal mixing parameter for the full operator is
\begin{equation}\label{eq:alpha-minimax}
  \alpha^\star_G \;=\; \operatorname*{arg\,min}_{\alpha\in(0,1)}\;\max_{j}\;|\alpha + (1-\alpha)\mu_j^2|,
\end{equation}
which is a one-dimensional convex problem (Proposition~\ref{prop:unimodal} below); a minimizer exists on the compact interval $[0,1]$, and since $\varphi(0)=\rho^2$, $\varphi(1)=1$, and $\varphi<\rho^2$ near $0^+$, every minimizer lies in $(0,1)$.  The PAPF acceleration ratio for the full operator is
\begin{equation}\label{eq:acc-ratio-full}
  \frac{\rho\!\bigl(\alpha^\star_G I + (1-\alpha^\star_G)G^2\bigr)}{\rho^2}\;<\;1.
\end{equation}
Moreover, PAPF beats $T^2$ for all $\alpha$ in an interval $(0,\bar\alpha)$ with $\bar\alpha>0$.
\end{corollary}

\begin{remark}[Bounds on $\alpha^\star$]
\label{rem:alpha-bounds}
The single-mode optimum satisfies $0<\alpha^\star(\rho,\theta)\le\rho^2/(1+\rho^2)\le\tfrac12$ for all $\theta$ with $\cos2\theta<\rho^2$ (where it is defined), with equality in the first upper bound iff $\theta=\pi/2$, so the optimal mixing parameter is always moderate ($\le\tfrac12$).
\end{remark}

\begin{lemma}[Full-spectrum search interval and uniqueness]
\label{lem:search-interval}
Let $\varphi(\alpha)=\max_j|\alpha+(1-\alpha)\mu_j^2|$ with $|\mu_j|\le\rho<1$.
Each $f_j(\alpha):=|\alpha+(1-\alpha)\mu_j^2|^2=|1-\mu_j^2|^2\alpha^2+2(\operatorname{Re}\mu_j^2-|\mu_j|^4)\alpha+|\mu_j|^4$
is a strictly convex quadratic whose unconstrained minimizer
$\alpha_j=(|\mu_j|^4-\operatorname{Re}\mu_j^2)/|1-\mu_j^2|^2$ satisfies
$\alpha_j\le|\mu_j|^2/(1+|\mu_j|^2)\le\rho^2/(1+\rho^2)$. Hence every $f_j$,
and therefore $\varphi$, is nondecreasing on $[\rho^2/(1+\rho^2),1]$, and
every minimizer of $\varphi$ over $[0,1]$ lies in
$[0,\rho^2/(1+\rho^2)]\subset[0,\tfrac12]$. Moreover $\varphi^2=\max_jf_j$
is strongly convex with modulus $2\min_j|1-\mu_j^2|^2>0$, so the minimizer
$\alpha^\star_G$ is unique. These statements concern the exact spectral
objective, not the finite-probe objective of Algorithm~\ref{alg:adaptive}.
\end{lemma}

\begin{proof}
Expanding $|\alpha(1-\mu_j^2)+\mu_j^2|^2$ gives the quadratic, whose
minimizer is $\alpha_j$; writing $\mu_j=re^{i\theta}$ and $c=\cos2\theta$,
$\alpha_j=r^2(r^2-c)/(1-2r^2c+r^4)$, which is decreasing in $c$ (its
derivative in $c$ has the sign of $r^4-1<0$) and hence at most its value
$r^2/(1+r^2)$ at $c=-1$. The maximum of finitely many quadratics with a
common strong-convexity modulus is strongly convex with that modulus.
\end{proof}

\begin{proof}[Proof of Corollary~\ref{cor:optimal}]
The function $\varphi(\alpha) := \max_j|\alpha + (1-\alpha)\mu_j^2|$
is a pointwise maximum of convex functions of~$\alpha$, hence convex.
We show $\varphi(\alpha) < \rho^2$ for all sufficiently small
$\alpha > 0$.  For each dominant mode $j\in\mathcal D$,
Lemma~\ref{lem:single-mode}(b) gives
$|\alpha + (1{-}\alpha)\mu_j^2| < \rho^2$ for
$\alpha < 2\,\alpha^\star(\rho,\theta_j)$.
For each subdominant mode ($r_j < \rho$),
$|\alpha + (1{-}\alpha)\mu_j^2| \le \alpha + (1{-}\alpha)r_j^2 < \rho^2$
for $\alpha < (\rho^2 - r_j^2)/(1 - r_j^2)$.
Hence $\varphi(\alpha) < \rho^2$ for $\alpha\in(0,\alpha_0)$ with
\[
  \alpha_0 \;=\; \min\!\Bigl(
    \min_{j\in\mathcal D}2\,\alpha^\star(\rho,\theta_j),\;\;
    \min_{j\notin\mathcal D}\frac{\rho^2 - r_j^2}{1 - r_j^2}
  \Bigr) \;>\; 0.
\]
Since $\varphi$ is convex with $\varphi(0) = \rho^2$ and
$\varphi(\alpha) < \rho^2$ on $(0,\alpha_0)$, the minimizer
$\alpha^\star_G\in(0,1)$ achieves $\varphi(\alpha^\star_G) < \rho^2$,
establishing~\eqref{eq:acc-ratio-full}.
The interval of improvement is
$\bar\alpha = \sup\{\alpha\in(0,1):\varphi(\alpha)<\rho^2\} \ge \alpha_0 > 0$.
\end{proof}

\begin{corollary}[Unique dominant pair]
\label{cor:unique-dom}
Suppose $G$ has a unique dominant conjugate pair
$\mu,\bar\mu = \rho\,e^{\pm i\theta}$ ($\theta\in(0,\pi)$)
satisfying condition~\textup{(ii)} of Theorem~\ref{thm:ns}, with all other eigenvalues satisfying
$|\mu_j| \le r_{\mathrm{sub}} < \rho$, and let
$|\sigma^\star|=\rho^2|\sin 2\theta|/|1-\rho^2 e^{2i\theta}|$ denote the
single-mode optimum from Lemma~\ref{lem:single-mode}(c).
If
\begin{equation}\label{eq:alpha-sub}
  \bigl|\alpha^\star(\rho,\theta)+(1-\alpha^\star(\rho,\theta))\,\mu_j^2\bigr|
  \;\le\; |\sigma^\star|
  \qquad\text{for every subdominant eigenvalue }\mu_j,
\end{equation}
then $\alpha^\star_G = \alpha^\star(\rho,\theta)$ and the PAPF spectral radius
and acceleration ratio equal the single-mode optima:
\[
  \rho\!\bigl(\alpha^\star_G I + (1-\alpha^\star_G)G^2\bigr)
  \;=\; \frac{\rho^2\,|\!\sin 2\theta|}
              {|1-\rho^2 e^{2i\theta}|},  \qquad
  \frac{\rho\bigl(\alpha^\star_G I + (1-\alpha^\star_G)G^2\bigr)}{\rho^2}
  \;=\; \frac{|\!\sin 2\theta|}{|1-\rho^2 e^{2i\theta}|}.
\]
A simple closed-form sufficient condition that implies~\eqref{eq:alpha-sub} is
\begin{equation}\label{eq:alpha-sub-suff}
  r_{\mathrm{sub}}^2<|\sigma^\star|
  \quad\text{and}\quad
  \alpha^\star(\rho,\theta)
  \;\le\; \frac{|\sigma^\star|-r_{\mathrm{sub}}^2}{1-r_{\mathrm{sub}}^2}.
\end{equation}
\end{corollary}

\begin{remark}[On the gap requirement~\eqref{eq:alpha-sub}]
\label{rem:cor3-condition}
The looser condition $\alpha^\star(\rho,\theta)<(\rho^2-r_{\mathrm{sub}}^2)/(1-r_{\mathrm{sub}}^2)$ only guarantees that the filtered subdominant modes contract \emph{below the unfiltered dominant rate} $\rho^2$, not below the new accelerated rate $|\sigma^\star|<\rho^2$. When some filtered subdominant mode lands strictly between $|\sigma^\star|$ and $\rho^2$, it becomes the new spectral bottleneck and the global minimax minimizer $\alpha^\star_G$ shifts away from $\alpha^\star(\rho,\theta)$. Condition~\eqref{eq:alpha-sub} (or its closed-form sufficient version~\eqref{eq:alpha-sub-suff}) is the correct gap requirement that pins the global minimax to the dominant pair.
\end{remark}

\begin{proof}[Proof of Corollary~\ref{cor:unique-dom}]
Under~\eqref{eq:alpha-sub}, every subdominant filtered eigenvalue
satisfies $|\alpha^\star+(1-\alpha^\star)\mu_j^2|\le|\sigma^\star|$, while
Lemma~\ref{lem:single-mode}(c) gives
$|\alpha^\star+(1-\alpha^\star)\mu^2|=|\sigma^\star|$ for the dominant pair.
Hence $\rho(\alpha^\star I+(1-\alpha^\star)G^2)=|\sigma^\star|$. Since $\alpha^\star$
strictly minimizes the dominant-mode magnitude
(Lemma~\ref{lem:single-mode}(b)), no other $\alpha$ can drive that
magnitude---and hence the spectral radius---below $|\sigma^\star|$, so
$\alpha^\star_G=\alpha^\star(\rho,\theta)$.

For the closed-form sufficient condition~\eqref{eq:alpha-sub-suff}: by
the triangle inequality applied to a single subdominant eigenvalue,
$|\alpha^\star+(1-\alpha^\star)\mu_j^2|\le\alpha^\star+(1-\alpha^\star)r_{\mathrm{sub}}^2$;
the right-hand side is $\le|\sigma^\star|$ iff
$\alpha^\star\le(|\sigma^\star|-r_{\mathrm{sub}}^2)/(1-r_{\mathrm{sub}}^2)$,
which requires $r_{\mathrm{sub}}^2<|\sigma^\star|$ to admit a positive
$\alpha^\star$.
\end{proof}

\begin{corollary}[Limiting spectral-factor ratio as $\rho\to 1$]
\label{cor:asymptotic}
For a single mode $\mu = \rho\,e^{i\theta}$ with $\theta\in(0,\pi)$,
the acceleration ratio~\eqref{eq:acc-ratio} satisfies
$|\sigma^\star|/\rho^2\to|\cos\theta|$ as $\rho\to 1^-$.
\end{corollary}

\begin{proof}[Proof of Corollary~\ref{cor:asymptotic}]
From~\eqref{eq:acc-ratio},
$|\sigma^\star|/\rho^2 = |\sin 2\theta|/|1-\rho^2 e^{2i\theta}|$.
As $\rho\to 1^-$,
$|1-\rho^2 e^{2i\theta}| \to |1-e^{2i\theta}| = 2|\sin\theta|$
for $\theta\neq 0,\pi$.
Substituting $|\sin 2\theta| = 2|\sin\theta\cos\theta|$:
\[
  \frac{|\sigma^\star|}{\rho^2}
  \;\longrightarrow\;
  \frac{2|\sin\theta\cos\theta|}{2|\sin\theta|}
  \;=\; |\cos\theta|.  \qedhere
\]
\end{proof}

\begin{remark}[Per-iteration improvement over $T$]
\label{rem:per-iteration}
The weaker cost-asymmetric question---when does PAPF beat the single-evaluation Picard step $T$?---is essentially trivial since $T^2$ alone already does so at rate $\rho^2<\rho$.
For completeness: under Assumption~\ref{assump:local}, $\alpha=0$ already gives $\rho^2<\rho$, so by continuity every sufficiently small $\alpha>0$ improves on the single step $T$ as well; if the dominant eigenvalue is a complex pair with $\cos2\theta<\rho^2$, then $\alpha^\star(\rho,\theta)$ in~\eqref{eq:alpha-opt} also satisfies $|p_{\alpha^\star}(\rho e^{i\theta})|<\rho$, and if it is real $\lambda_\star\in(0,1)$ then $\rho(p_\alpha(G))<\lambda_\star$ for any $\alpha<\lambda_\star/(1+\lambda_\star)$, both by the modulus-squared identity~\eqref{eq:key-factor-body}.
The substantive question, and the one driving algorithmic and applied content below, is the cost-honest comparison against $T^2$ resolved by Theorem~\ref{thm:ns}.
\end{remark}

\begin{remark}[Scope of the cap: nonnegative parameters and FNE geometry]
\label{rem:cap-scope}
Proposition~\ref{prop:fne-cap} is a statement about the family $\alpha\in[0,1)$ and about FNE geometry. For FNE $T$, $T^2=\tfrac13I+\tfrac23R$ with $R$ nonexpansive, so $\mathsf S_\alpha=[1-\tfrac{2(1-\alpha)}3]I+\tfrac{2(1-\alpha)}3R$ is averaged for every $\alpha\in(-\tfrac12,1)$, and Proposition~\ref{prop:averaged} extends to that range; over-relaxation $\alpha<0$ can beat the cap on real modes, e.g.\ $T=0.9I$ with $\alpha=-0.4$ gives $q/\rho^2=0.734/0.81\approx0.906<\kappa_{\mathrm{FNE}}(0.9)=0.972$. Likewise convex relaxed KM $\beta I+(1-\beta)T$ is averaged for $\beta\in(-1,1)$ when $T$ is FNE, and Proposition~\ref{prop:km} compares only $\beta\in[0,1)$. Finally, FNE is sufficient but not necessary for KM-type global safety: the contraction $T=0.99R(\pi/2)$ is $0.995$-averaged but not FNE, and $\alpha=0.9801/1.9801$ makes $\mathsf S_\alpha\equiv0$, so global safety and large acceleration can coexist outside the FNE class; we do not pursue these extensions here. The cap is also specific to degree two: $T=\tfrac12R(\pi/3)$ is FNE and $T^3=-\tfrac18I$, so the convex degree-three filter $\tfrac19I+\tfrac89T^3$, i.e., Lookahead with $k=3$, vanishes identically.
\end{remark}

\begin{proof}[Proof of Proposition~\ref{prop:fne-cap}]
Let $\mu=\rho e^{i\theta}$ be a dominant eigenvalue of $G$; since $G$ is real we may take $\theta\in[0,\pi]$. By the FNE-disk property of Section~\ref{sec:prelim} (valid for FNE with respect to any inner product), $\rho\le\cos\theta$, so $\theta\in[0,\pi/2)$ and $\cos\theta\ge\rho$. Fix $\alpha\in[0,1)$ and let $\sigma(\alpha)=\alpha+(1-\alpha)\mu^2$ be the corresponding eigenvalue of $A_\alpha=\alpha I+(1-\alpha)G^2$, so that $q(\alpha)\ge|\sigma(\alpha)|$.

\emph{Step 1 (outside the acceleration region).} If $\cos2\theta\ge\rho^2$, Lemma~\ref{lem:single-mode}(a) gives $|\sigma(\alpha)|\ge\rho^2$, hence $q(\alpha)/\rho^2\ge1>\kappa_{\mathrm{FNE}}(\rho)$, the last inequality because $4\rho^2<1+3\rho^2$ for $\rho<1$.

\emph{Step 2 (inside the acceleration region).} If $\cos2\theta<\rho^2$, Lemma~\ref{lem:single-mode}(c) gives $|\sigma(\alpha)|\ge|\sigma^\star|=\rho^2\,\varphi_\rho(\cos2\theta)$, where, using $|1-\rho^2e^{2i\theta}|^2=1-2\rho^2\cos2\theta+\rho^4$ and $\sin^22\theta=1-\cos^22\theta$,
\[
\varphi_\rho(c):=\sqrt{\frac{1-c^2}{1-2\rho^2c+\rho^4}},\qquad c\in(-1,\rho^2).
\]
Differentiating the radicand,
\[
\frac{d}{dc}\,\frac{1-c^2}{1-2\rho^2c+\rho^4}
=\frac{-2c\,(1-2\rho^2c+\rho^4)+2\rho^2(1-c^2)}{(1-2\rho^2c+\rho^4)^2}
=\frac{2(\rho^2c-1)(c-\rho^2)}{(1-2\rho^2c+\rho^4)^2},
\]
which is positive for $c<\rho^2$ (both factors in the numerator are negative). Hence $\varphi_\rho$ is increasing on $(-1,\rho^2)$.

\emph{Step 3 (the disk constraint).} Since $\cos\theta\ge\rho$ and $\theta\in[0,\pi/2)$, $c=\cos2\theta=2\cos^2\theta-1\ge2\rho^2-1$, and $2\rho^2-1<\rho^2$ because $\rho<1$; so $\varphi_\rho(c)\ge\varphi_\rho(2\rho^2-1)$. Evaluating, $1-(2\rho^2-1)^2=4\rho^2(1-\rho^2)$ and $1-2\rho^2(2\rho^2-1)+\rho^4=1+2\rho^2-3\rho^4=(1-\rho^2)(1+3\rho^2)$, whence
$\varphi_\rho(2\rho^2-1)=\sqrt{4\rho^2/(1+3\rho^2)}=\kappa_{\mathrm{FNE}}(\rho)$. Combining the steps, $q(\alpha)/\rho^2\ge\kappa_{\mathrm{FNE}}(\rho)$ for every $\alpha\in[0,1)$.

\emph{Sharpness.} Let $T(z)=\rho R(\theta)z$ on $\mathbb R^2$ with $\rho=\cos\theta\in(0,1)$. The matrix $2T-I=2\rho R(\theta)-I$ is normal with eigenvalues $2\rho e^{\pm i\theta}-1$, and $|2\rho e^{i\theta}-1|^2=4\rho^2-4\rho\cos\theta+1=1$; hence $\|2T-I\|=1$, i.e., $T$ is FNE for the Euclidean inner product. Its Jacobian has the single conjugate pair $\rho e^{\pm i\theta}$, which lies on the FNE circle, so Lemma~\ref{lem:single-mode}(c) at $\alpha=\alpha^\star$ gives $q(\alpha^\star)=\rho^2\varphi_\rho(2\rho^2-1)=\rho^2\kappa_{\mathrm{FNE}}(\rho)$.

\emph{The range of $B$.} With $x=\rho^2\in(0,1)$ we have $\rho^2\kappa_{\mathrm{FNE}}(\rho)=2x^{3/2}/\sqrt{1+3x}=x^{3/2}\bigl(\tfrac{1+3x}4\bigr)^{-1/2}$, hence
\[
B(\rho)=\frac{\log\bigl(\rho^2\kappa_{\mathrm{FNE}}(\rho)\bigr)}{\log\rho^2}=\frac32-\frac{\log\frac{1+3x}{4}}{2\log x}.
\]
Both logarithms are negative, hence $B(\rho)<\tfrac32$. By the weighted inequality of arithmetic and geometric means, $\tfrac{1+3x}4>x^{3/4}$ for $x\neq1$, so $\log\tfrac{1+3x}4>\tfrac34\log x$ and $B(\rho)>\tfrac32-\tfrac38=\tfrac98$. As $x\to1$, l'H\^opital's rule gives $\log\tfrac{1+3x}4/\log x\to\tfrac34$, i.e., $B(\rho)\to\tfrac98$; as $x\to0$ the quotient tends to $0$ and $B(\rho)\to\tfrac32$.
\end{proof}

\begin{remark}[The cap holds for the whole convex degree-2 family]
\label{rem:cap-convex-family}
Proposition~\ref{prop:fne-cap} extends verbatim to every convex filter $p(\lambda)=a+b\lambda+c\lambda^2$ with $a,b,c\ge0$, $a+b+c=1$: if $T$ is FNE, then $\rho(p(G))\ge\rho^2\kappa_{\mathrm{FNE}}(\rho)$ for every such $p$, so admitting $b>0$ cannot improve on the $b=0$ family at the level of this bound (for $c>0$ a step costs two $T$-calls, as for PAPF, so the $T$-call cap $B(\rho)$ carries over; for $c=0$ the per-mode modulus is at least $\rho$ per $T$-call, i.e., no gain at all). Let $\mu=\rho e^{i\theta}$ be a dominant eigenvalue; the FNE disk gives $\cos\theta\ge\rho>0$, and $\rho(p(G))\ge|p(\mu)|$ by spectral mapping. As $(a,b,c)$ ranges over the simplex, $p(\mu)$ ranges over the triangle $\Delta=\operatorname{conv}\{1,\mu,\mu^2\}$. If $\theta\neq0$, then $\operatorname{Im}p(\mu)=\rho\sin\theta\,(b+2c\rho\cos\theta)$ vanishes only for $b=c=0$, where $p(\mu)=1$; hence $0\notin\Delta$, and $\min_{z\in\Delta}|z|$ is attained on an edge (from an interior minimizer $z$, the point $(1-t)z\in\Delta$ would have smaller modulus for small $t>0$). The edge $[1,\mu]$ consists of the relaxed-KM values $\beta+(1-\beta)\mu$, whose modulus is at least $\kappa_{\mathrm{KM}}(\rho,\theta)=\rho$ by~\eqref{eq:km-papf-moduli} because $\cos\theta\ge\rho$; the edge $[\mu,\mu^2]=\mu\,[1,\mu]$ therefore has modulus at least $\rho^2$; and the edge $[1,\mu^2]$ consists of the PAPF values $\alpha+(1-\alpha)\mu^2$, whose modulus is at least $\rho^2\kappa_{\mathrm{FNE}}(\rho)$ by the proof above. Since $\kappa_{\mathrm{FNE}}(\rho)<1$, the minimum over $\Delta$ is at least $\rho^2\kappa_{\mathrm{FNE}}(\rho)$, which proves the claim; for $\theta=0$ the triangle degenerates to the segment $[\rho^2,1]$ and the bound is immediate. The cap is thus a property of FNE geometry and nonnegative coefficients, not of the restriction $b=0$; outside the disk, $b>0$ can help (Proposition~\ref{prop:annihilator}).
\end{remark}

The per-mode optimal moduli of the two filters are
\begin{equation}\label{eq:km-papf-moduli}
\kappa_{\mathrm{KM}}(\rho,\theta)=\begin{cases}\dfrac{\rho\,|\sin\theta|}{|1-\rho e^{i\theta}|},&\cos\theta<\rho,\\[6pt]\rho,&\text{otherwise},\end{cases}
\qquad
\kappa_{\mathrm{P}}(\rho,\theta)=\begin{cases}\dfrac{\rho^2\,|\sin2\theta|}{|1-\rho^2e^{2i\theta}|},&\cos2\theta<\rho^2,\\[6pt]\rho^2,&\text{otherwise}.\end{cases}
\end{equation}

\begin{proof}[Proof of~\eqref{eq:km-papf-moduli} and of Proposition~\ref{prop:km}]
\emph{Step 1 (relaxed KM single-mode identity).} For $\mu=\rho e^{i\theta}$ and $\beta\in[0,1]$, expanding $|\beta+(1-\beta)\mu|^2=\beta^2+2\beta(1-\beta)\rho\cos\theta+(1-\beta)^2\rho^2$ gives
\[
|\beta+(1-\beta)\mu|^2-\rho^2=\beta\bigl[\beta\,|1-\mu|^2+2\rho(\cos\theta-\rho)\bigr],\qquad |1-\mu|^2=1-2\rho\cos\theta+\rho^2.
\]
Exactly as in Lemma~\ref{lem:single-mode}, the bracket is negative for small $\beta>0$ iff $\cos\theta<\rho$; in that case the minimizer is $\beta^\star=\rho(\rho-\cos\theta)/|1-\mu|^2\in(0,1)$ (note $\beta^\star<1\iff\rho\cos\theta<1$) and the minimum value is
$\rho^2-\rho^2(\cos\theta-\rho)^2/|1-\mu|^2=\rho^2\bigl(|1-\mu|^2-(\cos\theta-\rho)^2\bigr)/|1-\mu|^2=\rho^2\sin^2\theta/|1-\mu|^2$,
which is $\kappa_{\mathrm{KM}}^2$; otherwise the minimum over $\beta\in[0,1)$ is $\rho^2$ at $\beta=0$. The formula for $\kappa_{\mathrm P}$ is Lemma~\ref{lem:single-mode}.

\emph{Step 2 (nesting, (i)).} For $\theta\in(0,\pi/2]$ we have $\cos\theta\ge0$, so $\cos\theta<\rho$ implies $\cos2\theta=2\cos^2\theta-1<2\rho^2-1<\rho^2$. The converse fails on the nonempty band $\theta_b<\theta\le\arccos\rho$, $\theta_b:=\tfrac12\arccos\rho^2$, since $\cos(2\arccos\rho)=2\rho^2-1<\rho^2$.

\emph{Step 3 (reduction to $g$).} When both closed forms in~\eqref{eq:km-papf-moduli} apply, factor $1-\rho^2e^{2i\theta}=(1-\rho e^{i\theta})(1+\rho e^{i\theta})$ and use $\sin\theta>0$ on $(0,\pi)$:
\[
\kappa_{\mathrm P}<\kappa_{\mathrm{KM}}^2
\iff \frac{|\sin2\theta|}{|1-\rho e^{i\theta}|\,|1+\rho e^{i\theta}|}<\frac{\sin^2\theta}{|1-\rho e^{i\theta}|^2}
\iff 2|\cos\theta|\,|1-\rho e^{i\theta}|<\sin\theta\,|1+\rho e^{i\theta}|.
\]
Squaring (both sides are nonnegative) and writing $c=\cos\theta$,
$4c^2(1-2\rho c+\rho^2)<(1-c^2)(1+2\rho c+\rho^2)$, and expanding the difference of the two sides gives exactly $g(\rho,c)>0$ with $g(\rho,c)=(1+\rho^2)(1-5c^2)+2\rho c+6\rho c^3$.

\emph{Step 4 (right half-plane, (ii)).} Let $\theta\in(0,\pi/2]$, so $c\in[0,1)$. If $\cos\theta<\rho$, both closed forms apply by Step~2, and polynomial division of $g(\rho,c)-(1-\rho^2)^2$ by $(c-\rho)$ yields the identity
\[
g(\rho,c)=(1-\rho^2)^2+(\rho-c)\,h_\rho(c),\qquad h_\rho(c):=3\rho-\rho^3+(5-\rho^2)c-6\rho c^2 .
\]
The function $h_\rho$ is concave in $c$ with $h_\rho(0)=\rho(3-\rho^2)>0$ and $h_\rho(\rho)=8\rho(1-\rho^2)>0$, hence $h_\rho>0$ on $[0,\rho]$ and $g(\rho,c)\ge(1-\rho^2)^2>0$ for $0\le c\le\rho$. If instead $\cos\theta\ge\rho$, then $\kappa_{\mathrm{KM}}^2=\rho^2$, and by Lemma~\ref{lem:single-mode}(a) $\kappa_{\mathrm P}<\rho^2$ iff $\cos2\theta<\rho^2$, with $\kappa_{\mathrm P}=\rho^2$ otherwise. In both cases the strict inequality holds iff $\cos2\theta<\rho^2$. At $\theta=\pi/2$: $\sin2\theta=0$ and $\cos2\theta=-1<\rho^2$ give $\kappa_{\mathrm P}=0$, while $|1-i\rho|^2=1+\rho^2$ gives $\kappa_{\mathrm{KM}}^2=\rho^2/(1+\rho^2)$.

\emph{Step 5 (left half-plane, (iii)).} Let $\theta\in(\pi/2,\pi)$, so $c\in(-1,0)$ and $\cos\theta<0<\rho$: relaxed KM accelerates and its closed form applies. On $(-1,0)$, $\partial_cg=-10(1+\rho^2)c+2\rho+18\rho c^2>0$, so $g(\rho,\cdot)$ is strictly increasing there; with $g(\rho,-1)=-4(1+\rho^2)-8\rho<0<1+\rho^2=g(\rho,0)$ it has a unique zero $c_\times(\rho)\in(-1,0)$. If $\cos2\theta<\rho^2$, Step~3 shows $\kappa_{\mathrm P}<\kappa_{\mathrm{KM}}^2$ iff $g(\rho,c)>0$ iff $c>c_\times(\rho)$. If $\cos2\theta\ge\rho^2$, then $\kappa_{\mathrm P}=\rho^2>\kappa_{\mathrm{KM}}^2$, so relaxed KM is better; this is consistent with the criterion because $\cos2\theta\ge\rho^2$ forces $c\le-\sqrt{(1+\rho^2)/2}<-1/\sqrt2$, while $g(\rho,-1/\sqrt2)=-\tfrac32(1+\rho^2)-\sqrt2\rho-\tfrac{3}{\sqrt2}\rho<0$ shows $c_\times(\rho)>-1/\sqrt2$. For the limit, $g(1,c)=6c^3-10c^2+2c+2=2(3c+1)(c-1)^2$ has the unique zero $-1/3$ in $(-1,0)$, at which it changes sign; since $g$ is jointly continuous, for every $\epsilon>0$ and $\rho$ close to~$1$ we have $g(\rho,-1/3-\epsilon)<0<g(\rho,-1/3+\epsilon)$, so $c_\times(\rho)\to-1/3$. Finally, as $\theta\to\pi$ the relaxed-KM modulus $\rho\sin\theta/|1-\rho e^{i\theta}|\to0$ (with $\beta^\star\to\rho/(1+\rho)$, which annihilates the real eigenvalue $-\rho$ exactly), whereas $\cos2\theta\to1>\rho^2$ places PAPF outside its acceleration region.
\end{proof}

\begin{remark}[Per-mode versus full-spectrum comparison]
\label{rem:permode-vs-full}
Proposition~\ref{prop:km} compares the two filters on a single conjugate pair. Because each filter's parameter is selected for the whole instance using the criteria of Table~\ref{tab:main}, the full-spectrum winner can differ from the dominant-pair winner. For $G=\operatorname{diag}\bigl(0.99R(\pi/2),-0.98\bigr)$ the dominant pair sits at $\theta=\pi/2$, PAPF's best case, yet $\min_{\alpha\in[0,1/2]}\max_j|\alpha+(1-\alpha)\mu_j^2|\approx0.9608$, because the real mode $-0.98$ is mapped to $\alpha+(1-\alpha)0.9604\ge0.9604$ for every $\alpha\ge0$, whereas $\min_{\beta\in[0,1)}\max_j|\beta+(1-\beta)\mu_j|^2\approx0.4950$: convex relaxed KM wins on the full operator. Instance-level outcomes in Section~\ref{sec:experiments} are therefore reported as consistent with the per-mode picture, not as its consequence.
\end{remark}

\begin{proposition}[Convex annihilation of a dominant pair]
\label{prop:annihilator}
Let $\mu=\rho e^{\pm i\theta}$ with $\rho\in(0,1)$, $\theta\in(0,\pi)$. Among $p(\lambda)=a+b\lambda+c\lambda^2$ with $a+b+c=1$, the unique polynomial annihilating the eigenvalue pair (if the pair carries nontrivial Jordan chains, $p(G)$ need not vanish on the corresponding generalized eigenspace, and a zero linearized factor does not make a nonlinear iteration terminate in one step) is $p(\lambda)=c(\lambda^2-2\rho\cos\theta\,\lambda+\rho^2)$ with $c=|1-\rho e^{i\theta}|^{-2}$, $a=\rho^2c$, $b=-2\rho\cos\theta\,c$. Hence $p$ is a convex combination iff $\cos\theta\le0$, independently of~$\rho$. At $\theta=\pi/2$, $b=0$ and $p=p_{\alpha^\star}$ with $\alpha^\star=\rho^2/(1+\rho^2)$: PAPF's optimal filter \emph{is} the annihilator. For $\theta<\pi/2$ no convex degree-2 annihilator exists, so exact cancellation is incompatible with the convex-combination structure that preserves averagedness (Proposition~\ref{prop:averaged}), and Theorem~\ref{thm:ns} is the operative statement there; for $\theta\in(\pi/2,\pi)$ a convex annihilator with $b>0$ exists (future work).
\end{proposition}

\IfFileExists{pics/fig_km_map_wide.pdf}{%
\begin{figure}[h]
  \centering
  \includegraphics[width=\textwidth]{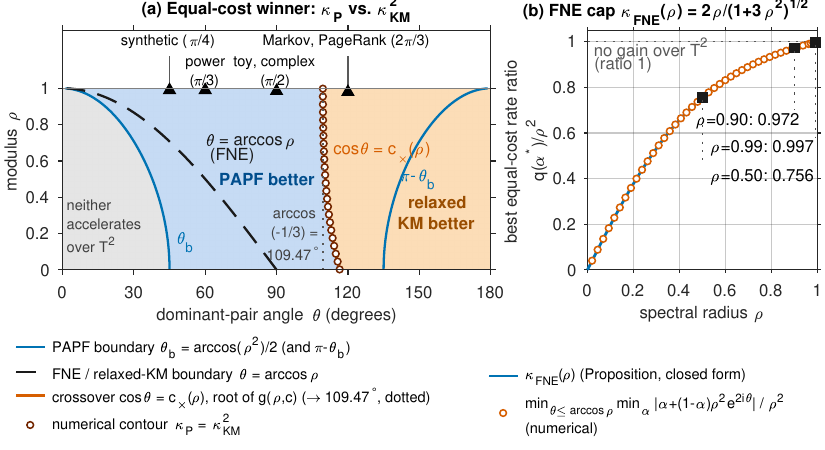}
  \caption{\textbf{Left:} equal-cost winner map of Proposition~\ref{prop:km} in the $(\theta,\rho)$ plane: PAPF is better where $\kappa_{\mathrm P}<\kappa_{\mathrm{KM}}^2$, relaxed KM where the reverse holds, and neither accelerates over $T^2$ below the PAPF boundary $\theta_b=\tfrac12\arccos\rho^2$; the crossover curve $\cos\theta=c_\times(\rho)$ tends to $\arccos(-1/3)\approx109.5^\circ$ as $\rho\to1$, and the FNE disk boundary $\theta=\arccos\rho$ is overlaid. \textbf{Right:} the FNE cap $\kappa_{\mathrm{FNE}}(\rho)=2\rho/\sqrt{1+3\rho^2}$ of Proposition~\ref{prop:fne-cap} coincides with the numerically computed minimum over the FNE-admissible angles of the true optimum $\min_\alpha|\alpha+(1-\alpha)\rho^2e^{2i\theta}|/\rho^2$.}
  \label{fig:km-map}
\end{figure}}{}

\begin{proof}[Proof of Proposition~\ref{prop:annihilator}]
A polynomial of degree at most two vanishing at the distinct non-real points $\mu,\bar\mu$ is $c(\lambda-\mu)(\lambda-\bar\mu)=c(\lambda^2-2\rho\cos\theta\,\lambda+\rho^2)$, so $a=\rho^2c$ and $b=-2\rho\cos\theta\,c$. The normalization $a+b+c=c(\rho^2-2\rho\cos\theta+1)=c\,|1-\rho e^{i\theta}|^2=1$ fixes $c=|1-\rho e^{i\theta}|^{-2}>0$, hence $a>0$, and $b\ge0$ iff $\cos\theta\le0$. At $\theta=\pi/2$, $b=0$, $c=1/(1+\rho^2)$ and $a=\rho^2/(1+\rho^2)$, so $p=p_\alpha$ with $\alpha=\rho^2/(1+\rho^2)$; this equals $\alpha^\star(\rho,\pi/2)=\rho^2(\rho^2+1)/|1+\rho^2|^2$ from~\eqref{eq:alpha-opt}.
\end{proof}

\begin{proof}[Proof of Proposition~\ref{prop:residual-rule}]
(i) For a non-real pair with $|\hat w|<1$, $\tfrac12-\frac{|\hat w|^2-\operatorname{Re}\hat w}{|1-\hat w|^2}=\frac{1-|\hat w|^2}{2|1-\hat w|^2}>0$. For real $\hat w_1,\hat w_2\in(-1,1)$ put $s=\hat w_1+\hat w_2\in(-2,2)$; then $-s/(2-s)<\tfrac12$.

(ii) For FNE $T$, $T^2$ is $\tfrac23$-averaged (Section~\ref{sec:prelim}), i.e., $T^2=\tfrac13I+\tfrac23R$ with $R$ nonexpansive, and $\operatorname{Fix}R=\operatorname{Fix}T^2=\operatorname{Fix}T$ (the second equality is shown in the proof of Proposition~\ref{prop:averaged}). Iteration~\eqref{eq:papf-variable} reads $z^{k+1}=z^k+\lambda_k(Rz^k-z^k)$ with $\lambda_k=\tfrac23(1-\alpha_k)\in[\tfrac23(1-\bar\alpha),\tfrac23]$, so $\sum_k\lambda_k(1-\lambda_k)=\infty$, and the KM theorem with variable relaxation parameters gives convergence to a point of $\operatorname{Fix}R$~\citep{bauschke2011convex}; its proof is a statement about the realized sequence $(\lambda_k)$, however it was chosen. For the local statement, take a norm with $\|G\|_\gamma<\gamma$; by differentiability at $z^\star$ there is a ball $B$ around $z^\star$ (in this norm) on which $\|T(z)-z^\star\|_\gamma\le\gamma\|z-z^\star\|_\gamma$, hence $T(B)\subset B$ and $\|T(T(z))-z^\star\|_\gamma\le\gamma^2\|z-z^\star\|_\gamma$, and for $\alpha\in[0,\bar\alpha]$
\[\|\alpha z+(1-\alpha)T(T(z))-z^\star\|_\gamma\le\bigl(\alpha+(1-\alpha)\gamma^2\bigr)\|z-z^\star\|_\gamma\le\bigl(\bar\alpha+(1-\bar\alpha)\gamma^2\bigr)\|z-z^\star\|_\gamma .\]

(iii) Let first $\mathbf r_{k-2}=x_1+x_2$ with $w_1\ne w_2$, and put $y_i:=(x_i,Gx_i)\ne0$; since $G$ commutes with $H$, $\mathcal Hy_i=w_iy_i$. By~\eqref{eq:res-recursion} and~\eqref{eq:krylov-triple}, $a=y_1+y_2$, $b=w_1y_1+w_2y_2$, and $c=w_1^2y_1+w_2^2y_2=(w_1+w_2)\,b-w_1w_2\,a$. Since $w_1\ne w_2$, $a$ and $b$ are linearly independent, so $(d_1,d_0)=(w_1+w_2,-w_1w_2)$ is the unique least-squares solution, the fit is exact, and the roots of $w^2=d_1w+d_0$ are $w_1,w_2$. The span of $y_1,y_2$ is invariant under~\eqref{eq:res-recursion}, and both components of the later residuals are nonzero unless a factor $\alpha_j+(1-\alpha_j)w_i$, $j\ge k-2$, vanishes, which cannot happen for non-real $w_i$ and real $\alpha_j$; this gives the statement for the later steps. For one pair $\mu=\rho e^{\pm i\theta}$ of $G$, $w=\mu^2$ is non-real iff $\theta\neq\pi/2$, and $\alpha^\dagger=\max\{0,(|w|^2-\operatorname{Re}w)/|1-w|^2\}$ is~\eqref{eq:alpha-opt} when $\cos2\theta<\rho^2$. If $\mathbf r_{k-2}$ is an eigenvector of $H$ with eigenvalue $w$, then $a=(\mathbf r_{k-2},G\mathbf r_{k-2})$ is an eigenvector of $\mathcal H$, $b=wa$, and $\hat w_1=\hat w_2=\langle a,b\rangle/\|a\|^2=w$; the second line of~\eqref{eq:res-rule} is then $\max\{0,-w/(1-w)\}$, the minimizer of $|\alpha+(1-\alpha)w|$ over $\alpha\ge0$. For one pair at $\theta=\pi/2$, $w=-\rho^2$, this is $\rho^2/(1+\rho^2)=\alpha^\star(\rho,\pi/2)$, and $\alpha+(1-\alpha)w=0$ there.

(iv) $\mathcal H=\operatorname{diag}(G^2,G^2)$ is symmetric positive semidefinite with eigenvalues in $[0,\rho^2]$. If the single estimate is used (because $a$ is an eigenvector of $\mathcal H$, or because the collinearity test is met numerically), it is the Rayleigh quotient $w=\langle a,\mathcal Ha\rangle/\|a\|^2\ge0$, so $d_1:=\hat w_1+\hat w_2=2w\ge0$. Otherwise the minimizer of $\|\mathcal H^2a-d_1\mathcal Ha-d_0a\|^2=\int(w^2-d_1w-d_0)^2\,d\mu_a(w)$, with $\mu_a$ the spectral measure of $a$ with respect to $\mathcal H$, is the monic orthogonal polynomial of degree two of $\mu_a$ (or, if $\mu_a$ has two atoms, the polynomial vanishing at both); its zeros are real and lie in the convex hull of the support, a subset of $[0,\rho^2]$, so again $d_1=\hat w_1+\hat w_2\ge0$. In both cases the rule gives $\alpha_k=0$ (by~\eqref{eq:res-rule}, or because an estimate has modulus at least one). This is a statement in exact arithmetic.
\end{proof}

\begin{remark}[What a variable parameter can and cannot change]
\label{rem:variable-limits}
The bounds behind Theorem~\ref{thm:ns} and Proposition~\ref{prop:fne-cap} are bounds on the factor $|\alpha+(1-\alpha)\mu^2|$ of one dominant eigenvalue that hold for every $\alpha\in[0,1)$, so they hold for products of such factors. For an affine map (and to first order near $z^\star$ otherwise): if a dominant eigenvalue violates $\cos2\theta<\rho^2$, no sequence $(\alpha_k)$ in $[0,1)$ contracts the corresponding error component faster than $T^2$ does, and for FNE maps no such sequence contracts the component of a dominant eigenvalue to less than $\rho^2\kappa_{\mathrm{FNE}}(\rho)$ times its size per step. In the other direction, a variable parameter is not limited by the best fixed one, because the minimax of Corollary~\ref{cor:optimal} is the optimum over stationary filters only. On the toy instance $G=\operatorname{diag}(0.98R(\pi/2),0.8)$, one step with $\alpha=\rho^2/(1+\rho^2)$ annihilates the pair, after which $T^2$ contracts by $0.64$ per step, against $0.690$ for the best fixed $\alpha=0.138$. The rule is not designed to exploit this, but it can do so when the modes that carry the residual change during a run (first block of Table~\ref{tab:residual-stress}). Part~(ii) of Proposition~\ref{prop:residual-rule} guarantees convergence, not speed: since $\alpha_k<\tfrac12$, its guaranteed local factor is $(1+\gamma^2)/2$ per step, against $\gamma^2$ for $T^2$, so the only proven bound allows the rule about twice the steps of $T^2$ when $\gamma$ is close to $1$ ($\log\gamma^2/\log\tfrac{1+\gamma^2}2\to2$). Part (iii) is an exact statement (the residual lies in the span of one or two eigenvectors of $H$, and collinearity is decided exactly), and we give no bound for perturbations of its hypothesis; numerically, a second component below the collinearity tolerance is not seen. All statements about the speed of the rule beyond (iii) and (iv) are empirical.
\end{remark}

\paragraph{Results for the search baseline.}
The following two propositions motivate the golden-section search of Algorithm~\ref{alg:adaptive} (App.~\ref{app:supp-ablation}) without certifying it.

\paragraph{Observable proxy.}
The \emph{fixed-point residual} $r_k:=\|T(z^k)-z^k\|$ is computable without knowing~$z^\star$ (the intermediate $T(z^k)$ is produced in every PAPF step). Under the hypotheses of Proposition~\ref{prop:ratio-consistency} the \emph{empirical root rate} $\hat q_k(\alpha):=(r_k/r_0)^{1/k}$ converges to $q(\alpha)$; the single-step ratio $r_{k+1}/r_k$ can oscillate for a complex dominant pair (not necessarily: for an isotropic rotation in the Euclidean norm it is constant), so we track the $k$-step geometric mean, which is less sensitive to any single ratio.

\begin{proposition}[Consistency of the empirical contraction rate, locally affine case]
\label{prop:ratio-consistency}
Let Assumption~\ref{assump:local} hold and suppose $T$ is affine on a neighborhood of $z^\star$, i.e., $T(z)=z^\star+G(z-z^\star)$ near $z^\star$. Fix $\alpha\in[0,1)$ with $q(\alpha):=\rho(A_\alpha)>0$, $A_\alpha:=\alpha I+(1-\alpha)G^2$, and let $\Pi_\alpha$ be the spectral (Riesz) projection onto the invariant subspace of $A_\alpha$ associated with its eigenvalues of modulus $q(\alpha)$. If $z^0$ is sufficiently close to $z^\star$ and $\Pi_\alpha(z^0-z^\star)\neq0$, then $\bigl(r_k/r_0\bigr)^{1/k}\to q(\alpha)$ as $k\to\infty$.
\end{proposition}

For diagonalizable $A_\alpha$ the condition means a nonzero coefficient of $z^0-z^\star$ (against \emph{left} eigenvectors if nonnormal) on an eigenvector attaining $q(\alpha)$; under Assumption~\ref{ass:SC} the PDHG map of App.~\ref{app:quad-ot} is affine near $z^\star$; for smooth nonlinear $T$ the condition is \emph{not} sufficient (Remark~\ref{rem:nonlinear-counterexample}), and we make no nonlinear claim.

\begin{proof}[Proof of Proposition~\ref{prop:ratio-consistency}]
Let $U$ be a ball of radius $\delta$ around $z^\star$ on which $T(z)=z^\star+G(z-z^\star)$, and put $u:=z^0-z^\star$. The eigenvalues of $A_\alpha$ are $\alpha+(1-\alpha)\mu_j^2$ with $|\mu_j|<1$, so $q(\alpha)\le\alpha+(1-\alpha)\rho(G)^2<1$ and $C:=\sup_{k\ge0}\|A_\alpha^k\|<\infty$. If $\|u\|<\delta/(C\max\{1,\|G\|\})$, then by induction every iterate satisfies $z^k-z^\star=A_\alpha^ku$ with $z^k\in U$ and $T(z^k)\in U$ (indeed $\|z^k-z^\star\|\le C\|u\|<\delta$ and $\|T(z^k)-z^\star\|=\|G(z^k-z^\star)\|\le\|G\|C\|u\|<\delta$), so the affine representation of $T$ applies at every step. Consequently
$r_k=\|T(z^k)-z^k\|=\|(G-I)A_\alpha^ku\|$. Since $\rho(G)<1$, $G-I$ is invertible, and with $c_1:=\|(G-I)^{-1}\|^{-1}$, $c_2:=\|G-I\|$ we get
$c_1\|A_\alpha^ku\|\le r_k\le c_2\|A_\alpha^ku\|$; also $r_0>0$ because $u\neq0$ (as $\Pi_\alpha u\neq0$). It therefore suffices to show $\|A_\alpha^ku\|^{1/k}\to q:=q(\alpha)$.

\emph{Upper bound.} $\|A_\alpha^ku\|\le\|A_\alpha^k\|\,\|u\|$ and Gelfand's formula $\|A_\alpha^k\|^{1/k}\to\rho(A_\alpha)=q$ give $\limsup_k\|A_\alpha^ku\|^{1/k}\le q$.

\emph{Lower bound.} Write $u=\Pi_\alpha u+(I-\Pi_\alpha)u$. The subspaces $V_1:=\operatorname{range}\Pi_\alpha$ and $V_2:=\operatorname{range}(I-\Pi_\alpha)$ are $A_\alpha$-invariant; $A_1:=A_\alpha|_{V_1}$ has all its eigenvalues of modulus exactly $q$, and $A_2:=A_\alpha|_{V_2}$ has spectral radius $q_2<q$ (if $V_2=\{0\}$ the second term below is absent). Because $q>0$, $A_1$ is invertible and $\rho(A_1^{-1})=1/q$, so by Gelfand's formula, for any $\eta>0$ and all large $k$, $\|A_1^{-k}\|\le(1/q+\eta)^k$, whence
$\|A_1^k\Pi_\alpha u\|\ge\|\Pi_\alpha u\|/\|A_1^{-k}\|\ge\|\Pi_\alpha u\|\,(1/q+\eta)^{-k}$. Likewise $\|A_2^k(I-\Pi_\alpha)u\|\le C_\eta(q_2+\eta)^k$. Choosing $\eta$ so small that $q_2+\eta<(1/q+\eta)^{-1}$, the triangle inequality gives, for large $k$,
\[
\|A_\alpha^ku\|\;\ge\;\|A_1^k\Pi_\alpha u\|-\|A_2^k(I-\Pi_\alpha)u\|\;\ge\;\tfrac12\,\|\Pi_\alpha u\|\,(1/q+\eta)^{-k},
\]
so $\liminf_k\|A_\alpha^ku\|^{1/k}\ge(1/q+\eta)^{-1}$; letting $\eta\downarrow0$ yields $\liminf_k\|A_\alpha^ku\|^{1/k}\ge q$. Hence $\|A_\alpha^ku\|^{1/k}\to q$, and $(r_k/r_0)^{1/k}=r_k^{1/k}\,r_0^{-1/k}\to q\cdot1$.

For the single-step ratio $r_{k+1}/r_k$: when the dominant eigenvalue of $A_\alpha$ is real and simple, standard power-iteration arguments give $r_{k+1}/r_k\to q(\alpha)$; when it is a complex-conjugate pair, $A_\alpha^ku$ rotates within the two-dimensional dominant invariant subspace and the single-step ratio can oscillate (it is constant for an isotropic rotation in the Euclidean norm, and may oscillate when the rotation is nonnormal, the norm is not adapted, or other modes are superposed), which is why Algorithm~\ref{alg:adaptive} uses the $k$-step geometric mean.
\end{proof}

\begin{remark}[The nonlinear case needs an exclusion beyond the Riesz condition]
\label{rem:nonlinear-counterexample}
For smooth nonlinear $T$, differentiability alone does not yield $z^k-z^\star=A_\alpha^k(z^0-z^\star)+o(q(\alpha)^k)$, and the conclusion of Proposition~\ref{prop:ratio-consistency} can fail even when $\Pi_\alpha(z^0-z^\star)\neq0$. Consider $T(x,y)=(ax+y^2,\,by)$ with $0<b<a<1$ (an example we owe to an anonymous reviewer). Then $z^\star=0$, $G=\operatorname{diag}(a,b)$, and a direct computation gives
\[
\mathsf S_\alpha(x,y)=\bigl(\alpha x+(1-\alpha)(a^2x+(a+b^2)y^2),\;h_b\,y\bigr),\qquad h_b:=\alpha+(1-\alpha)b^2<q(\alpha)=\alpha+(1-\alpha)a^2 .
\]
The parabola $x=Cy^2$ with $C=-(1-\alpha)(a+b^2)/\bigl(q(\alpha)-h_b^2\bigr)$ is invariant under $\mathsf S_\alpha$ (substitute and compare coefficients of $y^2$), and on it the iteration reduces to $y\mapsto h_by$; hence for $z^0=(Cy_0^2,y_0)$ one gets $(r_k/r_0)^{1/k}\to h_b<q(\alpha)$, although the Riesz projection of $z^0$ onto the dominant ($x$-)eigenspace, $(Cy_0^2,0)$, is nonzero. For $(a,b,\alpha)=(0.9,0.5,0.3)$ the two rates are $h_b=0.475$ and $q(\alpha)=0.867$, and both are reproduced numerically (App.~\ref{app:repro}). The parabola is the strong stable manifold of $\mathsf S_\alpha$ at $z^\star$ (tangent to the fast direction). For $C^1$ maps, under the hypotheses of a strong-stable-manifold theorem for maps~\citep{hirsch1977invariant,capinski2015strong}, the conclusion of the proposition holds for initial points off that manifold, which has positive codimension; because $\mathsf S_\alpha$ may fail to be invertible when the filter annihilates a mode, we do not state a general nonlinear theorem. For Algorithm~\ref{alg:adaptive} this exceptional behavior can only make the residual proxy \emph{underestimate} $q(\alpha)$ along such directions and bias the selection; it does not affect Proposition~\ref{prop:averaged} or Theorem~\ref{thm:global}.
\end{remark}

\begin{proposition}[Unimodality of $q(\alpha)$]
\label{prop:unimodal}
The contraction factor
$q(\alpha)=\rho(\alpha I+(1-\alpha)G^2)
=\max_j|\alpha+(1-\alpha)\mu_j^2|$
is a convex function of $\alpha\in[0,1]$, hence unimodal on $[0,1]$.
\end{proposition}

\begin{proof}[Proof of Proposition~\ref{prop:unimodal}]
Each $|\alpha+(1-\alpha)\mu_j^2|$ is a convex function of~$\alpha$
(it is the modulus of an affine function), and the pointwise maximum
of convex functions is convex.
\end{proof}

\section{Supporting Empirical Results}
\label{app:supp}

This appendix reports the auxiliary measurements that complement
Section~\ref{sec:experiments}: the full per-instance baselines table
(\S\ref{app:supp-baselines}), TKMA in both metrics on both PDHG maps
(\S\ref{app:supp-tkma}), the boundary sweep (\S\ref{app:supp-boundary}),
the OT KKT residuals (\S\ref{app:supp-pdgap}), wall-clock timings
(\S\ref{app:supp-walltime}), the golden-section search with its ablation and a
transient-growth probe (\S\ref{app:supp-ablation}), equal-budget selectors (\S\ref{app:supp-selectors}), and repeated initializations (\S\ref{app:supp-robustness}); four further subsections separate the search cost from the selected parameter (\S\ref{app:supp-search}), give the implementation and the tests of the residual rule (\S\ref{app:supp-residual}), apply it to larger problems and public data (\S\ref{app:supp-real}), and state which results the theory certifies (\S\ref{app:supp-scope}). As in the other appendices, ``adaptive'', ``adaptive PAPF'', and ``the adaptive (or guarded) rule'' denote the search of Algorithm~\ref{alg:adaptive} in the tables, figure legends, and text; Algorithm~\ref{alg:residual} is called the residual rule or, in \S\ref{app:supp-residual}--\S\ref{app:supp-scope}, the rule. All experiments share the seeds and
instance generators of App.~\ref{app:repro}.

\subsection{Baselines: per-T-call curves and full table}
\label{app:supp-baselines}

\begin{figure}[h]
  \centering
  \includegraphics[width=\textwidth]{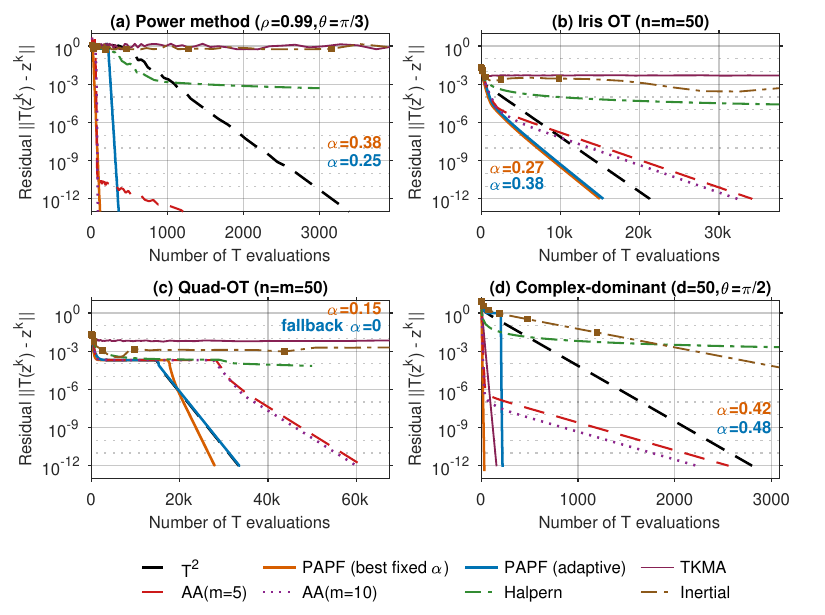}
  \caption{\textbf{Baselines comparison.} Per-$T$-call residual on (a)~power method, (b)~Iris OT, (c)~Quad-OT ($n{=}m{=}50$), (d)~complex-dominant. PAPF dominates on PDHG-OT and complex-dominant; AA($m{=}10$) wins the power method but PAPF (best fixed $\alpha$) wins on complex-dominant; Halpern/Inertial stall on most instances.}
  \label{fig:baselines}
\end{figure}

Figure~\ref{fig:baselines} plots per-$T$-call residuals on four
representative instances; Table~\ref{tab:baselines} gives $T$-call
counts and speedups $(T^2/\text{method})$ for all six instances summarized
in \S\ref{sec:exp-baselines}.

\paragraph{Baseline configurations.}
Anderson acceleration is the Walker--Ni Type-II scheme in delta
formulation (least squares against finite differences of residuals) with
memory $m\in\{5,10\}$, Tikhonov regularization $10^{-10}$, mixing
parameter $1$ (pure AA), no restarts, and a residual-monotone safeguard:
the AA candidate is replaced by the Picard step $T(z^k)$ whenever its
residual exceeds $\|T(z^k)-z^k\|$. Halpern iteration is
$z^{k+1}=\lambda_kz^0+(1-\lambda_k)T(z^k)$ with $\lambda_k=1/(k+2)$. The
inertial method is $z^{k+1}=T(z^k+\beta(z^k-z^{k-1}))$ with $\beta=0.9$
and the same residual-monotone safeguard (fallback to $T(z^k)$). Every
$T$ evaluation, including safeguard fallbacks, is counted. Budgets are
per instance: the AA, Halpern, and inertial runners stop after $10{,}000$
(small OT), $50{,}000$ (Iris), $10{,}000$ (PageRank), $3{,}000$ (power
method), $5{,}000$ (complex-dominant), and $50{,}000$ (large OT)
iterations, TKMA after the instance's step budget of App.~\ref{app:repro};
capped runs are marked $\dagger$ and their ratios are upper bounds.
The Krylov comparison of Section~\ref{sec:exp-baselines} uses the affine variant $x\mapsto Ax+b$ of the complex-dominant instance with the stopping rule $\|b-(I-A)x\|\le10^{-12}\|b\|$ and one matrix--vector product per $T$-call: GMRES(full)~\citep{saad1986gmres} needs $24$ products, GMRES(5) $34$, GMRES(2) $43$, PAPF (best fixed $\alpha$) $30$, relaxed KM $76$, and $T^2$ $2582$.

\begin{figure}[h]
  \centering
  \includegraphics[width=\textwidth]{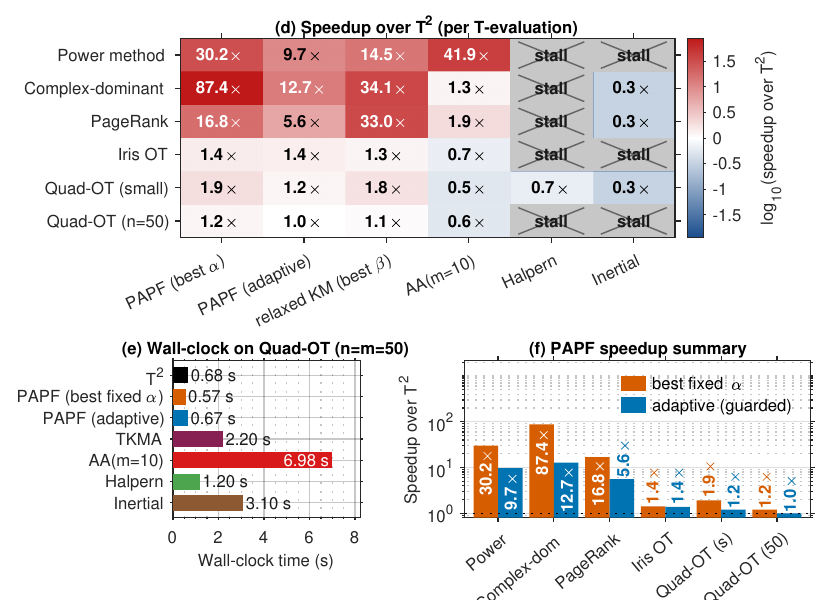}
  \caption{\textbf{Empirical overview, second row.} (d)~$T$-call speedup over $T^2$ on six instances for six methods (log-scale color; ``stall'' = tolerance not reached). (e)~Wall-clock on Quad-OT ($n{=}m{=}50$): PAPF $0.6$\,s, AA($m{=}10$) $7$\,s (least-squares cost). (f)~PAPF best-fixed vs.\ adaptive speedup. Same data as Table~\ref{tab:baselines} and Table~\ref{tab:walltime}.}
  \label{fig:overview-bottom}
\end{figure}

\begin{table}[h]
\centering
\scriptsize
\caption{Per-$T$-call counts and speedup $(T^2/\text{method})$ under the stopping criterion of the corresponding Table~\ref{tab:main} instance (state error $\le10^{-14}$ for the small OT instance; residual $\le10^{-12}$ for the other OT and synthetic instances; residual $\le10^{-14}$ for the power-method family). $\dagger$: did not reach tolerance within the $T$-call budget; the ratio then uses the budget and is only an upper bound on the true speedup. Bold: fewest $T$-calls in the row; underlined: best non-PAPF converged run. Budgets are per instance (App.~\ref{app:supp-baselines}, ``Baseline configurations''); TKMA is the implementation of App.~\ref{app:supp-tkma} ($t=\tfrac12$, renormalized on the power maps) with the step budgets of App.~\ref{app:repro}. PAPF (best) uses the fixed parameters and tuning conventions of Table~\ref{tab:main}; PAPF (ada.) is Algorithm~\ref{alg:adaptive} with the acceptance test.}
\label{tab:baselines}
\setlength{\tabcolsep}{1.5pt}
\resizebox{\textwidth}{!}{%
\begin{tabular}{lrrrrrrrr}
\toprule
Instance & $T^2$ & AA($m{=}5$) & AA($m{=}10$) & Halpern & Inertial & TKMA & PAPF (best) & PAPF (ada.) \\
\midrule
Quad-OT (small)    & 6516  & 12.1k ($\underline{0.54\times}$) & 12.2k ($0.53\times$) & 10.0k ($0.65\times$)$\dagger$ & 19.8k ($0.33\times$) & 40.0k ($0.16\times$)$\dagger$ & \textbf{3.4k ($1.91\times$)} & 5.4k ($1.20\times$)  \\
Iris OT            & 21264 & 34.2k ($0.62\times$) & 32.3k ($\underline{0.66\times}$) & 50.0k ($0.43\times$)$\dagger$ & 147.3k ($0.14\times$)$\dagger$ & 100.0k ($0.21\times$)$\dagger$ & \textbf{15.0k ($1.42\times$)} & 15.4k ($1.38\times$) \\
PageRank           & 1616  & 1213 ($1.33\times$)  & 829 ($1.95\times$)  & 10.0k ($0.16\times$)$\dagger$ & 4.9k ($0.33\times$)  & \textbf{\underline{56} ($\underline{28.9\times}$)} & 96 ($16.83\times$)  & 290 ($5.57\times$)   \\
Power method       & 3564  & 1587 ($2.25\times$)  & \textbf{\underline{85} ($\underline{41.9\times}$)} & 3.0k ($1.19\times$)$\dagger$ & 7.8k ($0.46\times$)$\dagger$ & 6.0k ($0.59\times$)$\dagger$ & 118 ($30.2\times$) & 368 ($9.68\times$)  \\
Complex-dominant   & 2798  & 2555 ($1.10\times$)  & 2223 ($1.26\times$) & 5.0k ($0.56\times$)$\dagger$ & 8.4k ($0.33\times$)  & \underline{158} ($\underline{17.7\times}$) & \textbf{32 ($87.4\times$)}  & 220 ($12.72\times$)  \\
Quad-OT (large)    & 33356 & 61.4k ($0.54\times$) & 60.0k ($\underline{0.56\times}$) & 50.0k ($0.67\times$)$\dagger$ & 145.8k ($0.23\times$)$\dagger$ & 100.0k ($0.33\times$)$\dagger$ & \textbf{27.9k ($1.20\times$)} & 33.5k ($1.00\times$) \\
\bottomrule
\end{tabular}}
\end{table}

On the power-method instance the iterations differ in where they live: $T^2$, relaxed KM, PAPF (fixed and adaptive, in all phases), and TKMA renormalize after every update (the sphere algorithm of App.~\ref{subsec:pm-sphere}); AA and Halpern run in the ambient space (their iterates are not unit vectors, and the reported residual is $\|T(z)-z\|$ with $T(z)$ unit); the accepted iterates of the inertial method are outputs of $T$ and hence unit vectors, while its extrapolated point is off the sphere ($T$ is scale invariant). Without renormalization, relaxed KM and fixed-$\alpha$ PAPF need $246$ and $122$ $T$-calls on the power method instead of $245$ and $118$, and the same counts on the other three power maps.

\subsection{TKMA in both metrics on both PDHG maps}
\label{app:supp-tkma}

Table~\ref{tab:tkma} reports TKMA~\citep{He2025} with all inner products taken either in the Euclidean metric or in the preconditioned metric $M=\bigl[\begin{smallmatrix}I/\tau&-\mathcal K_r^{*}\\-\mathcal K_r&I/\sigma\end{smallmatrix}\bigr]$ (positive definite since $\tau\sigma\|\mathcal K_r\|^2=0.98<1$), on the no-extrapolation map $T$ of Section~\ref{sec:exp-pdhg} and on the extrapolated Chambolle--Pock map $T_{\mathrm{cp}}$, which is FNE in the $M$-metric. The metric mismatch alone does not explain the stall on $T$: TKMA stalls in both metrics on all three instances. On $T_{\mathrm{cp}}$ it converges in both metrics, near-identically, matching $T_{\mathrm{cp}}^2$ on the large instance and trailing it on the other two.

\emph{The two maps and the TKMA step as implemented.} Both maps use $\tau=\sigma=0.99/\|\mathcal K_r\|$. The no-extrapolation map $T$ is the dual-first iteration~\eqref{eq:pdhg-quad-ot-reduced}; $T_{\mathrm{cp}}$ is the primal-first Chambolle--Pock step
$X^+=[(X-\tau(C+\mathcal K_r^*y))/(1+\tau\varepsilon)]_+$, $y^+=y+\sigma(\mathcal K_r(2X^+-X)-c_r)$.
With the KKT operator $\mathcal A(X,y)=(\varepsilon X+C+\mathcal K_r^*y+N_{\mathbb R^{n\times m}_+}(X),\;c_r-\mathcal K_rX)$ we verified $M(z-T_{\mathrm{cp}}z)\in\mathcal A(T_{\mathrm{cp}}z)$ at $z^\star$ and at random points of the small instance to $2\cdot10^{-15}$, i.e., $T_{\mathrm{cp}}=(I+M^{-1}\mathcal A)^{-1}$ ($M$ has eigenvalues in $[0.033,6.49]$ there). TKMA is implemented as in \citet[eqs.~(3.8)--(3.10) of the arXiv v1 PDF, (3.7)--(3.9) of v3; (23)--(25) and (19)--(21) in the HTML renderings]{He2025}: $\bar z=T(z)$, $y=T(\bar z)$, $\theta_k=-\langle\bar z-z,\bar z-y\rangle/\|\bar z-z\|^2$ (Euclidean or $M$ inner product), $w=\bar z+\theta_k(\bar z-z)$, $z^+=(1-t)y+tw$ with $t=\tfrac12$ as in their experiments; two $T$-calls per step, no clipping of $\theta_k$ (set to $0$ only if $\|\bar z-z\|^2<10^{-24}$), no restarts, and renormalization after the step on the power maps only.

\begin{table}[h]
\centering\footnotesize
\setlength{\tabcolsep}{4pt}
\caption{TKMA $T$-calls with Euclidean (``Eucl.'') or $M$-metric inner products, on the no-extrapolation map $T$ and on $T_{\mathrm{cp}}$, under each instance's stopping metric (``stall'' = plateau at the stated level after the stated budget). Small quad-OT: $\|z-z^\star\|\le10^{-14}$; large and Iris: $\|T(z)-z\|\le10^{-12}$.}
\label{tab:tkma}
\begin{tabular}{lccccc}
\toprule
Instance & Eucl.\ on $T$ & $M$ on $T$ & $T_{\mathrm{cp}}^2$ & Eucl.\ on $T_{\mathrm{cp}}$ & $M$ on $T_{\mathrm{cp}}$ \\
\midrule
Quad-OT ($6{\times}5$)   & stall (2.0e$-$1 @ 20k) & stall (3.6e$-$1 @ 20k) & 3214 & 3744 & 3716 \\
Quad-OT ($50{\times}50$) & stall (6.3e$-$3 @ 50k) & stall (6.2e$-$3 @ 50k) & 22146 & 22168 & 22168 \\
Iris OT                  & stall (4.9e$-$3 @ 50k) & stall (5.0e$-$3 @ 50k) & 8966 & 11228 & 11226 \\
\bottomrule
\end{tabular}
\end{table}

For completeness, on $T_{\mathrm{cp}}$ the adaptive rule falls back to $\alpha=0$ on all three instances, paying exactly the $140$-call search overhead ($3354$, $22{,}286$, and $9106$ $T$-calls vs.\ $3214$, $22{,}146$, and $8966$ for $T_{\mathrm{cp}}^2$). On the small instance the dominant eigenvalues of $T_{\mathrm{cp}}$ are the eighteen real null-space modes at $a$ (the largest modulus of its non-real eigenvalues is $0.970$), which $T$ shares; since $\alpha+(1-\alpha)a^2>a^2$ for $\alpha>0$, no filter $\mathsf S_\alpha$ applied to $T$ reaches the asymptotic factor $a^2$ per two $T$-calls of $T_{\mathrm{cp}}$ on this instance.

\paragraph{Matched KKT accuracy across the two maps.}
The counts above stop each map on its own criterion (the state error
$\|z-z^\star\|<10^{-14}$ on the small instance, where both maps share
$z^\star$; the map's own residual $<10^{-12}$ at $n{=}m{=}50$). Since the
KKT residuals of App.~\ref{app:supp-pdgap} depend only on the problem
data, they give a common accuracy scale: Table~\ref{tab:matched-kkt} lists
the terminal-sustained $T$-call counts at which the joint residual
$\max(R_{\mathrm{stat}},R_{\mathrm{feas}})$ stays below a level, recorded
along the same runs (the $T_{\mathrm{cp}}$ records are bitwise identical to
those behind Table~\ref{tab:tkma}). Stationarity is the binding residual
on every converging run. The ranking $T_{\mathrm{cp}}^2<$ PAPF-on-$T$ holds
at every common level, with ratios ($0.68$, $0.79$, $0.60$ at $10^{-8}$)
close to the own-criterion ratios at $n{=}m{=}50$ ($0.79$, $0.60$) and wider
than on the small instance ($0.94$): matched accuracy does not weaken the
statement that extrapolation is the better algorithm there. The
own-criterion stops of the two maps at $n{=}m{=}50$ both correspond to
$R_{\mathrm{stat}}\approx4$--$5\cdot10^{-10}$, so no run reaches $10^{-10}$
there. One order changes on the small instance: TKMA on $T_{\mathrm{cp}}$
($3744$ $T$-calls on its own criterion) is faster than fixed-$\alpha$ PAPF
on $T$ ($3416$) at matched accuracy ($962$ vs.\ $1408$ at $10^{-8}$; $2746$
vs.\ $3002$ at $10^{-12}$), while it still trails $T_{\mathrm{cp}}^2$ at
every level.

\begin{table}[h]
\centering\footnotesize
\setlength{\tabcolsep}{4pt}
\caption{$T$-calls from which $\max(R_{\mathrm{stat}},R_{\mathrm{feas}})$ stays below the stated level (terminal-sustained rule of App.~\ref{app:supp-pdgap}); ``own'' = the count under the map's own stopping criterion (Tables~\ref{tab:main} and~\ref{tab:tkma}); ``never'' = final value above the level.}
\label{tab:matched-kkt}
\begin{tabular}{llrrrrr}
\toprule
Instance & Method (map) & own & $10^{-6}$ & $10^{-8}$ & $10^{-10}$ & $10^{-12}$ \\
\midrule
Quad-OT ($6{\times}5$) & $T^2$ ($T$) & 6516 & 1980 & 3500 & 5010 & 6508 \\
 & PAPF $\alpha{=}0.058$ ($T$) & 3416 & 618 & 1408 & 2212 & 3002 \\
 & PAPF adaptive ($T$) & 5408 & 478 & 1678 & 2922 & 4166 \\
 & $T_{\mathrm{cp}}^2$ & 3214 & 204 & 956 & 1710 & 2462 \\
 & PAPF adaptive ($T_{\mathrm{cp}}$) & 3354 & 344 & 1096 & 1850 & 2602 \\
 & TKMA ($T_{\mathrm{cp}}$) & 3744 & 246 & 962 & 1740 & 2746 \\
\midrule
Iris OT & $T^2$ ($T$) & 21264 & 13388 & 18042 & never & never \\
 & PAPF $\alpha{=}0.27$ ($T$) & 14970 & 8464 & 12400 & never & never \\
 & PAPF adaptive ($T$) & 15392 & 8758 & 12724 & never & never \\
 & $T_{\mathrm{cp}}^2$ & 8966 & 5132 & 7460 & never & never \\
 & PAPF adaptive ($T_{\mathrm{cp}}$) & 9106 & 5272 & 7600 & never & never \\
 & TKMA ($T_{\mathrm{cp}}$) & 11228 & 6322 & 9262 & never & never \\
\midrule
Quad-OT ($50{\times}50$) & $T^2$ ($T$) & 33356 & 25394 & 30010 & never & never \\
 & PAPF $\alpha{=}0.15$ ($T$) & 27884 & 23112 & 26022 & never & never \\
 & PAPF adaptive ($T$) & 33496 & 25534 & 30150 & never & never \\
 & $T_{\mathrm{cp}}^2$ & 22146 & 18316 & 20640 & never & never \\
 & PAPF adaptive ($T_{\mathrm{cp}}$) & 22286 & 18456 & 20780 & never & never \\
 & TKMA ($T_{\mathrm{cp}}$) & 22168 & 18560 & 20674 & never & never \\
\bottomrule
\end{tabular}
\end{table}

\subsection{Boundary sweep}
\label{app:supp-boundary}

Table~\ref{tab:boundary} gives the sweep of Section~\ref{sec:exp-boundary}: a dominant pair $\rho e^{\pm i\theta}$ with $\rho=0.99$ plus subdominant real modes $0.6\rho$ and $0.3\rho$, with $\theta$ placed outside, on, and inside the boundary $\theta_b=\tfrac12\arccos\rho^2$ of the acceleration region of Fig.~\ref{fig:theory}(a). Rates are empirical tail rates per $T$-call.

\begin{table}[h]
\centering\small
\caption{Boundary sweep at $\rho=0.99$ (tolerance $10^{-10}$). ``Fallback'' means the acceptance test rejected the golden-section candidate.}
\label{tab:boundary}
\begin{tabular}{lcrlr}
\toprule
$\theta/\theta_b$ & regime & $T^2$ ($T$-calls) & best fixed $\alpha$: tail rate vs.\ $T^2$ & adaptive ($T$-calls, $\hat\alpha$) \\
\midrule
0.50 & outside & 2010 & $\alpha=0$ (no gain exists) & 2150, $0$ (fallback) \\
0.95 & outside & 2072 & $\alpha=0$ & 2212, $0$ (fallback) \\
1.00 & boundary & 2076 & $\alpha=0$ & 2216, $0$ (fallback) \\
1.05 & just inside & 2082 & $\alpha\approx0.05$: $0.98929$ vs.\ $0.98932$ & 2222, $0$ (conservative) \\
1.60 & inside & 2124 & $\alpha=0.30$: $0.9870$ vs.\ $0.9895$ & 2264, $0$ (conservative miss) \\
$\theta=\pi/2$ & deep inside & 2340 & $\alpha=0.24$: $0.7115$ vs.\ $0.9900$ & \textbf{210}, $0.495$ \\
\bottomrule
\end{tabular}
\end{table}

At $\rho=0.9$ the entire $T^2$ run takes $206$--$212$ $T$-calls outside the region, so the fixed search cost dominates (adaptive $346$--$352$); at $\theta/\theta_b=1.6$ the search accepts $\hat\alpha=0.281$ and still loses, $326$ vs.\ $216$ $T$-calls, because the locked phase saves $30$ calls while the search costs $140$; only at $\theta=\pi/2$ does the gain barely amortize ($208$ vs.\ $226$). At $\rho=0.6$ the instance converges during burn-in and the search never runs.

\paragraph{Break-even rule.}
In the idealized model in which both trajectories decay geometrically from the common point $\bar z$ at their spectral factors (equal prefactors, no transients), with $L:=\log(r(\bar z)/\varepsilon)$, $s_0:=-\log\rho^2$, $s_1:=-\log q(\hat\alpha)$, two $T$-calls per update and $B$ search $T$-calls, $T^2$ needs $2L/s_0$ calls and the adaptive run $B+2L/s_1$, so the search pays off iff $B<2L\,(1/s_0-1/s_1)$, that is, iff $(1-1/g)\,N_{\mathrm{rem}}>B$, where $N_{\mathrm{rem}}:=2L/s_0$ is the number of $T$-calls that $T^2$ still needs and $g:=s_1/s_0$ the ratio of the two rates. With $B=140$ the required decay is $L>70/(1/s_0-1/s_1)$: at $\rho=0.9$ a factor improved by $10\%$ ($q=0.9\rho^2$) needs $L>44$, a residual reduction by $10^{19}$, so the search cannot pay off, whereas at $\rho=0.99$ the same $10\%$ improvement (a sixfold better rate) pays off after $L>1.7$. The model ignores the prefactors and transients of App.~\ref{app:supp-ablation}; it is consistent with the sign of every entry of Table~\ref{tab:boundary} and of the $\rho=0.9$ sweep.

\subsection{KKT residuals for PDHG-OT}
\label{app:supp-pdgap}

\begin{figure}[h]
  \centering
  \includegraphics[width=\textwidth]{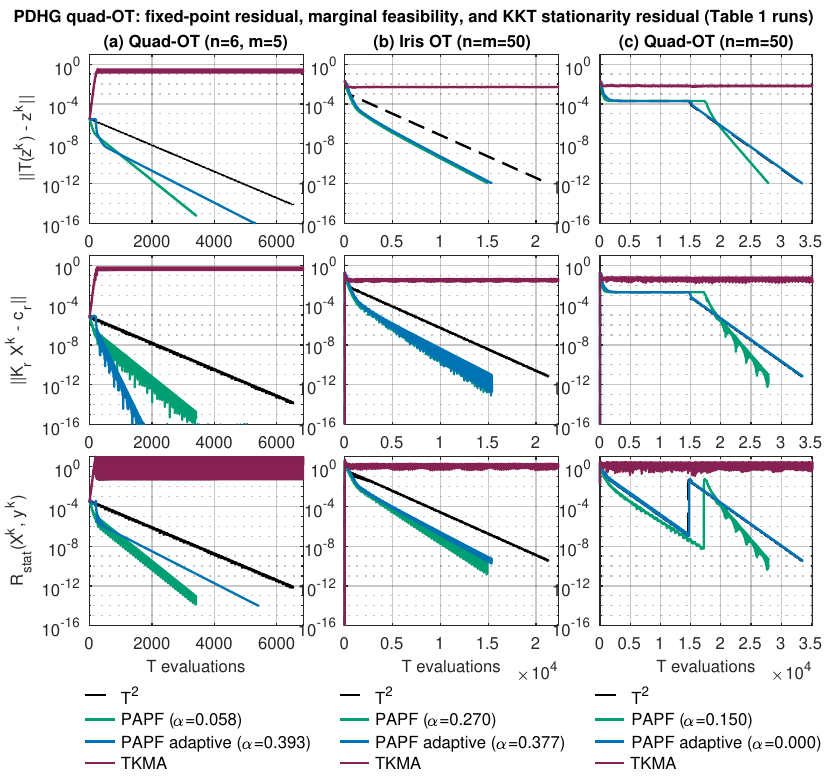}
  \caption{\textbf{KKT residuals on PDHG-OT under the Table~\ref{tab:main} configuration.} Rows: fixed-point residual $\|T(z^k){-}z^k\|$, marginal feasibility $R_{\mathrm{feas}}=\|\mathcal K_rX^k-c_r\|$, and stationarity residual $R_{\mathrm{stat}}=\|X^k-[-C-\mathcal K_r^*y^k]_+/\varepsilon\|_F$, all defined for every real iterate (exact zeros are clipped below the axes). Columns: Quad-OT ($6{\times}5$, warm start), Iris OT, Quad-OT ($50{\times}50$). PAPF's gains transfer to both residuals; TKMA stalls in all three.}
  \label{fig:pdgap}
\end{figure}

PDHG iterates are in general infeasible, so a plug-in objective difference
$|f(X)-D(y)|$ is not a certificate: it can vanish at infeasible, non-optimal
points (for one source and one target with unit mass, $C=0$ and
$\varepsilon=1$, the point $X=0$, $y=0$ has $f(X)-D(y)=0$ while the optimal
value is $1/2$). For
$f(X)=\langle C,X\rangle+\tfrac\varepsilon2\|X\|_F^2+\delta_{X\ge0}(X)$ the
dual is $D(y)=-\langle c_r,y\rangle-\tfrac1{2\varepsilon}\|[-C-\mathcal K_r^*y]_+\|_F^2$,
and for $X\ge0$ the Fenchel--Young residual
$\mathrm{FY}(X,y):=\tfrac\varepsilon2\|X\|_F^2+\langle C+\mathcal K_r^*y,X\rangle+\tfrac1{2\varepsilon}\|[-C-\mathcal K_r^*y]_+\|_F^2\ge0$
satisfies $f(X)-D(y)=\mathrm{FY}(X,y)-\langle y,\mathcal K_rX-c_r\rangle$
(verified numerically at random points). This polynomial expression is a
nonnegative gap only on $X\ge0$ (for $\varepsilon=1$, $d=C+\mathcal K_r^*y=1$,
$X=-0.1$ it equals $-0.095$), and some iterates have negative entries:
fixed-$\alpha$ PAPF carries the warm-start perturbation of the small
instance ($\min_{ij}X^k_{ij}=-5.2\cdot10^{-8}$, decaying as $\alpha^k$), and
TKMA reaches $-9\cdot10^{-3}$, $-1.1\cdot10^{-3}$, and $-1.4\cdot10^{-3}$ on
the three instances and ends with $X<0$ on the two $50{\times}50$ instances.
We therefore track, on every real iterate, the two KKT residuals
\[
R_{\mathrm{stat}}(X,y):=\Bigl\|X-\tfrac1\varepsilon[-C-\mathcal K_r^*y]_+\Bigr\|_F,\qquad
R_{\mathrm{feas}}(X):=\|\mathcal K_rX-c_r\|,
\]
which are defined and nonnegative for every real $X$ and vanish
simultaneously iff $(X,y)$ satisfies the KKT conditions (the first forces
$X\ge0$, stationarity, and complementarity; the second the marginals). They
are residuals, not bounds on the objective gap. Figure~\ref{fig:pdgap} shows
them for exactly the configuration of Table~\ref{tab:main} (fixed
$\alpha=0.058$, $0.27$, $0.15$; guarded adaptive rule with the default
settings; $T^2$; Euclidean TKMA), on reruns whose recorded residuals and
$T$-call counts are bitwise identical to the Table~\ref{tab:main} runs. For a recorded trajectory $z^0,\dots,z^N$ with cumulative $T$-call
counts $t_k$ we report, for each residual $R$ and threshold $\eta$, the
\emph{terminal-sustained} count
$H_R(\eta)=\min\{t_k:R(z^j)\le\eta\ \text{for all}\ j=k,\dots,N\}$
(``never'' if $R(z^N)>\eta$). It describes the recorded run only, and
isolated early zeros do not count: the uniform cold start is exactly
feasible, and on Iris the first PDHG step gives $X^1=0$, $y^1=0$, where
$R_{\mathrm{stat}}=0$ but $R_{\mathrm{feas}}=0.199$. The joint count
$\min\{t_k:\text{both residuals}\le\eta\ \text{for all}\ j\ge k\}$ is the
larger of the two single-residual counts. At $\eta=10^{-8}$,
$H_{R_{\mathrm{stat}}}$ is $1408$ vs.\ $3500$ $T$-calls for PAPF vs.\ $T^2$ on
the small instance, $12{,}400$ vs.\ $18{,}042$ on Iris, and $26{,}022$ vs.\
$30{,}010$ on the large instance, and $H_{R_{\mathrm{feas}}}$ is $740$ vs.\
$2206$, $8978$ vs.\ $14{,}092$, and $23{,}566$ vs.\ $26{,}102$; since
$R_{\mathrm{stat}}$ is the later of the two in every run, its counts are also
the joint KKT counts. TKMA ends its budget above both thresholds on all
three instances. On these runs we measure $R_{\mathrm{stat}}/\|T(z)-z\|$
between $378$ and $504$ on the $50{\times}50$ instances (there
$1/(\tau\varepsilon)=504$), so under the Table~\ref{tab:main} stopping rule
those runs end at $R_{\mathrm{stat}}\approx4\cdot10^{-10}$; only the small
instance reaches $10^{-10}$ ($2212$ vs.\ $5010$ for $R_{\mathrm{stat}}$,
$1530$ vs.\ $3726$ for $R_{\mathrm{feas}}$). On the log axes exact zeros
are clipped below the panel.

\subsection{Wall-clock measurements}
\label{app:supp-walltime}

Table~\ref{tab:walltime} reports wall-clock timings on the Quad-OT $n{=}m{=}50$
instance (single thread, Intel Core i9-9880H at $2.3$\,GHz, MATLAB R2024a, double precision). The cost of one $T$-call on this instance is $\approx 20\,\mu$s. PAPF's overhead beyond the $T$-calls (the $\alpha I+(1-\alpha)w_2$ blend) is below the timing noise ($|{\rm overhead}|<0.5\,\mu$s per $T$-call, i.e., $<1\,\mu$s per two-call step). Anderson acceleration carries the cost of a regularized least-squares solve on the $m\!\times\!d$ history (Tikhonov-regularized normal equations in our implementation) and of the safeguard evaluation at every step (one $T$-call): $\approx 50\,\mu$s at $m{=}5$ and $\approx 100\,\mu$s at $m{=}10$, so even when AA wins on $T$-calls (\S\ref{sec:exp-baselines}), the wall-clock advantage erodes or reverses on cheap-$T$ problems. Halpern and Inertial carry little per-step overhead but their stalling dominates this comparison. The counts in this table come from the timing harness (median of three single-threaded runs at the Table~\ref{tab:main} configuration); TKMA, Halpern, and inertial hit their step budgets.

\begin{table}[h]
\centering
\small
\caption{Wall-clock on Quad-OT $n{=}m{=}50$. ``Overhead'' = (time per $T$-call) $-$ ($T^2$ time per $T$-call), in $\mu$s per $T$-call (PAPF and TKMA steps use two $T$-calls; AA, Halpern, and inertial one); positive means costlier than the bare PDHG iteration.}
\label{tab:walltime}
\begin{tabular}{lrrrr}
\toprule
Method & $T$-calls & Wall (s) & $\mu$s / $T$-call & Overhead $\mu$s / $T$-call \\
\midrule
$T^2$            &  33\,356 & 0.681 & 20.41 & 0.00   \\
PAPF ($\alpha{=}0.15$) &  27\,884 & 0.568 & 20.39 & $-0.02$ \\
PAPF (adaptive) &  33\,496 & 0.668 & 19.96 & $-0.45$ \\
TKMA             & 100\,000 & 2.205 & 22.05 & 1.64   \\
AA ($m{=}5$)        &  61\,499 & 4.344 & 70.63 & 50.22  \\
AA ($m{=}10$)       &  60\,031 & 6.978 & 116.23 & 95.83 \\
Halpern          &  50\,000 & 1.202 & 24.05 & 3.64 \\
Inertial         & 145\,758 & 3.098 & 21.26 & 0.85 \\
\bottomrule
\end{tabular}
\end{table}

\paragraph{Wall-clock on the power-method instance.}
The OT operator above is cheap but not trivial ($\approx20\,\mu$s per
$T$-call). Table~\ref{tab:walltime-power} repeats the measurement on the
$8{\times}8$ power-method instance of Table~\ref{tab:main}, where a bare
$T$-call costs $0.35\,\mu$s (interpreter floor $0.02\,\mu$s), so per-step
overheads dominate. Because a complete run lasts between $0.05$ and
$10$\,ms, each timing sample covers $1000$ back-to-back complete runs
(same machine, single thread, one warm-up, median of five samples; the
$T$-call counts are asserted identical across samples and equal to
Tables~\ref{tab:main} and~\ref{tab:baselines}). AA($m{=}10$) wins on
$T$-calls ($85$ vs.\ $118$ for fixed PAPF) but spends $7.1\,\mu$s per
$T$-call in its least-squares solve and safeguard, against $0.46\,\mu$s for
fixed PAPF and $0.65\,\mu$s for the adaptive rule (burn-in, search, and
acceptance included): in wall-clock, fixed PAPF is $11\times$ and the
adaptive rule $2.5\times$ faster than AA($m{=}10$), and AA($m{=}5$) is
slower than $T^2$. This is the cheap-$T$ regime in which PAPF's
memory-1 structure pays; on expensive operators the $T$-call count
decides, as in Table~\ref{tab:walltime}.

\begin{table}[h]
\centering
\small
\caption{Wall-clock on the power-method instance ($8{\times}8$, tolerance $10^{-14}$; one run = full solve; batched timing as described in the text). ``Overhead'' = (time per $T$-call) $-$ ($T^2$ time per $T$-call).}
\label{tab:walltime-power}
\begin{tabular}{lrrrr}
\toprule
Method & $T$-calls & Wall (ms) & $\mu$s / $T$-call & Overhead $\mu$s / $T$-call \\
\midrule
$T^2$                    & 3\,564 & 1.402 & 0.39 & 0.00 \\
Relaxed KM ($\beta{=}0.49$) & 245  & 0.142 & 0.58 & 0.18 \\
PAPF ($\alpha{=}0.378$)  & 118    & 0.054 & 0.46 & 0.07 \\
PAPF (adaptive)          & 368    & 0.241 & 0.65 & 0.26 \\
TKMA                     & 6\,000$^\dagger$ & 3.203 & 0.53 & 0.14 \\
AA ($m{=}5$)             & 1\,587 & 9.365 & 5.90 & 5.51 \\
AA ($m{=}10$)            & 85     & 0.606 & 7.12 & 6.73 \\
Halpern                  & 3\,000$^\dagger$ & 1.570 & 0.52 & 0.13 \\
Inertial                 & 7\,823$^\dagger$ & 3.672 & 0.47 & 0.08 \\
\bottomrule
\end{tabular}
\end{table}

\subsection{The golden-section search: algorithm, cost, ablation, residual proxy, and transient growth}
\label{app:supp-ablation}

\paragraph{The search.}
Unimodality of $q$ (Proposition~\ref{prop:unimodal}, App.~\ref{app:proofs}) makes golden-section search~\citep{kiefer1953sequential} applicable; the finite-probe proxy need not inherit it, one reason for the acceptance test. Propositions~\ref{prop:ratio-consistency} and~\ref{prop:unimodal} motivate Algorithm~\ref{alg:adaptive} without certifying it: after a \emph{burn-in} phase intended to reduce transient effects (no fixed length guarantees the local regime), golden-section search narrows a bracket using short probes from the common point $\bar z$, and the final midpoint $\hat\alpha$ is accepted only if it beats an explicit $\alpha=0$ probe by the relative margin $\delta_{\mathrm{acc}}$---an \emph{empirical} safeguard, not a guarantee (Section~\ref{sec:exp-boundary}). Proposition~\ref{prop:ratio-consistency} only says that sufficiently long probes recover the order of two fixed parameters with different $q$; it gives no uniformity over the interval and does not say that the short probes of the search locate $\alpha^\star_G$. For an affine map and a finite candidate set, the factor of the parameter selected by a $K$-step probe is within $(\kappa/\gamma)^{1/K}$ of the best candidate's, with $\kappa$ the eigenbasis conditioning and $\gamma$ the relative excitation of the least-excited factor-deciding mode (Proposition~\ref{prop:finite-window} below): this quantifies why non-normality, under-excitation, and short windows defeat short probes, but certifies nothing, as $\kappa$ and $\gamma$ are unobservable.

\setcounter{algorithm}{0}%
\begin{algorithm}[h]
\caption{PAPF with adaptive $\alpha$: golden-section search with an $\alpha=0$ acceptance test}
\label{alg:adaptive}
\begin{algorithmic}[1]
\REQUIRE $T$, $z^0$, $\varepsilon$; $K_{\mathrm{burn}}$, $K_{\mathrm{probe}}$, bracket tolerance $\delta$, acceptance margin $\delta_{\mathrm{acc}}$
\STATE \textbf{Phase 1 (burn-in):} run $K_{\mathrm{burn}}$ steps of $T^2$ from $z^0$ (stop if $r_k\le\varepsilon$); let $\bar z$ be the result
\STATE \textbf{Phase 2 (golden-section search):} $[a,b]\gets[0,\tfrac12]$; probe the two interior golden-section points; \textbf{while} $b-a>\delta$: keep the sub-bracket containing the smaller probe value and probe its one new interior point; then $\hat\alpha\gets(a+b)/2$
\STATE \textbf{Acceptance test:} $f_{\hat\alpha}\gets\textsc{Probe}(\hat\alpha)$, $f_0\gets\textsc{Probe}(0)$;\; \textbf{if} $f_{\hat\alpha}\ge(1-\delta_{\mathrm{acc}})\,f_0$ \textbf{then} $\hat\alpha\gets0$ \quad(fall back to $T^2$)
\STATE \textbf{Phase 3 (locked):} run $\mathsf S_{\hat\alpha}$ from $\bar z$ until $r_k\le\varepsilon$
\STATE \textbf{Subroutine} $\textsc{Probe}(\alpha)$: from $\bar z$ run $K_{\mathrm{probe}}$ filtered updates $z\gets\alpha z+(1-\alpha)T(T(z))$ ($2K_{\mathrm{probe}}$ $T$-calls); return the residual $r_{K_{\mathrm{probe}}-1}$ computed inside the last update
\end{algorithmic}
\end{algorithm}

\paragraph{Cost.}
With the defaults $(K_{\mathrm{burn}},K_{\mathrm{probe}},\delta,\delta_{\mathrm{acc}})=(30,5,0.005,0.02)$ the search needs $\lceil\log(0.5/\delta)/\log\varphi\rceil=10$ contractions after two initial probes, plus two acceptance probes, at $2K_{\mathrm{probe}}=10$ $T$-calls each: $140$ $T$-calls of overhead beyond the burn-in (which is ordinary $T^2$ progress). The locked phase thus starts after at least $200$ $T$-calls, more than the entire best-fixed-$\alpha$ run on the cheap instances of Table~\ref{tab:main} ($32$--$186$ calls), so the search pays off only when the remaining decay is long enough to amortize it (a break-even rule and an accepted $\hat\alpha$ that raises the total cost: App.~\ref{app:supp-boundary}). The residual proxy, burn-in, and memory are discussed below.

\paragraph{Call accounting.}
An instrumented run (a counting wrapper around $T$; the boundary-sweep instance with $\theta=\theta_b/2$, tolerance $10^{-10}$, default settings, guard on) confirms this count: $60$ burn-in $T$-calls; $14$ probes of exactly $10$ $T$-calls each ($2$ initial, $10$ contractions, $2$ acceptance), i.e., $140$ search $T$-calls; and $\textsc{Probe}$ returns the residual of the iterate after $K_{\mathrm{probe}}-1=4$ updates ($2.8898\cdot10^{-2}=r_4$ of the probe sequence $r_0,\dots,r_5$ on that run; $r_5$ would need one more $T$-call). If the burn-in reaches the tolerance, the routine returns without probing (four $T$-calls when $r_0=1.3\,\mathrm{tol}$), and $z^0=z^\star$ returns after one step; no quantity is divided by a residual.

\paragraph{What the probe residual measures.}
Although the proxy of App.~\ref{app:proofs} is the root rate
$\hat q_k(\alpha)$, $\textsc{Probe}$ compares the \emph{absolute} probe
residuals $r_K(\alpha)$ from a shared starting point~$\bar z$
($K=K_{\mathrm{probe}}-1\ge1$ filtered updates, i.e., $K_{\mathrm{probe}}\ge2$; Algorithm~\ref{alg:adaptive}).
Since $r_0=\|T(\bar z)-\bar z\|>0$ is the same for all probes and
$x\mapsto(x/r_0)^{1/K}$ is strictly increasing, for every finite $K$
\[
\operatorname*{arg\,min}_\alpha r_K(\alpha)=\operatorname*{arg\,min}_\alpha\bigl(r_K(\alpha)/r_0\bigr)^{1/K},
\]
i.e., the probe ranks parameters by their \emph{empirical} root rate over
the probe window. Under the hypotheses of Proposition~\ref{prop:ratio-consistency}
(locally affine $T$, nonzero dominant Riesz component) one also has, for each
fixed $\alpha$ with $q(\alpha)>0$, $(r_K(\alpha)/r_0)^{1/K}\to q(\alpha)$ and
$\log r_K(\alpha)=K\log q(\alpha)+o(K)$ as $K\to\infty$. No stronger statement
is claimed: the prefactor in $r_K(\alpha)$ is not $r_0$ in general (for
$G=\operatorname{diag}(0.9,0.5)$, $u=(1,1)$, $\alpha=0$ one has
$r_K/0.81^K\to0.1\neq r_0=\sqrt{0.26}$), Jordan blocks add polynomial
factors, and pointwise convergence for each $\alpha$ does not imply that the
minimizers of the finite-$K$ probe objective converge to $\alpha^\star_G$;
the search with $K_{\mathrm{probe}}=5$ is a heuristic whose failure modes are
documented in Section~\ref{sec:exp-boundary} and Remark~\ref{rem:acceptance-failure}.
Using $r_K$ rather than a single per-step ratio reduces the sensitivity
to any one ratio inside short probe windows; it does not remove
finite-window amplitude effects or transients.

\paragraph{A finite-window selection bound.}
The following elementary bound makes the previous paragraph quantitative for exact-argmin selectors such as the uniform grid of App.~\ref{app:supp-selectors} and for the acceptance test. It is a conditional explanation of when short probes can be trusted, not a certificate: its constants are not observable.

\begin{proposition}[Finite-window selection bound, affine case]
\label{prop:finite-window}
Let $T(z)=z^\star+G(z-z^\star)$ with $G=V\Lambda V^{-1}$ diagonalizable, eigenvalues $\lambda_j$, and $\rho(G)<1$, and let $\bar z\neq z^\star$. Put $v_0:=(G-I)(\bar z-z^\star)$, $c:=V^{-1}v_0$, and $\kappa:=\|V\|\,\|V^{-1}\|$. For a finite candidate set $\mathcal A\subset[0,1)$ let $J$ be the set of indices $j$ such that $|p_\alpha(\lambda_j)|=q(\alpha)$ for some $\alpha\in\mathcal A$, and $\gamma:=\min_{j\in J}|c_j|/\|c\|$. For $K\ge1$ let $r_K(\alpha):=\|p_\alpha(G)^Kv_0\|$, which is the residual $\|T(z)-z\|$ after $K$ filtered updates $z\leftarrow\alpha z+(1-\alpha)T(T(z))$ from $\bar z$, and let $\hat\alpha\in\arg\min_{\alpha\in\mathcal A}r_K(\alpha)$. If $\gamma>0$, then
\begin{equation}\label{eq:finite-window}
q(\hat\alpha)\;\le\;(\kappa/\gamma)^{1/K}\,\min_{\alpha\in\mathcal A}q(\alpha).
\end{equation}
If $\mathcal A$ is a grid on $[0,\tfrac12]$ with spacing $h$ containing $0$, then $\min_{\mathcal A}q\le\min_{[0,1]}q+(1+\rho^2)h/2$.
\end{proposition}
\begin{proof}
Since $G-I$ commutes with $p_\alpha(G)$, the residual after $K$ updates from $\bar z$ is $(G-I)p_\alpha(G)^K(\bar z-z^\star)=p_\alpha(G)^Kv_0$; $v_0\neq0$ because $G-I$ is invertible. Write $p_\alpha(G)^Kv_0=Vw$ with $w_j=p_\alpha(\lambda_j)^Kc_j$. Then $r_K(\alpha)\le\|V\|\,\|w\|\le\|V\|\,q(\alpha)^K\|c\|$ for every $\alpha$, while for an index $j^\star\in J$ attaining $q(\hat\alpha)$, $r_K(\hat\alpha)\ge\|V^{-1}\|^{-1}\|w\|\ge\|V^{-1}\|^{-1}|w_{j^\star}|\ge\|V^{-1}\|^{-1}q(\hat\alpha)^K\gamma\|c\|$. Combining with $r_K(\hat\alpha)\le r_K(\alpha)$ for a minimizer $\alpha$ of $q$ on $\mathcal A$ gives $q(\hat\alpha)^K\le(\kappa/\gamma)\min_{\mathcal A}q^K$. For the grid statement, each $|p_\alpha(\lambda_j)|=|\alpha(1-\lambda_j^2)+\lambda_j^2|$ is $(1+\rho^2)$-Lipschitz in $\alpha$, hence so is $q$, and the minimizer of $q$ on $[0,1]$ lies in $[0,\rho^2/(1+\rho^2)]\subset[0,\tfrac12]$ (Lemma~\ref{lem:search-interval}), within $h/2$ of a grid point.
\end{proof}

The bound isolates the three channels through which short probes fail: non-normality ($\kappa$), under-excitation of a mode that decides the factor of some candidate ($\gamma$), and the window length ($K$); a spectral loss of at most $1+\eta$ relative to the best candidate is guaranteed once $K\ge\log(\kappa/\gamma)/\log(1+\eta)$. At the default $K=4$ it is far from a certificate: $\gamma\le|J|^{-1/2}$ always, so a $10\%$ guarantee at $K=4$ is impossible whenever three or more modes decide candidate factors, and since $\bar z$ is the output of $K_{\mathrm{burn}}$ steps of $T^2$, the coefficient of a mode $\lambda_j$ carries the factor $\lambda_j^{2K_{\mathrm{burn}}}$, which makes $\gamma$ tiny for every subdominant mode that decides the factor of some candidate. The bound covers the grid selector (an exact argmin over $\mathcal A$) and the acceptance test: with $\mathcal A=\{0,\hat\alpha\}$ and $r_K(\hat\alpha)<(1-\delta_{\mathrm{acc}})\,r_K(0)$ the same argument gives $q(\hat\alpha)\le\bigl((1-\delta_{\mathrm{acc}})\kappa/\gamma\bigr)^{1/K}\rho^2$, a bound on the harm an accepted candidate can do. It does not cover golden-section search, whose bracketing assumes a unimodal probe objective, it concerns the spectral factor only and not the finite-horizon cost from $\bar z$, and it does not extend to Jordan blocks (there $r_K/q^K$ grows polynomially in $K$ and no $K$-independent $\kappa$ exists) or to nonlinear maps (Remark~\ref{rem:nonlinear-counterexample}). Of the instances of Table~\ref{tab:main} it applies to the warm-started small OT instance after active-set identification (App.~\ref{app:ot-diagnostics}), not to the two $50{\times}50$ instances ($\rho(G)=1$ on the full state) or to the renormalized power maps.

\emph{Illustration}. On the instance of Remark~\ref{rem:acceptance-failure} with the initial amplitude $\delta$ of the slow mode varied from $10^{-2}$ to $10^{-8}$ ($\kappa=1$; the slow mode is the only factor-deciding one, $\gamma=1.2\cdot10^{-2}\,\delta$), the uniform grid selects $\hat\alpha=4/26$ at $K=4$ for every $\delta$ (spectral loss $0.3\%$, bound factor $9.7$ to $305$) and first selects the spectral optimum $\alpha=0$ at $K=9,10,12,14,15,17,19$: the window needed to see the slow mode grows like $1.68\log_{10}(1/\delta)$, matching $\ln10/\ln\bigl(q(0)/|p_0(\lambda_{\mathrm{pair}})|\bigr)=1.685$, whereas the sufficient window of the bound is $96$ to $241$; the bound is a worst case, loose by one to two orders of magnitude here, and it is never violated. On the $\theta=\pi/2$ instance of Table~\ref{tab:boundary}, after the $30$ burn-in steps the two real modes have relative amplitudes $4.8\cdot10^{-15}$ and $10^{-32}$ in the residual (bound factor $3.8\cdot10^{3}$ at $K=4$ with $\gamma$ over the factor-deciding modes); the grid's endpoint choice $\hat\alpha=0.5$ has a $29\%$ worse spectral factor than the grid optimum $\alpha=6/26$ ($0.676$ vs.\ $0.523$, decided by the real mode $0.6\rho$) but reaches the tolerance in $12$ $T$-calls from $\bar z$ against $74$ for the spectral optimum, because over that horizon only the near-annihilated dominant pair matters. The spectral loss that the bound controls and the finite-horizon cost can thus disagree, and there the selector's choice is the right one for the run.

\paragraph{Global convergence of the retained trajectory.}
Every probe and the locked phase run $\mathsf S_\alpha$ with $\alpha\in[0,\tfrac12]$; Proposition~\ref{prop:averaged} covers $\alpha\in(0,1)$ and $\mathsf S_0=T^2$ is averaged with $\operatorname{Fix}T^2=\operatorname{Fix}T$. Probes are discarded, so for FNE $T$ the retained trajectory is a finite burn-in followed by the KM iteration of one fixed averaged map from $\bar z$, and Theorem~\ref{thm:global} applies to it whatever $\hat\alpha$ is selected; convergence neither requires an accurate $\hat\alpha$ nor implies a speedup. In non-FNE settings Algorithm~\ref{alg:adaptive} is a local heuristic supported by Theorem~\ref{thm:ns}.

\begin{remark}[The acceptance test can accept an asymptotically worse parameter]
\label{rem:acceptance-failure}
Let $G=\operatorname{diag}\bigl(0.99,\tfrac12R(\pi/3)\bigr)$, which is the Jacobian of
an FNE linear map, and $\bar z=(10^{-4},1,0)$, $K_{\mathrm{probe}}=5$. The slow real mode
is nonzero but initially under-excited. The spectral factor is minimized at
$\alpha=0$: $q(0)=0.9801<q(1/7)=0.98294$. Yet, with probe residuals measured after
$K_{\mathrm{probe}}$ filtered updates, $r_5(1/7)/r_5(0)\approx0.247<1-\delta_{\mathrm{acc}}$
(and $\approx0.327$ with the residual measured inside the last update), so the
candidate $\alpha=1/7$ passes the acceptance test although it worsens the
asymptotic factor. The example satisfies the Riesz condition of
Proposition~\ref{prop:ratio-consistency}, so it is not excluded by that result.
The test is therefore an empirical safeguard against the most common
failure (a candidate that is worse than $\alpha=0$ over the probe window), not a
no-harm guarantee; longer probes or burn-ins do not uniformly remove the
issue (Section~\ref{sec:exp-boundary}).
\end{remark}

\begin{figure}[h]
  \centering
  \includegraphics[width=\textwidth]{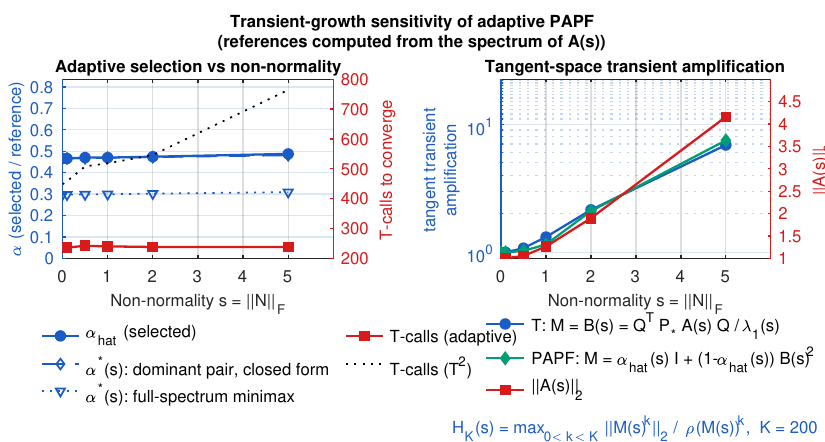}
  \caption{\textbf{Transient growth under non-normal perturbation.} $A(s)=D+sN_0$ ($N_0$ strictly upper triangular, $\|N_0\|_F=1$), $s\in[0,5]$, $8{\times}8$ power-method instance with $\rho(0)=0.95$ (adaptive rule without the acceptance test). Left: selected $\hat\alpha(s)$ against the single-pair and full-spectrum references computed from the true spectrum of $A(s)$, and $T$-calls of the adaptive rule and of $T^2$. Right: tangent-space transient amplification $H_K(s)$ ($K=200$) of the $T$ and PAPF tangent Jacobians, and $\|A(s)\|_2$.}
  \label{fig:transient}
\end{figure}

\paragraph{Non-normality and transient growth.}
Local linear convergence is asymptotic: for non-normal $G$ with significant pseudospectrum, $\|G^k\|$ can transiently overshoot $\rho(G)^k$ (the classical ``hump'') before settling, and short residual probes inside the hump can mismeasure $\hat q$. A burn-in can reduce some transient effects, but no fixed burn-in length guarantees asymptotic probing: its effect is instance-dependent and need not be monotone. In the unguarded power-method ablation below the tested outcomes follow $K_{\mathrm{burn}}$ modulo $3$ (the dominant linearized phase repeats every three $T^2$ steps) rather than the burn-in length: $K_{\mathrm{burn}}=100$ fails where $99$ and $101$ succeed. The burn-in length is therefore an empirical tuning choice.
The ablation over $(K_{\mathrm{burn}},K_{\mathrm{probe}},\delta)$ on a non-normal power-method instance shows the grid points $K_{\mathrm{burn}}\in\{20,30,50\}$ recovering $7$--$17\times$ speedup while $K_{\mathrm{burn}}\in\{10,100\}$ with the shortest probes return $\hat\alpha<0.01$; as shown below, the tested outcomes follow $K_{\mathrm{burn}}\bmod 3$ (the dominant phase) rather than a burn-in-length window, so we do not recommend a different default (the $(30,5,0.005)$ setting is used for every Table~\ref{tab:main} result; Section~\ref{sec:exp-boundary} and this appendix vary the settings deliberately and say so), and under the perturbations of Figure~\ref{fig:transient} the selection tracks the per-$s$ single-pair reference.

\paragraph{Memory complexity.}
PAPF stores only two extra iterates $w_1=T(z^k)$, $w_2=T(w_1)$ of dimension $n$, so the memory overhead is $O(n)$ on top of $T$'s working set; the adaptive scheme additionally caches $\bar z$ and a constant number of probe scalars, also $O(n)$.

\begin{figure}[h]
  \centering
  \includegraphics[width=\textwidth]{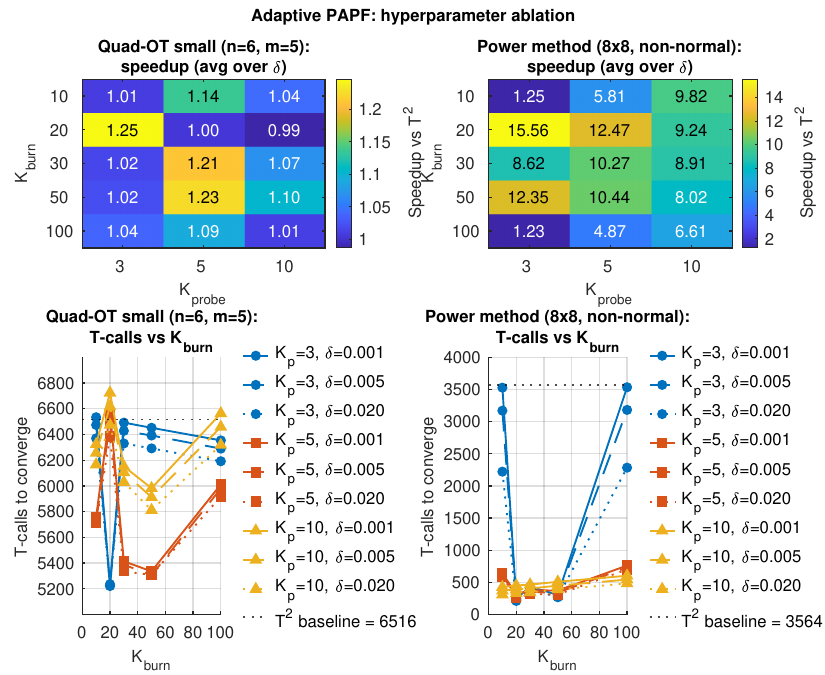}
  \caption{\textbf{Ablation over $(K_{\mathrm{burn}},K_{\mathrm{probe}},\delta)$ without the acceptance test.} Speedup over $T^2$ across $5{\times}3{\times}3$ configurations under the Table~\ref{tab:main} configuration (power method: residual $\le10^{-14}$, $T^2=3564$ $T$-calls; Quad-OT $6{\times}5$: warm start, $\|z-z^\star\|\le10^{-14}$ for all methods, $T^2=6516$). The tested power-method outcomes follow $K_{\mathrm{burn}}\bmod 3$ (the dominant linearized phase repeats every three $T^2$ steps) rather than $K_{\mathrm{burn}}$ monotonically; the Quad-OT panel is flat ($0.97$--$1.25\times$).}
  \label{fig:ablation}
\end{figure}

Figure~\ref{fig:ablation} sweeps $(K_{\mathrm{burn}},K_{\mathrm{probe}},\delta)\in\{10,20,30,50,100\}\times\{3,5,10\}\times\{0.001,0.005,0.02\}$ without the acceptance test, under exactly the Table~\ref{tab:main} configuration of the power-method instance ($\rho{=}0.99$, $\theta{=}\pi/3$; residual $\le10^{-14}$, renormalized; $T^2$ needs $3564$ $T$-calls) and of the small Quad-OT instance (warm start, $\|z-z^\star\|\le10^{-14}$ for every method; $T^2$ needs $6516$). On the power method the speedup over $T^2$ ranges from $1.0\times$ to $16.8\times$ over the $45$ cells ($\delta$-averaged heatmap $1.2$--$15.6\times$; best cells $(20,3)$, $(20,5)$, $(50,3)$). The failures at $K_{\mathrm{burn}}\in\{10,100\}$ with $K_{\mathrm{probe}}=3$ follow the phase of the dominant pair rather than the burn-in length: the dominant linearized phase repeats every three $T^2$ steps ($2\theta=2\pi/3$ per step), and the tested probe outcomes show a corresponding dependence on $K_{\mathrm{burn}}$ modulo three, an observed pattern rather than an exact periodicity of the nonlinear search; every tested $K_{\mathrm{burn}}\equiv1\pmod 3$ ($10$, $19$, $22$, $28$, $31$, $49$, $52$, $100$) returns $\hat\alpha<0.01$ and $2200$--$3500$ $T$-calls (depending on $\delta$), whereas $K_{\mathrm{burn}}\equiv2$ ($20$, $29$, $32$, $50$, $98$, $101$) and $\equiv0$ ($18$, $21$, $30$, $48$, $51$, $99$, $102$) give $230$--$540$ at $\delta=0.005$; longer probes damp but do not remove the pattern. The Quad-OT panel is flat ($0.97$--$1.25\times$): the search hyperparameters matter little there. The guarded default $(30,5,0.005)$ with $\delta_{\mathrm{acc}}=0.02$ used for Table~\ref{tab:main} is not varied by this ablation. Figure~\ref{fig:transient} perturbs a separate $8{\times}8$ power-method matrix, $A(s)=D+sN_0$ with $N_0$ strictly upper triangular, $\|N_0\|_F=1$, $s\in[0,5]$ (tolerance $10^{-10}$; adaptive rule without the acceptance test). Because the complex pair sits in a $2{\times}2$ block, the perturbation changes the spectrum as well as the nonnormality: $\rho(s)$ grows from $0.950$ to $0.971$ and the dominant angle from $1.047$ to $1.060$, so the references in the figure are recomputed from the true tangent spectrum at each $s$. The selected $\hat\alpha(s)\in[0.466,0.487]$ tracks the single-pair closed form $\alpha^\star_{\mathrm{pair}}(s)\in[0.466,0.481]$ rather than the full-spectrum minimax $\alpha^\star_G(s)\in[0.297,0.309]$, because the subdominant real mode $0.6$ is weakly excited within the probe window (the same mechanism as in Remark~\ref{rem:acceptance-failure}); it still reduces the $T$-calls from $448$--$764$ for $T^2$ (growing with $s$) to $236$--$242$. The right panel reports the tangent-space transient amplification $H_K(s)=\max_{0\le k\le K}\|M(s)^k\|_2/\rho(M(s))^k$ with $K=200$ (unchanged at $K=2000$), for $M=B(s)=Q^\top G(s)Q$, the tangent Jacobian of $T$ ($G(s)=P_\star(s)A(s)/\lambda_1(s)$, $Q$ an orthonormal basis of $(v^\star(s))^\perp$), and for the PAPF tangent Jacobian $\hat\alpha(s)I+(1-\hat\alpha(s))B(s)^2$: $H_K$ grows from $1.00$ at $s=0$ ($A(0)$ is normal) to $6.9$ ($T$) and $7.5$ (PAPF) at $s=5$, so the sweep does increase transient growth. $H_K$ is an operator-norm quantity, not the amplification along any single trajectory.

\subsection{Equal-budget parameter selectors}
\label{app:supp-selectors}

To separate the contribution of the golden-section component from that of
the probe budget, Table~\ref{tab:selectors} compares Algorithm~\ref{alg:adaptive}
with two selectors of identical cost ($60$ burn-in plus $140$ search
$T$-calls, verified with a counting wrapper) under the Table~\ref{tab:main}
protocol: (i) a \emph{uniform-grid} PAPF selector that probes the $14$
equispaced values $\alpha_i=i/26$, $i=0,\dots,13$, with the same
$K_{\mathrm{probe}}=5$ probes, takes the smallest probe residual, and applies
the same acceptance margin against the $\alpha=0$ probe (which is one of
the grid points); and (ii) an \emph{adaptive relaxed KM} rule with the same
structure ($60$ plain $T$ steps of burn-in, golden-section search over
$\beta\in[0,\tfrac12]$ with probes of ten KM steps, two acceptance probes,
then the locked KM iteration $\hat\beta z+(1-\hat\beta)T(z)$). Golden section
and the grid agree within $1.3\%$ on eight of the nine instances and make
identical acceptance decisions; the exception is the power method, where
the five-step probe objective is bimodal (probe residuals $0.55$ at
$\alpha=0.23$, $1.38$ at $0.42$, $0.50$ at $0.5$): golden section converges
to the interior local minimum ($\hat\alpha=0.247$, $368$ $T$-calls) and the
grid to the endpoint ($\hat\alpha=0.5$, $306$), while the best fixed
$\alpha=0.378$ ($118$) sits where the probe residual is large, so neither
short-probe selector finds it. The adaptive KM rule wins on the three
instances where relaxed KM is the better filter (Markov chain, PageRank,
toy), ties on the large OT instance (all three rules fall back), and loses
elsewhere; it falls back on Iris (probe ratio $0.9996$) and never reaches
its best fixed count, because the search cost dominates on the cheap
instances and a ten-step probe cannot certify the small asymptotic gain of
$\beta\approx0.11$--$0.13$ on the OT instances. For the record, the Iris
acceptance in Table~\ref{tab:main} is marginal: its probe ratio is $0.9797$
against the threshold $0.98$, so $\delta_{\mathrm{acc}}=0.03$ would turn it
into a fallback ($\approx21{,}400$ $T$-calls).

\begin{table}[h]
\centering\footnotesize
\setlength{\tabcolsep}{3pt}
\caption{Equal-budget selectors under the Table~\ref{tab:main} protocol: $T$-calls to tolerance with the selected parameter in parentheses ($0$ = fallback). Golden-section PAPF is the column ``search'' of Table~\ref{tab:main}; best fixed KM is the Table~\ref{tab:main} value.}
\label{tab:selectors}
\begin{tabular}{lrrrrr}
\toprule
Instance & $T^2$ & Golden section (PAPF) & Uniform grid (PAPF) & Adaptive KM & Best fixed KM \\
\midrule
Quad-OT ($6{\times}5$)     & 6516  & 5408 (0.39)  & 5340 (0.38)  & 5640 (0.42)  & 3625 (0.11) \\
Quad-OT ($50{\times}50$)   & 33356 & 33496 (0)    & 33496 (0)    & 33494 (0)    & 31008 (0.11) \\
Iris OT                    & 21264 & 15392 (0.38) & 15454 (0.38) & 21403 (0)    & 16864 (0.13) \\
Power method               & 3564  & 368 (0.25)   & 306 (0.50)   & 510 (0.26)   & 245 (0.49) \\
Markov chain               & 1558  & 288 (0.49)   & 288 (0.50)   & 244 (0.49)   & 46 (0.49) \\
PageRank                   & 1616  & 290 (0.49)   & 292 (0.50)   & 246 (0.49)   & 49 (0.49) \\
Synthetic $\pi/4$          & 3200  & 382 (0.50)   & 382 (0.50)   & 619 (0.33)   & 386 (0.48) \\
Toy linear                 & 1404  & 326 (0.48)   & 330 (0.50)   & 319 (0.49)   & 157 (0.17) \\
Complex-dominant           & 2798  & 220 (0.48)   & 222 (0.50)   & 280 (0.49)   & 82 (0.50) \\
\bottomrule
\end{tabular}
\end{table}

\subsection{Repeated initializations and similarity transforms}
\label{app:supp-robustness}

Table~\ref{tab:robustness} reruns $T^2$, the best fixed PAPF parameter of
Table~\ref{tab:main}, and the complete guarded rule (default settings) from
$20$ random starts per instance under the Table~\ref{tab:main} protocol
(\texttt{rng(seed)}, seeds $1$--$20$; operator fixed): Gaussian starts,
normalized to the unit sphere for the power maps, for the power-method
family and the two synthetic operators; the warm-start protocol
$z^\star+10^{-6}\xi$ with a fresh $\xi$ for the small OT instance; and, at
$n{=}m{=}50$, the perturbed uniform plan $X^0\propto(1+\tfrac12u)$,
$u\sim U(0,1)$ entrywise, rescaled to unit mass, with $y^0=0$. For the two
prescribed-spectrum instances (power $8{\times}8$ and synthetic $\pi/4$) it
also redraws the similarity transform $P$ twenty times under the generator's
own rule, keeping the start (spectrum fixed, nonnormality varying). A
selection is \emph{harmful} if the adaptive run needs more $T$-calls than
$T^2$; tail rates are log-linear fits over the last $\min(200,\cdot)$
records of the locked phase, which on the fast instances is shorter than
$50$ records ($10$--$46$). The default starts reproduce Table~\ref{tab:main}
exactly.

Three observations. (i) On the power-method family, the synthetic
operators, and all $40$ similarity transforms there are $0$ fallbacks, $0$
harmful selections, and $0$ accepted runs with a worse tail rate than $T^2$
in $160$ runs; $\hat\alpha$ varies with the start on the two instances with
several subdominant modes (power $0.18$--$0.50$, synthetic $\pi/4$
$0.16$--$0.50$), but the adaptive $T$-calls stay within $290$--$424$ and
$370$--$592$ against $3000$--$3600$ for $T^2$. (ii) The warm-started small
OT instance is the weak spot: every start accepts an $\hat\alpha\in[0.33,0.50]$
far from the spectral optimum $0.058$, because at warm-start distance the
five-step probe residual is governed by the fast modes, which a large
$\alpha$ damps, while the tail rate at $\alpha\approx0.49$ equals that of
$T^2$; the search is neutral in the median ($1.03\times$, range
$0.98$--$1.29\times$; fixed $\alpha$: $1.89\times$ in every run), $8$ of $20$
selections are harmful (worst $+2.3\%$), $5$ have a strictly worse tail rate
(by at most $0.01\%$), and the Table~\ref{tab:main} start ($1.20\times$) is
the second most favorable of the $21$. (iii) At $n{=}m{=}50$ the perturbed
primal starts change the trajectories by only $\approx3\cdot10^{-4}$ over the
first $100$ $T$-calls (the first PDHG step moves the primal by $0.02$
regardless of $X^0$), so all $20$ large-OT starts give exactly the
Table~\ref{tab:main} counts and the Iris runs vary by at most $2$ $T$-calls
for $T^2$ and by $15{,}390$--$15{,}558$ for the adaptive rule, with the
acceptance ratio in $[0.9793,0.9798]$ against $0.98$ in every start. With a random dual start $y^0\sim N(0,I)$ instead (supplementary rows; $\|y^0\|=9.0$--$11.4$ against $\|y^\star\|=3.51$ and ${\approx}1.00$, i.e., $2.6$--$3.2\times$ and $9.0$--$11.4\times$), the third $T^2$ step clips the primal iterate entirely to zero and it stays zero for the next $86$--$141$ and $72$--$146$ steps (medians $108$ and $112$), during which the residual sits at the constant $\sigma\|c_r\|=0.01975$ (to $10^{-14}$); the burn-in and the probes fall inside this phase, so the probe residual is the same for every $\alpha$ up to rounding ($3\cdot10^{-15}$), the acceptance ratio is exactly $1$, and the guard falls back in all $40$ runs, at a cost of $140$ $T$-calls ($0.35$--$0.50\%$ and $0.59$--$0.66\%$ of the $T^2$ count) and forgoing the median fixed-$\alpha$ gains of $1.18\times$ and $1.26\times$.

\begin{table}[h]
\centering\scriptsize
\setlength{\tabcolsep}{2pt}
\caption{Twenty random starts per instance (rows 1--9), twenty random similarity transforms (rows 10--11), and the supplementary random-dual starts at $n{=}m{=}50$ (rows 12--13): median [min, max] $T$-calls (PAPF fixed: median), median per-run speedups, and counts of fallbacks, harmful selections, and accepted runs with a strictly worse tail rate than $T^2$.}
\label{tab:robustness}
\begin{tabular}{lrrrrrrr}
\toprule
Instance & $T^2$ & PAPF fixed & Adaptive & Spd.\ ada / fixed & Fallback & Harmful & Worse tail \\
\midrule
Quad-OT ($6{\times}5$), warm start & 6507 [6400, 6614] & 3446 & 6301 [5092, 6642] & 1.03 / 1.89 & 0/20 & 8/20 & 5/20 \\
Quad-OT ($50{\times}50$) & 33356 [33356, 33356] & 27884 & 33496 [33496, 33496] & 1.00 / 1.20 & 20/20 & 20/20 & 0 \\
Iris OT & 21264 [21264, 21266] & 14970 & 15411 [15390, 15558] & 1.38 / 1.42 & 0/20 & 0 & 0 \\
Power method & 3249 [3078, 3432] & 108 & 306 [292, 424] & 10.5 / 29.8 & 0/20 & 0 & 0 \\
Markov chain & 1652 [1592, 1760] & 96 & 293 [290, 298] & 5.6 / 17.2 & 0/20 & 0 & 0 \\
PageRank & 1662 [1532, 1852] & 98 & 294 [286, 304] & 5.6 / 16.8 & 0/20 & 0 & 0 \\
Synthetic $\pi/4$ & 3362 [3160, 3576] & 193 & 413 [376, 452] & 8.2 / 17.4 & 0/20 & 0 & 0 \\
Toy linear & 1405 [1310, 1434] & 156 & 323 [268, 334] & 4.4 / 9.0 & 0/20 & 0 & 0 \\
Complex-dominant & 2822 [2630, 2880] & 32 & 220 [220, 222] & 12.8 / 88.2 & 0/20 & 0 & 0 \\
\midrule
Power method, rand.\ $P$ & 3205 [3002, 3420] & 106 & 296 [290, 370] & 10.7 / 30.2 & 0/20 & 0 & 0 \\
Synthetic $\pi/4$, rand.\ $P$ & 3223 [2998, 3428] & 186 & 389 [370, 592] & 8.3 / 17.4 & 0/20 & 0 & 0 \\
\midrule
Quad-OT ($50{\times}50$), rand.\ $y^0$ & 34739 [27828, 39530] & 29488 & 34879 [27968, 39670] & 1.00 / 1.18 & 20/20 & 20/20 & 0 \\
Iris OT, rand.\ $y^0$ & 21564 [21154, 23792] & 16983 & 21704 [21294, 23932] & 0.99 / 1.26 & 20/20 & 20/20 & 0 \\
\bottomrule
\end{tabular}
\end{table}

\subsection{Search cost, selected-parameter performance, and where the search is run}
\label{app:supp-search}

Algorithm~\ref{alg:adaptive} and its defaults are those of Tables~\ref{tab:main}--\ref{tab:robustness}; the records below are those of Table~\ref{tab:robustness}, recomputed by a second script that reproduces every count, plus the experiments described in each paragraph.

\paragraph{Separating the search cost from the selected parameter.}
The burn-in of Algorithm~\ref{alg:adaptive} is $T^2$ itself, so continuing $T^2$ from the post-burn-in point $\bar z$ costs the $T^2$ count minus the $60$ burn-in $T$-calls (on the renormalized power maps the two trajectories agree up to rounding). Table~\ref{tab:decomposition} compares this count with the locked phase: the saving ``before search'' is ($T^2$ from $\bar z$) minus (locked phase), the part attributable to the selected parameter, and the saving ``after search'' subtracts the $140$ search $T$-calls, i.e., it is the difference of the two totals. On the power-method and synthetic rows the locked phase saves a median of $91$--$99\%$ of the remaining $T^2$ calls, and $77$--$92\%$ of the total $T^2$ count once the search is included. On the warm-started small OT instance the median saving is $5.1\%$ before and $2.9\%$ after the search; the locked phase is slower than $T^2$ in one run of twenty (by $10$ $T$-calls), and in seven of the eight harmful runs it is faster than $T^2$ (by $16$--$122$ $T$-calls) without amortizing the search: the loss there is the search cost. In these eight runs $\hat\alpha\in[0.49,0.50]$, where the tail rate equals that of $T^2$ (App.~\ref{app:supp-robustness}); the largest saving ($1600$ $T$-calls) belongs to the smallest selected parameter, $\hat\alpha=0.33$. On the three fallback rows the saving is $0$ before and $-140$ after the search.

\begin{table}[h]
\centering\scriptsize
\setlength{\tabcolsep}{2.5pt}
\caption{Search cost versus selected parameter on the twenty random starts of Table~\ref{tab:robustness} (rows 1--9 and 12--13). ``$T^2$ from $\bar z$'': the $T^2$ count minus the $60$ burn-in $T$-calls; ``locked'': the locked phase of Algorithm~\ref{alg:adaptive} (medians). Savings in $T$-calls, median [min, max] of the per-run differences, before and after the $140$-call search, with the median per-run percentage (of $T^2$ from $\bar z$ and of the $T^2$ total, respectively). ``Slower'': runs whose locked phase needs more $T$-calls than $T^2$ from $\bar z$; ``harmful'': runs needing more $T$-calls in total than $T^2$.}
\label{tab:decomposition}
\begin{tabular}{lrrrrrrrr}
\toprule
Instance & $T^2$ from $\bar z$ & Locked & Saving before search & \% & Saving after search & \% & Slower & Harmful \\
\midrule
Quad-OT ($6{\times}5$), warm start & 6447 & 6101 & 328 [$-10$, 1600] & 5.1 & 188 [$-150$, 1460] & 2.9 & 1/20 & 8/20 \\
Quad-OT ($50{\times}50$) & 33296 & 33296 & 0 [0, 0] & 0.0 & $-140$ [$-140$, $-140$] & $-0.4$ & 0/20 & 20/20 \\
Iris OT & 21204 & 15211 & 5993 [5846, 6014] & 28.3 & 5853 [5706, 5874] & 27.5 & 0/20 & 0/20 \\
Power method & 3189 & 106 & 3080 [2926, 3210] & 96.6 & 2940 [2786, 3070] & 90.5 & 0/20 & 0/20 \\
Markov chain & 1592 & 93 & 1499 [1442, 1602] & 94.2 & 1359 [1302, 1462] & 82.3 & 0/20 & 0/20 \\
PageRank & 1602 & 94 & 1508 [1386, 1688] & 94.1 & 1368 [1246, 1548] & 82.3 & 0/20 & 0/20 \\
Synthetic $\pi/4$ & 3302 & 213 & 3090 [2924, 3284] & 93.5 & 2950 [2784, 3144] & 87.7 & 0/20 & 0/20 \\
Toy linear & 1345 & 123 & 1225 [1126, 1272] & 90.9 & 1085 [986, 1132] & 77.1 & 0/20 & 0/20 \\
Complex-dominant & 2762 & 20 & 2742 [2550, 2798] & 99.2 & 2602 [2410, 2658] & 92.2 & 0/20 & 0/20 \\
Quad-OT ($50{\times}50$), rand.\ $y^0$ & 34679 & 34679 & 0 [0, 0] & 0.0 & $-140$ [$-140$, $-140$] & $-0.4$ & 0/20 & 20/20 \\
Iris OT, rand.\ $y^0$ & 21504 & 21504 & 0 [0, 0] & 0.0 & $-140$ [$-140$, $-140$] & $-0.6$ & 0/20 & 20/20 \\
\bottomrule
\end{tabular}
\end{table}

\paragraph{Do probe improvements translate into later savings?}
Let $r_{\bar z}=\|T(\bar z)-\bar z\|$, let $f_0$ and $f_{\hat\alpha}$ be the two acceptance probes, and define $d_0=\log(r_{\bar z}/f_0)$, the log-decay of $T^2$ over the probe window; $g_{\mathrm{probe}}=\log(r_{\bar z}/f_{\hat\alpha})/d_0$, the probe-implied $T$-call speedup of $\hat\alpha$; and $g_{\mathrm{real}}$, the realized ratio of the $T^2$ count from $\bar z$ to the count of the locked phase run with $\hat\alpha$ whether or not the test accepts it (the routine with the acceptance test switched off). For $d_0>0$ the acceptance test $f_{\hat\alpha}<(1-\delta_{\mathrm{acc}})f_0$ is equivalent to
\[
g_{\mathrm{probe}}>g_{\min}:=1+\frac{\log\bigl(1/(1-\delta_{\mathrm{acc}})\bigr)}{d_0},
\]
so a fixed margin over a fixed window certifies only speedups above a level that grows as the contraction of $T^2$ slows: $g_{\min}=1.13$ on the Markov chain, $1.32$ on Iris, $1.64$ on Quad-OT ($50{\times}50$), and $7.1$ at $n{=}m{=}200$ (Table~\ref{tab:probe-translation}, default starts). Where $T^2$ contracts measurably over the window, the probe is accurate when the gain is moderate or a single pair decides the rate: $1.33$ against $1.40$ on Iris, $17.7$ and $18.5$ against $17.0$ and $17.3$ on the Markov chain and PageRank, and $1.14$ against $1.17$ on Quad-OT ($50{\times}50$); it overestimates on the toy and synthetic $\pi/4$ instances ($95$ against $11$, $27$ against $17$), where a mode that is not visible in the window limits the rate of the locked phase. On Quad-OT ($50{\times}50$) the candidate $\hat\alpha=0.22$ would have saved $4726$ $T$-calls ($14\%$) and is rejected because $g_{\mathrm{probe}}<g_{\min}$: the search found a useful parameter that the test could not certify. Where $T^2$ barely moves, the probe misleads: at $n{=}m{=}200$ the residual of $T^2$ decays by $0.33\%$ over the window, $g_{\mathrm{probe}}=1.36$, and the candidate would have needed $36{,}172$ $T$-calls against $28{,}844$ for $T^2$ ($25\%$ more), so the fallback was the correct decision. On the small OT and power-method instances the residual of $T^2$ does not decrease over the four updates of the window ($d_0<0$ at the default starts and in $11$ and $14$ of the twenty random starts), no rate can be read off, and the small probe ratios ($0.31$, $0.37$) reflect quickly damped modes; the realized speedups are $1.24\times$ ($1.05\times$ in the median over the twenty starts) and $20.9\times$. An estimate of $d_0$, four times the per-step decay rate of the burn-in residuals, is available before the search and indicates whether its outcome can be informative ($0.033$ against $d_0=0.031$ on Quad-OT ($50{\times}50$); $0.007$ against $0.003$ at $n{=}m{=}200$, which gives the rough advance estimate $3.8$ of $g_{\min}=7.1$).

\begin{table}[h]
\centering\scriptsize
\setlength{\tabcolsep}{3pt}
\caption{Probe-implied and realized speedups at the default starts (notation of the text). ``Locked with $\hat\alpha$'' is run with the acceptance test switched off, so it is also available for the two rejected candidates. ``--'': $d_0\le0$ (the residual of $T^2$ does not decrease over the probe window). Quad-OT ($200{\times}200$) is the instance of Section~\ref{sec:exp-pdhg} (tolerance $10^{-10}$).}
\label{tab:probe-translation}
\begin{tabular}{lrcrrrrrrr}
\toprule
Instance & $\hat\alpha$ & Accepted & $f_{\hat\alpha}/f_0$ & $d_0$ & $g_{\min}$ & $g_{\mathrm{probe}}$ & $g_{\mathrm{real}}$ & $T^2$ from $\bar z$ & Locked with $\hat\alpha$ \\
\midrule
Quad-OT ($6{\times}5$), warm start & 0.393 & yes & 0.3073 & $-0.1317$ & -- & -- & 1.24 & 6456 & 5208 \\
Quad-OT ($50{\times}50$) & 0.223 & no & 0.9956 & $+0.0314$ & 1.64 & 1.14 & 1.17 & 33296 & 28570 \\
Iris OT & 0.377 & yes & 0.9796 & $+0.0632$ & 1.32 & 1.33 & 1.40 & 21204 & 15192 \\
Quad-OT ($200{\times}200$) & 0.309 & no & 0.9988 & $+0.0033$ & 7.11 & 1.36 & 0.80 & 28844 & 36172 \\
Power method & 0.247 & yes & 0.3705 & $-0.6164$ & -- & -- & 20.86 & 3504 & 168 \\
Markov chain & 0.487 & yes & 0.0678 & $+0.1610$ & 1.13 & 17.72 & 17.02 & 1498 & 88 \\
PageRank & 0.487 & yes & 0.0694 & $+0.1525$ & 1.13 & 18.49 & 17.29 & 1556 & 90 \\
Synthetic $\pi/4$ & 0.498 & yes & 0.2808 & $+0.0480$ & 1.42 & 27.44 & 17.25 & 3140 & 182 \\
Toy linear & 0.485 & yes & $2.7\cdot10^{-7}$ & $+0.1616$ & 1.13 & 94.60 & 10.67 & 1344 & 126 \\
Complex-dominant & 0.485 & yes & $2.6\cdot10^{-7}$ & $+0.0985$ & 1.21 & 155 & 137 & 2738 & 20 \\
\bottomrule
\end{tabular}
\end{table}

\paragraph{Accuracy at which the search pays for itself.}
Table~\ref{tab:breakeven-accuracy} lists, at the default starts, the largest level of a decade ladder from which the adaptive run needs fewer $T$-calls than $T^2$ to bring the stopping measure below that level and below every smaller level of the ladder (terminal-sustained rule of App.~\ref{app:supp-pdgap}). On the power-method and synthetic instances the adaptive run is ahead once the measure has dropped by $0.1$ to $2.6$ decades from its first record, on Iris after $2.3$ decades, and on the small OT instance from the first ladder level; at the final tolerance it needs $4$--$13$ times fewer $T$-calls on the former and $1.2$ and $1.4$ times fewer on the two OT rows. It never breaks even on Quad-OT ($50{\times}50$) and at $n{=}m{=}200$, where it falls back. On Quad-OT ($50{\times}50$) the best fixed parameter itself is behind $T^2$ at the levels $10^{-4}$ to $10^{-6}$ ($17{,}694$ against $15{,}046$ $T$-calls at $10^{-4}$), for the reason given next.

\begin{table}[h]
\centering\scriptsize
\setlength{\tabcolsep}{3pt}
\caption{Accuracy from which Algorithm~\ref{alg:adaptive} is ahead of $T^2$ (default starts; stopping measure of Table~\ref{tab:main}; terminal-sustained counts). ``Break-even level'': largest decade level from which the adaptive count is below the $T^2$ count at that level and at every smaller level, with the number of decades below the first record in parentheses, and the two counts at that level.}
\label{tab:breakeven-accuracy}
\begin{tabular}{lrcrrcrrr}
\toprule
 & & \multicolumn{3}{c}{Break-even} & \multicolumn{4}{c}{Final tolerance} \\
\cmidrule(lr){3-5}\cmidrule(lr){6-9}
Instance & First record & level (decades) & $T^2$ & adaptive & level & $T^2$ & best fixed & adaptive \\
\midrule
Quad-OT ($6{\times}5$), warm start & $5.87\cdot10^{-6}$ & $10^{-6}$ (0.8) & 536 & 432 & $10^{-14}$ & 6516 & 3416 & 5408 \\
Quad-OT ($50{\times}50$) & $2.00\cdot10^{-2}$ & none & -- & -- & $10^{-12}$ & 33356 & 27884 & 33496 \\
Iris OT & $2.00\cdot10^{-2}$ & $10^{-4}$ (2.3) & 2692 & 1062 & $10^{-12}$ & 21264 & 14970 & 15392 \\
Power method & $1.25\cdot10^{0}$ & $10^{0}$ (0.1) & 366 & 214 & $10^{-14}$ & 3564 & 118 & 368 \\
Markov chain & $3.92\cdot10^{-1}$ & $10^{-3}$ (2.6) & 300 & 216 & $10^{-14}$ & 1558 & 90 & 288 \\
PageRank & $1.36\cdot10^{0}$ & $10^{-2}$ (2.1) & 252 & 214 & $10^{-14}$ & 1616 & 96 & 290 \\
Synthetic $\pi/4$ & $1.06\cdot10^{0}$ & $10^{-1}$ (1.0) & 264 & 214 & $10^{-14}$ & 3200 & 186 & 382 \\
Toy linear & $1.99\cdot10^{0}$ & $10^{-2}$ (2.3) & 264 & 204 & $10^{-12}$ & 1404 & 156 & 326 \\
Complex-dominant & $8.21\cdot10^{0}$ & $10^{-1}$ (1.9) & 278 & 204 & $10^{-12}$ & 2798 & 32 & 220 \\
Quad-OT ($200{\times}200$) & $5.00\cdot10^{-3}$ & none & -- & -- & $10^{-10}$ & 28904 & 26636 & 29044 \\
\bottomrule
\end{tabular}
\end{table}

\paragraph{Where the search is run.}
On Quad-OT ($50{\times}50$) the residual of $T^2$ falls to about $2\cdot10^{-4}$ within the first $3000$ $T$-calls, stays at $1.995\cdot10^{-4}$ until about $T$-call $14{,}600$ (the plateau of App.~\ref{app:ot-diagnostics}), and then decays geometrically at $0.00198$ per $T^2$ step, which is $-\log a$. On the plateau the iteration is a translation in the dual variable (at $T$-call $12{,}000$ consecutive increments $T(z)-z$ differ by $4\cdot10^{-6}$ in relative norm and their primal part is $2\cdot10^{-5}$ of the total), and a filter slows a translation by the factor $1-\alpha$: with the best fixed $\alpha=0.15$ the residual first leaves the plateau at $T$-call $17{,}316$ instead of $14{,}720$, a ratio $1.176=1/(1-\alpha)$. Table~\ref{tab:search-placement} runs the unchanged routine with the search started after $K_{\mathrm{burn}}$ steps of $T^2$, for values of $K_{\mathrm{burn}}$ in the transient, on the plateau, and in the linear phase, and with three probe lengths; $K_{\mathrm{burn}}$ is set by hand from the known residual history, so this is a controlled experiment and not a practical rule. Started at the default point or on the plateau the search falls back (on the plateau the probes tie to five digits). Started in the transient ($T$-calls $500$ and $2000$) it accepts $\hat\alpha\approx0.4$--$0.5$ in five of six runs, which then cross the plateau at reduced speed: $0.75$--$0.87\times$. Started in the linear phase ($T$-calls $16{,}000$ to $20{,}000$) it accepts in nine of nine runs and the complete run is $1.12$--$1.31\times$ faster than $T^2$, in six of the nine also faster than the best fixed parameter ($1.20\times$), because $T^2$ is kept through the plateau; at the onset of the linear phase ($T$-call $15{,}000$) only the longest probe accepts. Geometric decay of the residual is the observable signature of the locally affine regime of Proposition~\ref{prop:ratio-consistency}, which the default burn-in does not reach on this instance. Being in that regime is necessary for the probes to see the dynamics that persist; it does not make the selection optimal: the accepted parameters ($\hat\alpha=0.43$--$0.50$) are far above the diagnostic optimum $0.165$ of the non-unit spectrum, as on the warm-started small instance (App.~\ref{app:supp-robustness}), so the proposition does not explain the size of the gain. The longer setting $(200,30)$ of Section~\ref{sec:exp-boundary} failed for the same reason: its search runs at $T$-call $400$, in the transient. The spectral information that the search samples once is available in every step; the residual rule of Section~\ref{sec:adaptive} uses it.

\begin{table}[h]
\centering\scriptsize
\setlength{\tabcolsep}{3pt}
\caption{Quad-OT ($50{\times}50$): the routine of Algorithm~\ref{alg:adaptive} with the search started after $K_{\mathrm{burn}}$ steps of $T^2$ ($2K_{\mathrm{burn}}$ $T$-calls) and probe length $K_{\mathrm{probe}}\in\{5,20,50\}$ ($\delta$, $\delta_{\mathrm{acc}}$ at their defaults). Per run: the candidate $\hat\alpha$ ($^{\ast}$: rejected by the acceptance test, the run continues with $T^2$), the total $T$-calls, and the speedup over $T^2$ ($33{,}356$ $T$-calls; best fixed $\alpha=0.15$: $27{,}884$, $1.20\times$).}
\label{tab:search-placement}
\begin{tabular}{rlr rrr rrr rrr}
\toprule
 & & & \multicolumn{3}{c}{$K_{\mathrm{probe}}=5$} & \multicolumn{3}{c}{$K_{\mathrm{probe}}=20$} & \multicolumn{3}{c}{$K_{\mathrm{probe}}=50$} \\
\cmidrule(lr){4-6}\cmidrule(lr){7-9}\cmidrule(lr){10-12}
Start ($T$-call) & Phase & Residual & $\hat\alpha$ & total & $\times$ & $\hat\alpha$ & total & $\times$ & $\hat\alpha$ & total & $\times$ \\
\midrule
60 & transient (default) & $1.657\cdot10^{-2}$ & 0.22$^{\ast}$ & 33496 & 1.00 & 0.02$^{\ast}$ & 33916 & 0.98 & 0.03$^{\ast}$ & 34756 & 0.96 \\
500 & transient & $1.066\cdot10^{-3}$ & 0.49 & 43210 & 0.77 & 0.50 & 44188 & 0.75 & 0.41 & 38306 & 0.87 \\
2000 & transient & $2.244\cdot10^{-4}$ & 0.50$^{\ast}$ & 33496 & 1.00 & 0.50 & 42700 & 0.78 & 0.46 & 40962 & 0.81 \\
8000 & plateau & $1.995\cdot10^{-4}$ & 0.50$^{\ast}$ & 33496 & 1.00 & 0.50$^{\ast}$ & 33916 & 0.98 & 0.44$^{\ast}$ & 34756 & 0.96 \\
14000 & plateau & $1.995\cdot10^{-4}$ & 0.19$^{\ast}$ & 33496 & 1.00 & 0.46$^{\ast}$ & 33916 & 0.98 & 0.43$^{\ast}$ & 34756 & 0.96 \\
15000 & onset & $1.179\cdot10^{-4}$ & 0.20$^{\ast}$ & 33496 & 1.00 & 0.22$^{\ast}$ & 33916 & 0.98 & 0.26 & 26070 & 1.28 \\
16000 & linear & $3.011\cdot10^{-5}$ & 0.50 & 28398 & 1.17 & 0.48 & 28504 & 1.17 & 0.50 & 29658 & 1.12 \\
18000 & linear & $4.106\cdot10^{-6}$ & 0.43 & 25454 & 1.31 & 0.48 & 26598 & 1.25 & 0.45 & 26948 & 1.24 \\
20000 & linear & $5.589\cdot10^{-7}$ & 0.49 & 26000 & 1.28 & 0.47 & 26358 & 1.27 & 0.49 & 27268 & 1.22 \\
\bottomrule
\end{tabular}
\end{table}

\subsection{The residual rule: implementation, relation to existing methods, and experiments}
\label{app:supp-residual}

This subsection complements Section~\ref{sec:adaptive}, which states the rule (Algorithm~\ref{alg:residual}) and its properties (Proposition~\ref{prop:residual-rule}; proof and Remark~\ref{rem:variable-limits} in App.~\ref{app:proofs}). App.~\ref{app:supp-search} shows that the search of Algorithm~\ref{alg:adaptive} fails through its cost and through the point at which it samples the iteration; the rule has no search, no acceptance test, and no constant to tune (its first two steps are unfiltered). The results of Algorithm~\ref{alg:adaptive} are reported next to those of the rule.

\paragraph{Implementation and cost.}
In terms of the least-squares fit $c\approx d_1b+d_0a$ of Section~\ref{sec:adaptive}, $|\hat w|^2=-d_0$, $\operatorname{Re}\hat w=d_1/2$, $|1-\hat w|^2=1-d_1-d_0$, and $\hat w_1+\hat w_2=d_1$. The estimates concern $H=G^2$, the only quantity on which the filter depends (eigenvalues $\pm\mu$ of $G$ are not distinguished and need not be). Each step costs the two $T$-calls of any PAPF or $T^2$ step and $O(d)$ further arithmetic: three updates of a vector of length $2d$ and one least-squares problem with $2d$ rows and two unknowns (\texttt{lsqminnorm} in MATLAB; $a$ and $b$ count as collinear when the problem is rank deficient at the default tolerance of that solver); two vectors of length $2d$ are kept between steps. We count $T$-calls, and $T$-call counts are not times: in our MATLAB implementation a step of the rule takes $2.0$, $3.4$ and $1.02$ times as long as a $T^2$ step for PageRank on the largest graph of App.~\ref{app:supp-real}, for Quad-OT ($50{\times}50$), and for heavy ball on logistic regression with the data set a9a ($1.4$, $1.8$ and $1.01$ for the variant that fits $\mathbf r_k$ alone). When $T$ is as cheap as a few passes over the iterate, as for PageRank and for PDHG, the arithmetic of the rule costs as much as the two $T$-calls or more, and savings in $T$-calls need not be savings in time: on Quad-OT ($50{\times}50$), the OT map that we timed, the step ratio $3.4$ and the $T$-call ratio $0.74$ give a run about $2.5$ times as long as that of $T^2$. They are savings in time when $T$ dominates the cost, as for the gradient evaluations. The fit depends on $v_{k-2},v_{k-1},v_k$ only through their inner products, so a leaner implementation is possible; we have not optimized it. The conventions of Table~\ref{tab:main} are kept: both $T$-calls of the last step are counted, the small OT instance is stopped on $\|z^{k+1}-z^\star\|$, and on the normalized power maps the iterate is renormalized after every step, so that~\eqref{eq:res-recursion} holds there to first order near the fixed point only. By~\eqref{eq:res-recursion}, $\mathbf r_{k+1}=(\alpha_kI+(1-\alpha_k)H)\,\mathbf r_k$; fitting the first residuals $\mathbf r_k$ alone, with $H$ in place of $\mathcal H$, has the same properties and is reported as a sensitivity variant.

\paragraph{Relation to existing methods.}
The rule combines known ingredients (App.~\ref{app:related}). A least-squares fit of a short linear recurrence to residuals of the running iteration, with complex pairs read off its roots, is the estimation step of the adaptive Chebyshev iteration of \citet{manteuffel1978adaptive}; \citet{poon2019trajectory} fit such a recurrence to the residuals of ADMM and extrapolate along it, and relate this to minimal polynomial and reduced rank extrapolation (see \citealp{brezinski1991extrapolation} for vector extrapolation). A fitted polynomial removes the estimated modes, but it is in general not a convex combination of iterates (for a pair of $G$ in the right half-plane the degree-two annihilator has a negative coefficient, Proposition~\ref{prop:annihilator}), and the guarantee of part~(ii) of Proposition~\ref{prop:residual-rule} is lost unless a safeguard is added. The rule uses the fit only to choose a member of the convex family $\alpha I+(1-\alpha)T^2$, so that every step remains an averaged step of $T^2$. In this it follows the online relaxation method of \citet{iutzeler2019generic}, who estimate a real dominant eigenvalue from residual norms and set the relaxation of an averaged operator by a closed form in every step, with convergence by the same KM argument; they also treat inertia and an alternated inertia, a non-convex two-step scheme that they tune online with a restart test. Since $\alpha I+(1-\alpha)T^2$ is a relaxation of the averaged operator $T^2$, the rule is an online under-relaxation of $T^2$ in their sense, driven by an estimated complex pair instead of a real eigenvalue. For a real dominant eigenvalue an over-relaxation ($\alpha<0$) can gain, which their method uses and the rule, restricted to $\alpha_k\ge0$, does not; we have not compared the two methods.

\paragraph{The instances of the paper.}
Table~\ref{tab:residual-default} reports the default starts of Table~\ref{tab:main}, the $n{=}m{=}200$ instance, and the FNE controls. On the three no-extrapolation OT maps the rule needs $3484$, $24{,}674$ and $14{,}560$ $T$-calls, $1.87\times$, $1.35\times$ and $1.46\times$ fewer than $T^2$; the best fixed parameters of Table~\ref{tab:main}, obtained from the spectrum or from a full-run grid, need $3416$, $27{,}884$ and $14{,}970$, and Algorithm~\ref{alg:adaptive} $5408$, $33{,}496$ and $15{,}392$. 
On the power-method and synthetic rows it is $8.8$--$77.7\times$ faster than $T^2$ and needs between $4$ and $24$ $T$-calls more than the best fixed parameter (runs of $36$ to $208$ $T$-calls, in which the two unfiltered first steps and the first estimates weigh); over the nine instances of Table~\ref{tab:main} it needs between $0.88$ and $1.20$ times the $T$-calls of the best fixed parameter. 
At $n{=}m{=}200$, where no parameter helps asymptotically, the rule needs $26{,}968$ $T$-calls ($T^2$: $28{,}904$; the fixed $\alpha=0.02$ found by a full-run grid: $26{,}636$; Algorithm~\ref{alg:adaptive}: $29{,}044$). 
On the FNE controls it costs at most $0.25\%$ more $T$-calls than $T^2$ ($8$, $24$ and $4$ calls), against $140$ for the search. 
With the same implementation and configuration as in Table~\ref{tab:baselines}, safeguarded Anderson acceleration with memory $1$, $2$ and $3$ needs between $1.65$ and $1.99$ times the $T$-calls of $T^2$ on the three OT maps and between $0.85$ and $1.37$ times on the other six instances, with two exceptions: memory $1$ does not reach the tolerance on the power method within its budget ($6001$ $T$-calls), and memory $3$ solves the three-dimensional toy problem in $9$ calls.

\begin{table}[h]
\centering\scriptsize
\setlength{\tabcolsep}{3pt}
\caption{The residual rule (Algorithm~\ref{alg:residual}) at the default starts: $T$-calls to the tolerance of Table~\ref{tab:main} ($10^{-10}$ at $n{=}m{=}200$). ``Best fixed'': the parameter of Table~\ref{tab:main}, which uses the spectrum or a full-run grid (for $T_{\mathrm{cp}}$ the best fixed parameter is $\alpha=0$, i.e., $T^2$). ``$\times$'': speedup of the rule over $T^2$. Last two columns: share of the steps with $\alpha_k>0$ and the mean of $\alpha_k$ over the run.}
\label{tab:residual-default}
\begin{tabular}{lrrrrrrr}
\toprule
Instance & $T^2$ & Best fixed ($\alpha$) & Algorithm~\ref{alg:adaptive} & Residual rule & $\times$ & $\alpha_k>0$ & mean $\alpha_k$ \\
\midrule
Quad-OT ($6{\times}5$), warm start & 6516 & 3416 (0.06) & 5408 & 3484 & 1.87 & 45\% & 0.077 \\
Quad-OT ($50{\times}50$) & 33356 & 27884 (0.15) & 33496 & 24674 & 1.35 & 40\% & 0.093 \\
Iris OT & 21264 & 14970 (0.27) & 15392 & 14560 & 1.46 & 97\% & 0.261 \\
Power method & 3564 & 118 (0.38) & 368 & 142 & 25.10 & 75\% & 0.360 \\
Markov chain & 1558 & 90 (0.49) & 288 & 94 & 16.57 & 96\% & 0.466 \\
PageRank & 1616 & 96 (0.49) & 290 & 102 & 15.84 & 92\% & 0.447 \\
Synthetic $\pi/4$ & 3200 & 186 (0.49) & 382 & 208 & 15.38 & 88\% & 0.431 \\
Toy linear & 1404 & 156 (0.14) & 326 & 160 & 8.78 & 98\% & 0.135 \\
Complex-dominant & 2798 & 32 (0.42) & 220 & 36 & 77.72 & 89\% & 0.380 \\
Quad-OT ($200{\times}200$) & 28904 & 26636 (0.02) & 29044 & 26968 & 1.07 & 20\% & 0.018 \\
\midrule
$T_{\mathrm{cp}}$, Quad-OT ($6{\times}5$) & 3214 & -- & 3354 & 3222 & 1.00 & 2\% & 0.003 \\
$T_{\mathrm{cp}}$, Quad-OT ($50{\times}50$) & 22146 & -- & 22286 & 22170 & 1.00 & 1\% & 0.001 \\
$T_{\mathrm{cp}}$, Iris OT & 8966 & -- & 9106 & 8970 & 1.00 & 0\% & 0.001 \\
\bottomrule
\end{tabular}
\end{table}

\begin{figure}[h]
  \centering
  \includegraphics[width=\textwidth]{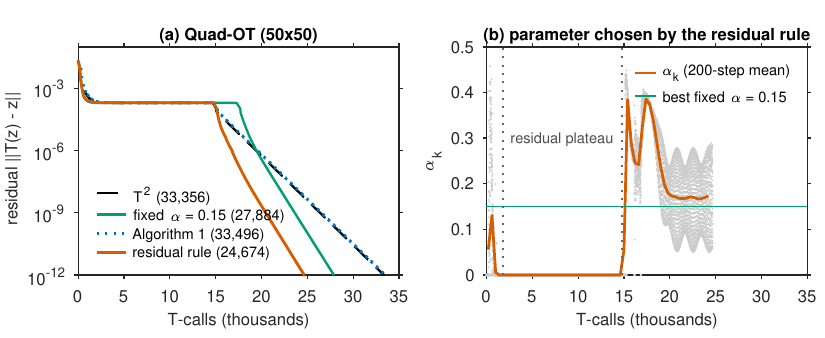}
  \caption{\textbf{The residual rule on Quad-OT ($50{\times}50$).} (a)~Residual against $T$-calls ($T$-calls to $10^{-12}$ in the legend); Algorithm~\ref{alg:adaptive} falls back to $T^2$ after its search. (b)~The parameter $\alpha_k$ chosen by Algorithm~\ref{alg:residual} (gray: every step; orange: mean over $200$ steps). On the residual plateau, where every $\alpha>0$ slows the iteration (App.~\ref{app:supp-search}), the rule sets $\alpha_k=0$; afterward its running mean settles near the best fixed parameter.}
  \label{fig:residual-rule}
\end{figure}

\paragraph{What the rule selects.}
Figure~\ref{fig:residual-rule} shows the run on Quad-OT ($50{\times}50$), the instance on which Algorithm~\ref{alg:adaptive} falls back and on which the search is decided by where it is run (Table~\ref{tab:search-placement}). On the residual plateau ($6502$ steps) the estimates give no parameter that helps (they are real, with a nonnegative sum or with a modulus of at least one, in $92\%$ of the steps and form a pair that violates the criterion in the others), so the rule sets $\alpha_k=0$ in every step: the iteration crosses the plateau at the speed of $T^2$ and leaves it (first residual below $1.9\cdot10^{-4}$, as in App.~\ref{app:supp-search}) at $T$-call $14{,}798$ ($T^2$: $14{,}720$; best fixed $\alpha=0.15$: $17{,}316$). 
After the plateau $\alpha_k>0$ in $96\%$ of the steps; from $T$-call $20{,}000$ on its mean is $0.169$, against $0.15$ for the best fixed parameter of the full-run grid and $0.165$ for the diagnostic minimax over the non-unit spectrum (Section~\ref{sec:exp-pdhg}). 
Table~\ref{tab:residual-late} makes the same comparison on the other instances. In the second half of each run the median parameter of the rule agrees to within $10^{-8}$ with the closed form~\eqref{eq:alpha-opt} of the dominant pair on the power-method, Markov, PageRank and synthetic $\pi/4$ instances and with the full-spectrum minimax of Corollary~\ref{cor:optimal} on the toy instance, consistent with part~(iii) of Proposition~\ref{prop:residual-rule} once two eigenvalues of $G^2$ carry the residual (the part is stated for affine maps; the power maps are normalized); it is $0.425$ against the minimax $0.424$ on the complex-dominant instance, and its mean is $0.272$ on Iris against the grid optimum $0.27$ and the diagnostic minimax $0.276$. On the power method it is the single-pair value $0.493$ and not the full-spectrum minimax $0.378$ of Table~\ref{tab:main}, which also balances the real mode $0.5$: the coefficient of that mode in the residual falls below $10^{-10}$ of that of the pair by the middle of the run and stays below $2\%$ of it until the end ($142$ $T$-calls). On the small OT instance the rule alternates between $\alpha_k=0$ and $\alpha_k>0$ ($35\%$ of the steps), with mean $0.047$ against the minimax $0.058$. The two-eigenvalue model is not exact there: the residual is spread over the $18$ real modes of modulus $a$ and the $10$ pairs of modulus $\sqrt a$, and in the second half of the run the pairs carry nearly the same share of the modal coefficients in the filtered and in the unfiltered steps (medians $0.128$ and $0.133$; the correlation between filtering and that share is $-0.35$), so the alternation is not explained by the pairs taking over the residual.

\begin{table}[h]
\centering\scriptsize
\setlength{\tabcolsep}{4pt}
\caption{The parameter chosen by the residual rule in the second half of each run at the default starts (median and mean of $\alpha_k$, share of steps with $\alpha_k>0$), against the reference values of the paper: the closed form~\eqref{eq:alpha-opt} of the dominant pair, the full-spectrum minimax of Corollary~\ref{cor:optimal}, or the full-run grid optimum of Table~\ref{tab:main}. Quad-OT ($50{\times}50$): steps from $T$-call $20{,}000$ on (Figure~\ref{fig:residual-rule}).}
\label{tab:residual-late}
\begin{tabular}{llrrr}
\toprule
Instance & Reference parameter & median $\alpha_k$ & mean $\alpha_k$ & $\alpha_k>0$ \\
\midrule
Power method & $0.4933$ (pair), $0.378$ (minimax) & 0.4933 & 0.4933 & 100\% \\
Markov chain & $0.4865$ (pair) & 0.4865 & 0.4866 & 100\% \\
PageRank & $0.4865$ (pair) & 0.4865 & 0.4858 & 100\% \\
Synthetic $\pi/4$ & $0.4900$ (pair) & 0.4900 & 0.4807 & 98\% \\
Toy linear & $0.1381$ (minimax) & 0.1381 & 0.1381 & 100\% \\
Complex-dominant & $0.4236$ (minimax) & 0.4250 & 0.4250 & 100\% \\
Iris OT & $0.27$ (grid), $0.276$ (diagnostic minimax) & 0.2747 & 0.2725 & 100\% \\
Quad-OT ($50{\times}50$) & $0.15$ (grid), $0.165$ (diagnostic minimax) & -- & 0.1694 & 100\% \\
Quad-OT ($6{\times}5$), warm start & $0.058$ (minimax) & 0.0000 & 0.0466 & 35\% \\
\bottomrule
\end{tabular}
\end{table}

\paragraph{Random starts, transforms, and controls.}
Table~\ref{tab:residual-robust} repeats the rows of Table~\ref{tab:robustness} with the same seeds and adds nonnegative starts for the Markov chain. On the warm-started small OT instance, where Algorithm~\ref{alg:adaptive} is neutral in the median ($1.03\times$, 8 of $20$ runs slower than $T^2$), the rule reaches $1.85\times$ in the median (range $1.81$--$1.90$; spectral $\alpha$: $1.89\times$) and no run is slower than $T^2$. 
On the two random-dual OT rows, where Algorithm~\ref{alg:adaptive} falls back in all forty runs, the medians are $1.33\times$ (range $1.28$--$1.46$) and $1.32\times$ (range $1.19$--$1.40$), above the full-run grid parameter of the default start ($1.18\times$, $1.26\times$). 
On the power-method and synthetic rows ($180$ runs) the median speedups are $8.8$--$78.6\times$, against $4.4$--$12.8\times$ for Algorithm~\ref{alg:adaptive} and $9.0$--$88.2\times$ for the parameter computed from the spectrum; the rule needs a median of $1.02$--$1.20$ times the $T$-calls of the latter. 
In none of these $286$ runs is the rule slower than $T^2$. On the FNE controls ($60$ runs) it is slower than $T^2$ by at most $0.43\%$. 
These random starts also show a failure of Algorithm~\ref{alg:adaptive} that the default starts do not: on the small control it accepts a parameter in 5 of the $20$ warm starts and then needs up to $2.02$ times the $T$-calls of $T^2$ (an acceptance failure of the kind described in Remark~\ref{rem:acceptance-failure}).

\begin{table}[h]
\centering\scriptsize
\setlength{\tabcolsep}{3pt}
\caption{The residual rule on the random starts and similarity transforms of Table~\ref{tab:robustness} (same seeds), on three perturbed-primal and three random-dual starts at $n{=}m{=}200$, and on twenty random starts of the FNE controls $T_{\mathrm{cp}}$. The row Markov chain, $v^0=|\xi|$, which Table~\ref{tab:robustness} does not contain, uses the entrywise absolute value of a Gaussian vector, normalized. ``$\times$'': median per-run speedup over $T^2$, with [min, max] for the rule. ``Slower'': runs needing more $T$-calls than $T^2$, with the largest relative excess in parentheses. ``vs.\ best fixed'': median ratio of the $T$-calls of the rule to those of the best fixed parameter (below $1$: the rule needs fewer). For Algorithm~\ref{alg:adaptive} the number of accepted searches is given as well. The twenty primal starts of the rows Quad-OT ($50{\times}50$) and Iris OT nearly coincide (App.~\ref{app:supp-robustness}).}
\label{tab:residual-robust}
\resizebox{\textwidth}{!}{%
\begin{tabular}{lrr r rll rll}
\toprule
 & & & Best fixed & \multicolumn{3}{c}{Algorithm~\ref{alg:adaptive}} & \multicolumn{3}{c}{Residual rule} \\
\cmidrule(lr){5-7}\cmidrule(lr){8-10}
Row & runs & $T^2$ & $\times$ & $\times$ & accepted & slower & $\times$ [min, max] & slower & vs.\ best fixed \\
\midrule
Quad-OT ($6{\times}5$), warm start & 20 & 6507 & 1.89 & 1.03 & 20/20 & 8/20 ($+2.3\%$) & 1.85 [1.81, 1.90] & 0/20 & 1.02 \\
Quad-OT ($50{\times}50$) & 20 & 33356 & 1.20 & 1.00 & 0/20 & 20/20 ($+0.4\%$) & 1.35 [1.35, 1.35] & 0/20 & 0.88 \\
Iris OT & 20 & 21264 & 1.42 & 1.38 & 20/20 & 0/20 & 1.46 [1.46, 1.47] & 0/20 & 0.97 \\
Power method & 20 & 3249 & 29.81 & 10.51 & 20/20 & 0/20 & 29.00 [25.24, 29.69] & 0/20 & 1.02 \\
Markov chain & 20 & 1652 & 17.15 & 5.64 & 20/20 & 0/20 & 15.30 [14.16, 16.58] & 0/20 & 1.13 \\
Markov chain, $v^0=|\xi|$ & 20 & 1604 & 17.12 & 5.53 & 20/20 & 0/20 & 15.95 [15.17, 16.60] & 0/20 & 1.06 \\
PageRank & 20 & 1662 & 16.84 & 5.64 & 20/20 & 0/20 & 14.85 [13.42, 16.38] & 0/20 & 1.14 \\
Synthetic $\pi/4$ & 20 & 3362 & 17.41 & 8.15 & 20/20 & 0/20 & 14.41 [13.15, 16.81] & 0/20 & 1.20 \\
Toy linear & 20 & 1405 & 9.03 & 4.37 & 20/20 & 0/20 & 8.83 [8.77, 8.87] & 0/20 & 1.03 \\
Complex-dominant & 20 & 2822 & 88.19 & 12.78 & 20/20 & 0/20 & 78.64 [73.06, 84.47] & 0/20 & 1.13 \\
Quad-OT ($50{\times}50$), rand.\ $y^0$ & 20 & 34739 & 1.18 & 1.00 & 0/20 & 20/20 ($+0.5\%$) & 1.33 [1.28, 1.46] & 0/20 & 0.88 \\
Iris OT, rand.\ $y^0$ & 20 & 21564 & 1.26 & 0.99 & 0/20 & 20/20 ($+0.7\%$) & 1.32 [1.19, 1.40] & 0/20 & 0.96 \\
\midrule
Power method, sim.\ transf. & 20 & 3205 & 30.16 & 10.66 & 20/20 & 0/20 & 28.37 [26.41, 30.60] & 0/20 & 1.07 \\
Synthetic $\pi/4$, sim.\ transf. & 20 & 3223 & 17.41 & 8.30 & 20/20 & 0/20 & 15.70 [13.90, 16.90] & 0/20 & 1.11 \\
\midrule
Quad-OT ($200{\times}200$) & 3 & 28904 & -- & 1.00 & 0/3 & 3/3 ($+0.5\%$) & 1.07 [1.07, 1.07] & 0/3 & -- \\
Quad-OT ($200{\times}200$), rand.\ $y^0$ & 3 & 38938 & -- & 1.00 & 0/3 & 3/3 ($+0.4\%$) & 1.06 [1.04, 1.07] & 0/3 & -- \\
\midrule
$T_{\mathrm{cp}}$, Quad-OT ($6{\times}5$) & 20 & 3246 & -- & 0.96 & 5/20 & 20/20 ($+102.2\%$) & 1.00 [1.00, 1.00] & 19/20 ($+0.4\%$) & -- \\
$T_{\mathrm{cp}}$, Quad-OT ($50{\times}50$), rand.\ $y^0$ & 20 & 23461 & -- & 0.99 & 0/20 & 20/20 ($+0.8\%$) & 1.00 [1.00, 1.00] & 20/20 ($+0.2\%$) & -- \\
$T_{\mathrm{cp}}$, Iris OT, rand.\ $y^0$ & 20 & 10400 & -- & 0.99 & 0/20 & 20/20 ($+1.4\%$) & 1.00 [1.00, 1.00] & 20/20 ($+0.2\%$) & -- \\
\bottomrule
\end{tabular}}
\end{table}

\paragraph{New OT instances.}
The rule has no constant that could have been tuned on the instances above, but its form was chosen while looking at them. Table~\ref{tab:residual-heldout} therefore reports $25$ further OT instances with the construction of the Quad-OT instances (new seeds; sizes $50{\times}50$, $40{\times}60$ and $30{\times}30$; $\varepsilon\in\{0.02,0.1\}$). They were generated after the rule had been written down in its two variants, the fit on the stacked residuals and the fit on $\mathbf r_k$ alone, and both variants were run on them; their $T$-call counts differ by at most $0.17\%$ there. The stacked variant was made the default afterward, because of the equal-modulus spectra of Table~\ref{tab:residual-stress} and not because of these instances, and nothing else was changed. 
The rule is faster than $T^2$ on $20$ of them, by up to $38\%$ fewer $T$-calls, and slower on the $5$ instances with $\varepsilon=0.1$, by at most $0.40\%$; on those five no parameter of the grid helps either. 
It needs no more $T$-calls than the best grid parameter, chosen in hindsight, on $20$ of the $25$ instances, and even the best parameter of the grid is slower than $T^2$ on $11$ of the $25$. Algorithm~\ref{alg:adaptive} is slower than $T^2$ on $23$ instances (by up to $17.7\%$). 
The table also shows how much the available gain depends on the instance: on the ten new $50{\times}50$ instances with $\varepsilon=0.02$ the median speedup of the rule is $1.02\times$ (range $1.00$--$1.14$), well below the $1.35\times$ of the $50{\times}50$ instance of Table~\ref{tab:main}, and on the $30{\times}30$ instances it is $1.19\times$ (range $1.05$--$1.61$). Over the $384$ runs of Tables~\ref{tab:residual-default}, \ref{tab:residual-robust} and~\ref{tab:residual-heldout} together ($13$ default starts, $286$ random starts and transforms, $60$ starts of the FNE controls, $25$ new instances) the rule needs fewer $T$-calls than $T^2$ in $316$, the same number in one, and more in $67$, by at most $0.43\%$.

\begin{table}[h]
\centering\scriptsize
\setlength{\tabcolsep}{3pt}
\caption{New OT instances (the Quad-OT construction of App.~\ref{app:repro} with new seeds, sizes, and regularization weights; cold start, residual tolerance $10^{-12}$), generated after the two variants of the rule were written down and before the choice between them (see the text). ``Best grid $\alpha$'': the best fixed parameter of a full-run grid $\{0.05,0.10,\dots,0.45\}$, chosen in hindsight per instance. Speedups over $T^2$ as median [min, max] over the instances of the group; ``$<1$'': instances on which the method needs more $T$-calls than $T^2$ (largest relative excess in parentheses).}
\label{tab:residual-heldout}
\resizebox{\textwidth}{!}{%
\begin{tabular}{lr r ll ll ll r}
\toprule
 & & & \multicolumn{2}{c}{Best grid $\alpha$} & \multicolumn{2}{c}{Algorithm~\ref{alg:adaptive}} & \multicolumn{2}{c}{Residual rule} & Rule $\le$ \\
\cmidrule(lr){4-5}\cmidrule(lr){6-7}\cmidrule(lr){8-9}
Group & inst. & $T^2$ (median) & $\times$ & $<1$ & $\times$ & $<1$ & $\times$ & $<1$ & best grid \\
\midrule
$50{\times}50$, $\varepsilon=0.02$ & 10 & 24093 & 1.01 [0.97, 1.14] & 4 ($+3.1\%$) & 0.99 [0.99, 1.00] & 10 ($+0.7\%$) & 1.02 [1.00, 1.14] & 0 & 9/10 \\
$40{\times}60$, $\varepsilon=0.02$ & 5 & 22554 & 1.05 [0.99, 1.11] & 2 ($+0.7\%$) & 0.99 [0.99, 1.00] & 5 ($+0.7\%$) & 1.06 [1.01, 1.10] & 0 & 4/5 \\
$30{\times}30$, $\varepsilon=0.02$ & 5 & 16526 & 1.21 [1.05, 1.65] & 0 & 0.99 [0.85, 1.22] & 3 ($+17.7\%$) & 1.19 [1.05, 1.61] & 0 & 2/5 \\
$50{\times}50$, $\varepsilon=0.1$ & 5 & 11316 & 0.96 [0.95, 0.96] & 5 ($+5.1\%$) & 0.99 [0.98, 0.99] & 5 ($+2.0\%$) & 1.00 [1.00, 1.00] & 5 ($+0.4\%$) & 5/5 \\
\midrule
All & 25 & 20806 & 1.01 [0.95, 1.65] & 11 ($+5.1\%$) & 0.99 [0.85, 1.22] & 23 ($+17.7\%$) & 1.03 [1.00, 1.61] & 5 ($+0.4\%$) & 20/25 \\
\bottomrule
\end{tabular}}
\end{table}

\paragraph{Stress tests and limitations.}
Table~\ref{tab:residual-stress} applies the rule to linear maps with prescribed spectra and eigenbases of condition number up to $10^4$, and to random matrices. In the first two blocks ($285$ runs) the rule needs at most $2.6\%$ more $T$-calls than $T^2$ in any run, including the rows in which no parameter helps (a real dominant mode, a pair that violates the criterion, pairs at all phases), and on symmetric matrices it coincides with $T^2$ in all twenty runs, in line with part~(iv) of Proposition~\ref{prop:residual-rule}. 
Where a parameter helps, the rule obtains a median of $0.86$ to $1.04$ times the $T$-calls of the full-spectrum minimax parameter over the rows of the first block (it is ahead of it where a real mode limits the stationary optimum, Remark~\ref{rem:variable-limits}), including spectra with two dominant pairs. 
On random nonsymmetric matrices scaled to $\rho=0.99$, where no phase is prescribed, the median speedup is $3.60\times$ for $d=20$ and $1.44\times$ for $d=100$ (minimax parameter: $3.69\times$ and $1.45\times$); on the averaged matrices $\tfrac12(I+A)$ it is $1.03\times$ and $1.00\times$ ($1.03\times$ and $1.00\times$). 
The third block is a construction meant to defeat the rule: a real dominant mode, so that the optimal parameter is zero, together with a rotating pair that is nearly as slow, is only weakly damped by the filter, and carries most of the initial residual, so that a rule which filters while the pair dominates the residual slows the real mode. Its largest loss there is $8.7\%$ of the $T$-calls of $T^2$. This is not a worst case: a random search over $300$ linear maps of this kind (a real dominant mode and one or two rotating pairs of smaller modulus with up to $10^{11}$ times its initial amplitude) found a largest loss of $12.2\%$, a loss above $2\%$ in $2.7\%$ of the maps, and a median ratio to $T^2$ of $1.001$. 
The fourth block targets the two-eigenvalue model itself: when several pairs of exactly equal modulus carry the residual, $T^2$ preserves their proportions, the two estimates need not resemble any of the pairs, and the rule can then return $\alpha_k=0$ in all or almost all steps. This happened in $6$ of $1500$ runs ($0.4\%$), in which the rule needed about as many $T$-calls as $T^2$ (between $1.6\%$ fewer and $0.6\%$ more) although a fixed parameter gains; for each spectrum and conditioning ($100$ runs) the median count of the rule is $1.00$ to $1.08$ times that of the minimax parameter. 
The limitations of the rule are therefore the following. It has a convergence guarantee and no acceleration guarantee. It models the residual by two eigenvalues of $G^2$; when more modes are active the estimates are not eigenvalues, and the gain can be missed (fourth block); the rule then costs about as much as $T^2$. Its speed depends on the modes present in the residual, not on the spectrum alone, so a slow real mode that is not yet visible can be slowed for some time (third block). When a single eigenvalue of $G^2$ carries the residual, the fit is rank deficient and the rule uses one estimate (part~(iii) of Proposition~\ref{prop:residual-rule}): on four maps with one pair at exactly $\theta=\pi/2$, $\rho=0.98$, it needs $8$--$12$ $T$-calls (two unfiltered steps, then the annihilating one; on one of the four maps rounding keeps the fit of full rank for two more steps), against $4$ for the fixed $\alpha^\star$ and $1156$--$1288$ for $T^2$. The rule weighs its two estimates equally, whatever their amplitudes, as long as the second one is above the collinearity tolerance (about $2d$ times the machine precision, relative to the first): on a three-dimensional map with a second eigenvalue at a relative amplitude of only $10^{-12}$ it returns the two-eigenvalue value of~\eqref{eq:res-rule} ($0.262$ and $66$ $T$-calls when the second mode is $0.5$) and no longer annihilates the pair. The reconstruction~\eqref{eq:krylov-triple} is exact for affine maps only; on the normalized power method, started far from the fixed point, the rule returns $\alpha_k=0$ in six of the ten steps that follow the two unfiltered ones. It assumes a deterministic map. The variant that fits the first residuals $\mathbf r_k$ alone changes the counts of Tables~\ref{tab:residual-default}--\ref{tab:residual-heldout} by a median of $0.02\%$ and at most $14.1\%$, and it stalls more often on the equal-modulus spectra ($32$ of $1500$ runs).

\begin{table}[h]
\centering\scriptsize
\setlength{\tabcolsep}{3pt}
\caption{Linear stress tests of the residual rule: maps $z\mapsto Gz$ with $G=PDP^{-1}$, prescribed real block-diagonal $D$, tolerance $10^{-12}$. For the first block, five random starts and eigenbases for each condition number $\kappa(P)\in\{1,10^2,10^4\}$; speedups over $T^2$ are medians over the five runs; the spectra of rows 1, 2 and 4--6 also contain small real eigenvalues that do not affect $\alpha^\star_G$ ($0.6,0.4,0.2$ in row 1; $0.5,0.3,0.1$ in row 2; $0.5,0.3$ in rows 4 and 5; $0.3$ in row 6). ``Fixed'': the full-spectrum minimax parameter of Corollary~\ref{cor:optimal} (it uses the spectrum). ``Slower'': runs of the rule needing more $T$-calls than $T^2$ among all runs of the row, with the largest relative excess. Second block: random matrices scaled to $\rho=0.99$ (ten each; medians). Third block: an adversarial construction, a dominant real mode $\lambda_1$ and a nearly as slow rotating pair, started with the coordinate $10^{-2}/(1-\lambda_1)$ on the real eigenvector and $A\in\{1,10^3,10^6\}$ on the two coordinates of the pair; the entries are the ratios of the $T$-calls of the rule to those of $T^2$ for the three values of $A$. Fourth block: several pairs of equal modulus, $100$ random starts and eigenbases per conditioning (medians); ``stalled'': runs in which the rule needs more than half of the $T$-calls of $T^2$ although the fixed parameter needs fewer than half.}
\label{tab:residual-stress}
\resizebox{\textwidth}{!}{%
\begin{tabular}{lr rrr rrr l}
\toprule
 & & \multicolumn{3}{c}{Fixed $\alpha^\star_G$: $\times$ at $\kappa(P)=$} & \multicolumn{3}{c}{Residual rule: $\times$ at $\kappa(P)=$} & \\
\cmidrule(lr){3-5}\cmidrule(lr){6-8}
Spectrum of $G$ & $\alpha^\star_G$ & $1$ & $10^2$ & $10^4$ & $1$ & $10^2$ & $10^4$ & Slower \\
\midrule
real $0.99$ dominant; pair $0.97e^{\pm i\pi/3}$ & 0.000 & 1.00 & 1.00 & 1.00 & 1.00 & 1.00 & 1.00 & 15/15 ($+0.5\%$) \\
pair $0.95e^{\pm0.15i}$ (criterion fails) & 0.000 & 1.00 & 1.00 & 1.00 & 1.00 & 1.00 & 1.00 & 0/15 \\
pairs $0.99e^{\pm i\pi/3}$, $0.985e^{\pm2i\pi/3}$; reals $0.5$, $0.3$ & 0.378 & 29.94 & 29.75 & 29.53 & 30.33 & 28.09 & 28.97 & 0/15 \\
pair $0.99e^{\pm i\pi/3}$; real $0.95$ & 0.050 & 4.83 & 4.82 & 4.80 & 5.27 & 5.55 & 5.33 & 0/15 \\
pair $0.99e^{\pm i\pi/3}$; real $-0.95$ & 0.050 & 4.46 & 4.76 & 4.75 & 4.45 & 4.82 & 4.79 & 0/15 \\
pair $0.99e^{\pm i\pi/3}$; real $0.985$ & 0.007 & 1.53 & 1.51 & 1.54 & 1.79 & 1.83 & 1.78 & 0/15 \\
pair $0.999e^{\pm0.49i\pi}$; reals $\le0.9$ & 0.086 & 94.48 & 92.90 & 91.70 & 102.79 & 99.62 & 97.84 & 0/15 \\
pair $0.99e^{\pm i\pi/8}$; reals $0.6$, $0.4$ & 0.466 & 4.44 & 4.43 & 4.50 & 4.40 & 4.37 & 4.48 & 0/15 \\
pair $0.99e^{\pm0.9i\pi}$; reals $0.6$, $0.4$ & 0.447 & 3.02 & 3.00 & 3.02 & 3.01 & 2.99 & 3.00 & 0/15 \\
three pairs $0.99e^{\pm i\theta}$, $\theta\in\{\pi/4,\pi/2,3\pi/4\}$ & 0.490 & 17.54 & 17.47 & 17.34 & 17.10 & 16.61 & 16.50 & 0/15 \\
three pairs $0.99e^{\pm i\theta}$, $\theta\in\{0.3,0.6,0.9\}$ & 0.443 & 2.95 & 2.87 & 2.87 & 2.94 & 2.74 & 2.66 & 0/15 \\
four pairs $0.99e^{\pm i\theta}$, $\theta\in\{\pi/5,\dots,4\pi/5\}$ & 0.485 & 11.03 & 11.08 & 10.99 & 10.83 & 10.72 & 10.48 & 0/15 \\
$12$ pairs on $|\lambda|=0.99$, $\theta\in[0.05,\pi-0.05]$ & 0.000 & 1.00 & 1.00 & 1.00 & 1.00 & 1.02 & 1.00 & 5/15 ($+2.6\%$) \\
$8$ pairs $0.997e^{\pm i\theta}$, $\theta\in[0.25,1]$; real $0.994$ & 0.049 & 2.05 & 2.04 & 2.01 & 2.27 & 2.26 & 2.17 & 0/15 \\
proximal point, bilinear game (FNE boundary) & 0.248 & 1.13 & 1.13 & 1.12 & 1.12 & 1.13 & 1.12 & 0/15 \\
\midrule
random general, $d=20$ & 0.128 & \multicolumn{3}{c}{3.69} & \multicolumn{3}{c}{3.60 [1.00, 18.38]} & 2/10 ($+0.2\%$) \\
random general, $d=100$ & 0.079 & \multicolumn{3}{c}{1.45} & \multicolumn{3}{c}{1.44 [0.99, 11.07]} & 1/10 ($+0.8\%$) \\
random symmetric, $d=20$ & 0.000 & \multicolumn{3}{c}{1.00} & \multicolumn{3}{c}{1.00 [1.00, 1.00]} & 0/10 \\
random symmetric, $d=100$ & 0.000 & \multicolumn{3}{c}{1.00} & \multicolumn{3}{c}{1.00 [1.00, 1.00]} & 0/10 \\
random $\tfrac12(I+A)$, $d=20$ & 0.093 & \multicolumn{3}{c}{1.03} & \multicolumn{3}{c}{1.03 [0.99, 3.19]} & 1/10 ($+0.8\%$) \\
random $\tfrac12(I+A)$, $d=100$ & 0.000 & \multicolumn{3}{c}{1.00} & \multicolumn{3}{c}{1.00 [0.98, 1.11]} & 4/10 ($+2.3\%$) \\
\midrule
real $0.99$; pair $0.989e^{\pm0.20i}$ & 0.000 & \multicolumn{3}{c}{--} & 1.005 & 0.883 & 0.801 & 1/3 ($+0.5\%$) \\
real $0.99$; pair $0.989e^{\pm0.12i}$ & 0.000 & \multicolumn{3}{c}{--} & 1.014 & 0.982 & 0.982 & 1/3 ($+1.4\%$) \\
real $0.99$; pair $0.985e^{\pm0.30i}$ & 0.000 & \multicolumn{3}{c}{--} & 1.025 & 1.072 & 0.960 & 2/3 ($+7.2\%$) \\
real $0.999$; pair $0.9985e^{\pm0.10i}$ & 0.000 & \multicolumn{3}{c}{--} & 1.016 & 1.063 & 0.971 & 2/3 ($+6.3\%$) \\
real $0.99$; pair $0.989e^{\pm0.20i}$, $\kappa(P)=10^2$ & 0.000 & \multicolumn{3}{c}{--} & 1.087 & 0.938 & 0.853 & 1/3 ($+8.7\%$) \\
\midrule
four pairs $0.99e^{\pm i\theta}$, $\theta\in\{\pi/5,\dots,4\pi/5\}$ ($100$ runs) & 0.485 & 11.07 & 10.94 & 10.95 & 10.86 & 10.54 & 10.47 & stalled: 2/300 \\
three pairs, $\theta\in\{\pi/4,\pi/2,3\pi/4\}$ ($100$ runs) & 0.490 & 17.57 & 17.36 & 17.34 & 17.12 & 16.46 & 16.41 & stalled: 0/300 \\
three pairs, $\theta\in\{0.3,0.6,0.9\}$ ($100$ runs) & 0.443 & 2.95 & 2.88 & 2.86 & 2.94 & 2.74 & 2.70 & stalled: 1/300 \\
five pairs, $\theta\in\{0.5,1,\dots,2.5\}$ ($100$ runs) & 0.478 & 7.46 & 7.29 & 7.18 & 7.39 & 6.92 & 6.62 & stalled: 0/300 \\
six pairs, $\theta\in\{\pi/7,\dots,6\pi/7\}$ ($100$ runs) & 0.473 & 5.79 & 5.72 & 5.72 & 5.71 & 5.58 & 5.51 & stalled: 3/300 \\
\bottomrule
\end{tabular}}
\end{table}

\subsection{The residual rule on larger problems and public data}
\label{app:supp-real}

Algorithm~\ref{alg:residual} is applied, unchanged and with nothing tuned, to five families of fixed-point maps that were not designed for the filter (Table~\ref{tab:real-summary}): heavy ball and Nesterov's method for logistic regression and Douglas--Rachford splitting for the LASSO on three LIBSVM data sets~\citep{chang2011libsvm}, PageRank on four directed graphs of the SNAP collection~\citep{leskovec2014snap} with up to $875{,}713$ nodes, optimal transport between MNIST digits~\citep{lecun1998gradient}, and Douglas--Rachford splitting for basis pursuit on random sensing matrices, a synthetic family whose spectrum lies on the boundary of the FNE disk. The public data are used as distributed (graph nodes relabeled to consecutive indices, class labels mapped to $\pm1$, MNIST pairs formed from the first training images of each digit). Two questions are asked: does the rule obtain a gain where the Jacobian spectrum predicts one, and what does it cost where the theory rules a gain out? ``Predicted'' is the asymptotic speedup $\log q(\alpha)/\log\rho^2$ of the minimax parameter of Corollary~\ref{cor:optimal} on the exact Jacobian spectrum at the computed solution. Over the $100$ runs ($90$ on public data, $10$ on the random basis-pursuit instances) the rule needs fewer $T$-calls than $T^2$ in $28$, the same number in $45$, and more in $27$, by at most $1.63\%$. It needs fewer $T$-calls in all $22$ runs for which the Jacobian spectrum predicts a gain ($12$ momentum runs and the $10$ basis-pursuit runs) and exactly as many as $T^2$ in $29$ of the $30$ PageRank and LASSO runs, where the theory rules out a gain. Algorithm~\ref{alg:adaptive}, run with its defaults, needs more $T$-calls than $T^2$ in $93$, by up to $137\%$; the rule needs fewer $T$-calls than Algorithm~\ref{alg:adaptive} in $97$ runs and the same number in the other $3$.

\begin{table}[h]
\centering\scriptsize
\setlength{\tabcolsep}{4pt}
\caption{The residual rule, untuned, on five families of maps: logistic regression and the LASSO on three LIBSVM sets, basis pursuit on ten random instances, optimal transport between six pairs of MNIST digits (with and without extrapolation), and PageRank on four SNAP graphs. ``Predicted gain'': asymptotic speedup of the minimax parameter on the Jacobian spectrum at the computed solution, or ``none'' where Theorem~\ref{thm:ns} rules out a gain (--: not computed; for the momentum maps it exceeds $2\%$ in $8$ of the $12$ runs). ``Fewer'', ``same'', ``more'': runs in which the rule needs fewer, the same number of, or more $T$-calls than $T^2$; ``gain'': largest ratio of the $T$-calls of $T^2$ to those of the rule; ``excess'': largest excess of the rule over $T^2$. In the columns ``gain'' and ``excess'', --: no such run. Last column: runs in which Algorithm~\ref{alg:adaptive} needs more $T$-calls than $T^2$, with its largest excess.}
\label{tab:real-summary}
\begin{tabular}{lrl rrrrr r}
\toprule
 & & & \multicolumn{5}{c}{rule vs.\ $T^2$} & Alg.~\ref{alg:adaptive} \\
\cmidrule(lr){4-8}
Map & Runs & Predicted gain & fewer & same & more & gain & excess & more (excess) \\
\midrule
Heavy ball and Nesterov's method & 48 & in 12 runs, up to $7.30\times$ & 14 & 16 & 18 & $7.66\times$ & $1.63\%$ & 44 ($108\%$) \\
Douglas--Rachford, basis pursuit & 10 & $1.13\times$, the cap $B(\rho)$ & 10 & 0 & 0 & $1.12\times$ & -- & 10 ($45\%$) \\
PDHG for OT, both maps & 12 & -- & 4 & 0 & 8 & $1.06\times$ & $0.67\%$ & 12 ($84\%$) \\
PageRank & 12 & none & 0 & 12 & 0 & -- & -- & 9 ($113\%$) \\
Douglas--Rachford, LASSO & 18 & none & 0 & 17 & 1 & -- & $0.22\%$ & 18 ($137\%$) \\
\midrule
All & 100 &  & 28 & 45 & 27 & $7.66\times$ & $1.63\%$ & 93 ($137\%$) \\
\bottomrule
\end{tabular}
\end{table}

\paragraph{Where the spectrum predicts a gain.}
\emph{Momentum methods.} Lookahead wraps an arbitrary inner optimizer, and \citet{zhang2019lookahead} observe numerically, for classical momentum on a quadratic and $k=20$, that it helps in the under-damped regime (App.~\ref{app:related}). For $k=2$, and with the momentum state interpolated together with the iterate (the filter acts on $(x_k,x_{k-1})$; \citet{zhang2019lookahead} maintain the state), the criterion gives the exact condition. On a quadratic with Hessian eigenvalues $h\in[\mu,L]$, heavy ball~\citep{polyak1964} with step $\eta$ and momentum $\beta$ is a linear map on $(x_k,x_{k-1})$ whose eigenvalues are the roots of $\lambda^2-(1+\beta-\eta h)\lambda+\beta=0$. For $(1-\sqrt\beta)^2<\eta h<(1+\sqrt\beta)^2$ the mode is under-damped and its eigenvalues are $\sqrt\beta\,e^{\pm i\theta_h}$ with $\cos\theta_h=(1+\beta-\eta h)/(2\sqrt\beta)$; otherwise they are real and the larger modulus is at least $\sqrt\beta$. Hence a gain requires all modes to be under-damped, every eigenvalue is then dominant with $\rho^2=\beta$, and the condition $\cos2\theta_h<\beta$ of Theorem~\ref{thm:ns} for all $h$ reads
\begin{equation}\label{eq:hb-criterion}
1+\beta-\sqrt{2\beta(1+\beta)}\;<\;\eta\mu\qquad\text{and}\qquad\eta L\;<\;1+\beta+\sqrt{2\beta(1+\beta)} ,
\end{equation}
which implies under-damping of all modes. The left bound is $\tfrac12(1-\beta)+O((1-\beta)^2)$: with $\eta=1/L$ the filter improves heavy ball iff, to first order, $\kappa(1-\beta)<2$ with $\kappa=L/\mu$, that is, when the momentum is far above the value suited to the conditioning ($\kappa<20$ for $\beta=0.9$, $\kappa<200$ for $\beta=0.99$). Table~\ref{tab:real-momentum} tests this on $\ell_2$-regularized logistic regression, $f(x)=\frac1N\sum_i\log(1+e^{-y_ia_i^\top x})+\frac\lambda2\|x\|^2$, with heavy ball and with Nesterov's method~\citep{nesterov1983} run with a constant momentum coefficient, both with step $1/L$, $L=\lambda+\|A\|^2/(4N)$; here $\kappa:=L/\lambda$ is the quantity $1/(\eta\mu)$ of~\eqref{eq:hb-criterion}, because $\lambda$ is the smallest Hessian eigenvalue at the solution in all runs, and $L$ bounds the largest one from above. In the $8$ runs for which the spectrum at the solution predicts a gain of more than $2\%$, the rule is $1.05$--$7.66\times$ faster than the plain method, between $1.00$ and $1.16$ times the predicted asymptotic value; these include heavy ball with $\beta=0.99$ at $\kappa\le27$ ($2.6$--$7.7\times$). The gains are relative to a method with over-estimated momentum: for heavy ball with $\beta=0.99$ the rule removes $68$--$96\%$ of the excess $T$-calls over $\beta=0.9$ when $\kappa\le27$, $2$--$32\%$ for $\kappa$ between $67$ and $260$, and nothing for $\kappa$ between $662$ and $2587$, where it needs up to $0.9\%$ more $T$-calls; for $\kappa\ge6613$ the method with $\beta=0.99$ is the faster of the two. It does not improve a well-tuned method, for which~\eqref{eq:hb-criterion} fails.

\emph{Douglas--Rachford splitting for basis pursuit.} Douglas--Rachford splitting is FNE, so the rule converges globally (Proposition~\ref{prop:residual-rule}) and its gain is capped by Proposition~\ref{prop:fne-cap}. For basis pursuit~\citep{chen1998atomic}, $\min\|x\|_1$ subject to $Ax=b$, both functions are polyhedral, and the iteration is known to converge linearly eventually, at a rate given by principal angles~\citep{demanet2016eventual}. At a fixed point with a nondegenerate solution the Jacobian is $G=\tfrac12\bigl(I+(2P-I)(2D-I)\bigr)$, with $P$ the orthogonal projector onto the null space of $A$ and $D$ the diagonal projector onto the support: $G$ is normal and all its eigenvalues lie on the circle $|\lambda-\tfrac12|=\tfrac12$, the boundary of the FNE disk and the extremal case of Proposition~\ref{prop:fne-cap}. This is the two-projector structure for which \citet[Theorem~2.2]{poon2019trajectory} show, for ADMM (Douglas--Rachford splitting on the dual) and locally polyhedral functions, that the iteration is eventually governed by a normal matrix with eigenvalues $\cos\theta_j\,e^{\pm i\theta_j}$. On ten random instances ($A\in\mathbb R^{128\times512}$ Gaussian, $12$ nonzeros, threshold $1$) the computed non-unit eigenvalues lie on that circle within $10^{-14}$. The eigenvalue $1$ has multiplicity $116$ (the fixed point is not unique), so Assumption~\ref{assump:local} fails as on the large OT instances; the residual lies in the orthogonal complement of that eigenspace, which is invariant, and Proposition~\ref{prop:fne-cap} applies there with $\rho$ the largest modulus of the other eigenvalues, $\rho\in[0.919,0.932]$. The non-unit spectrum predicts a speedup of $1.132$--$1.133\times$, equal to the cap $B(\rho)$ to four digits: these maps attain Proposition~\ref{prop:fne-cap}. The measured speedup of the complete run, which includes the phase before the support is identified, is $1.03$--$1.12\times$ (median $1.09$), and no run is slower.

\begin{table}[h]
\centering\scriptsize
\setlength{\tabcolsep}{2.6pt}
\caption{Momentum methods on $\ell_2$-regularized logistic regression (LIBSVM sets; zero start; residual of the iteration map $\le10^{-10}$; $T$-calls are gradient evaluations). ``$\times$'': $T$-calls of the plain method ($T^2$) divided by those of the rule; ``pred.'': asymptotic speedup of the minimax parameter on the exact Jacobian spectrum at the computed solution ($1.00$: no parameter helps). HB: heavy ball; NAG: Nesterov's method with constant momentum.}
\label{tab:real-momentum}
\resizebox{\textwidth}{!}{%
\begin{tabular}{llr rrrr rrrr rr rr}
\toprule
 & & & \multicolumn{4}{c}{HB, $\beta=0.9$} & \multicolumn{4}{c}{HB, $\beta=0.99$} & \multicolumn{2}{c}{NAG, $\beta=0.9$} & \multicolumn{2}{c}{NAG, $\beta=0.99$} \\
\cmidrule(lr){4-7}\cmidrule(lr){8-11}\cmidrule(lr){12-13}\cmidrule(lr){14-15}
Data set & $\lambda$ & $\kappa$ & $T^2$ & rule & $\times$ & pred. & $T^2$ & rule & $\times$ & pred. & $\times$ & pred. & $\times$ & pred. \\
\midrule
mushrooms ($8124{\times}112$) & $10^{-1}$ & 27 & 420 & 416 & 1.01 & 1.00 & 4328 & 1674 & 2.59 & 2.41 & 0.99 & 1.00 & 1.05 & 1.06 \\
 & $10^{-2}$ & 260 & 430 & 430 & 1.00 & 1.00 & 4456 & 4356 & 1.02 & 1.00 & 1.00 & 1.00 & 1.00 & 1.00 \\
 & $10^{-3}$ & 2587 & 4006 & 4006 & 1.00 & 1.00 & 4536 & 4552 & 1.00 & 1.00 & 1.00 & 1.00 & 1.00 & 1.00 \\
 & $10^{-4}$ & 25863 & 37904 & 37904 & 1.00 & 1.00 & 4574 & 4576 & 1.00 & 1.00 & 1.00 & 1.00 & 1.00 & 1.00 \\
\midrule
a9a ($32{,}561{\times}123$) & $10^{-1}$ & 17 & 422 & 386 & 1.09 & 1.01 & 4424 & 1068 & 4.14 & 3.56 & 0.99 & 1.00 & 1.08 & 1.08 \\
 & $10^{-2}$ & 158 & 430 & 430 & 1.00 & 1.00 & 4456 & 3824 & 1.17 & 1.01 & 1.00 & 1.00 & 1.00 & 1.00 \\
 & $10^{-3}$ & 1573 & 2348 & 2350 & 1.00 & 1.00 & 4486 & 4518 & 0.99 & 1.00 & 1.00 & 1.00 & 0.99 & 1.00 \\
 & $10^{-4}$ & 15720 & 20146 & 20148 & 1.00 & 1.00 & 4510 & 4524 & 1.00 & 1.00 & 1.00 & 1.00 & 0.99 & 1.00 \\
\midrule
w8a ($49{,}749{\times}300$) & $10^{-1}$ & 8 & 428 & 302 & 1.42 & 1.27 & 4426 & 578 & 7.66 & 7.30 & 1.01 & 1.01 & 1.10 & 1.11 \\
 & $10^{-2}$ & 67 & 440 & 442 & 1.00 & 1.00 & 4422 & 3132 & 1.41 & 1.33 & 1.00 & 1.00 & 1.00 & 1.01 \\
 & $10^{-3}$ & 662 & 996 & 996 & 1.00 & 1.00 & 4652 & 4696 & 0.99 & 1.00 & 1.00 & 1.00 & 1.00 & 1.00 \\
 & $10^{-4}$ & 6613 & 10702 & 10702 & 1.00 & 1.00 & 4674 & 4750 & 0.98 & 1.00 & 1.00 & 1.00 & 1.00 & 1.00 \\
\bottomrule
\end{tabular}}
\end{table}

\paragraph{Where the theory rules out a gain.}
\emph{PageRank.} The PageRank iteration of \citet{brin1998anatomy}, in the normalized form $x\leftarrow dPx+(1-d)\mathbf 1/n$ with $P$ the column-stochastic transition matrix of the graph in which the mass of dangling nodes is spread uniformly, is an affine map whose Jacobian on the sum-zero subspace has the eigenvalues $d\lambda$, where $\lambda$ runs over the spectrum of $P$ with one copy of the eigenvalue $1$ removed. If the chain has $c\ge2$ closed classes (the terminal strongly connected components of the graph that contain no dangling node; if there is none, the chain is irreducible), $P$ has the eigenvalue $1$ with multiplicity $c$, so the map has the real dominant eigenvalue $d$ with multiplicity $c-1$, and Theorem~\ref{thm:ns} rules out any gain. This is the situation of three of the four graphs (soc-Epinions1, web-Stanford and web-Google, with $75{,}879$, $281{,}903$ and $875{,}713$ nodes and $c=330$, $2231$ and $4845$); on the fourth, wiki-Vote ($7115$ nodes), the chain has one closed class and the largest subdominant eigenvalue of $P$ is real ($0.59$), with the same conclusion. For $d\in\{0.85,0.95,0.99\}$, from the uniform start and to residual $10^{-12}$, the rule needs exactly the $T$-calls of the power iteration in all twelve runs ($34$ to $2058$); in wall-clock time its arithmetic makes a step $2.0$ times as long on the largest graph (App.~\ref{app:supp-residual}), so here the rule only costs. Algorithm~\ref{alg:adaptive} falls back as well; its search costs $140$ $T$-calls on the three larger graphs (at $d=0.85$ it needs $2.08$--$2.13$ times the $T$-calls of the power iteration), and on wiki-Vote the iteration ends within the burn-in. The $15$-node instance of Table~\ref{tab:main}, a three-cluster cycle with the dominant pair $0.98e^{\pm2\pi i/3}$, is thus not representative of web graphs.

\emph{Douglas--Rachford splitting for the LASSO.} For the LASSO~\citep{tibshirani1996regression}, $\min\frac1{2N}\|Ax-y\|^2+\lambda\|x\|_1$, one function is smooth, and the spectrum can then be real (\citealp[Proposition~2.4]{poon2019trajectory}, for ADMM). On the three LIBSVM sets with $\lambda\in\{0.1,0.01\}\lambda_{\max}$ and three values of the proximal parameter, the dominant non-unit eigenvalue of the Jacobian at the solution is real in $17$ of the $18$ runs and is a pair that violates the criterion in the remaining one, so no parameter helps (in $5$ of the runs the Jacobian has one unit eigenvalue, so that Assumption~\ref{assump:local} fails there as well and the statement concerns the non-unit spectrum); the rule needs exactly the $T$-calls of $T^2$ in $17$ runs, among them the one with the complex pair, and $0.22\%$ more ($928$ against $926$) in one.

\emph{Momentum runs with a predicted gain of at most $2\%$.} In the $36$ runs of Table~\ref{tab:real-momentum} in which the predicted gain is zero the rule needs more $T$-calls than the plain method in $18$, by at most $1.63\%$, the same number in $16$, and fewer in $2$; in the $4$ runs with a predicted gain between $0.7\%$ and $1.4\%$ it needs fewer $T$-calls in all four (ratios $1.00$--$1.17$).

\paragraph{Optimal transport between MNIST digits.}
The OT experiment of Section~\ref{sec:exp-pdhg} is repeated for six pairs of MNIST digits pooled to $14{\times}14$ pixels (supports of $32$ to $68$ pixels, the pixel masses as marginals, the same $\varepsilon=0.02$ and stepsizes, residual $\le10^{-12}$). On the map without extrapolation the rule needs fewer $T$-calls than $T^2$ on four pairs, by up to $5.3\%$, and more on two, by at most $0.7\%$, a small effect as on the new OT instances of Table~\ref{tab:residual-heldout}; Algorithm~\ref{alg:adaptive} accepts a parameter on five of the six pairs and then needs up to $84\%$ more $T$-calls than $T^2$. On the extrapolated Chambolle--Pock control the rule costs $4$ to $8$ $T$-calls (at most $0.04\%$). As in Section~\ref{sec:exp-pdhg}, the extrapolated map is the faster iteration: on all six pairs it needs fewer $T$-calls than the rule on the map without extrapolation.

\subsection{Which results the theory certifies}
\label{app:supp-scope}

Table~\ref{tab:scope} separates the instances on which the assumptions of the local theory were verified from those reported as empirical. For the former it compares the asymptotic $T$-call speedup $\log q(\alpha)/\log\rho^2$ predicted from the spectrum at the best fixed $\alpha$ of Table~\ref{tab:main} with the measured ratio of $T$-calls of $T^2$ and of fixed-$\alpha$ PAPF; the two agree within $5\%$ on six instances; on the complex-dominant instance, which fixed-$\alpha$ PAPF solves in $16$ steps, they are $97$ and $87$. On the two $50{\times}50$ OT instances and at $n{=}m{=}200$ Assumption~\ref{assump:local} fails (unit eigenvalues from non-unique duals), and the theory serves as a diagnostic on the non-unit spectrum only (App.~\ref{app:ot-diagnostics}). The search of Algorithm~\ref{alg:adaptive} is supported by conditional statements (Propositions~\ref{prop:ratio-consistency} and~\ref{prop:finite-window}), and all its results are empirical. For the residual rule of Section~\ref{sec:adaptive}, Proposition~\ref{prop:residual-rule} covers convergence and the exact two-eigenvalue case; its speed in all other cases is empirical. On the maps of App.~\ref{app:supp-real} the predictions are computed from the Jacobian spectrum at the solution (momentum maps; Douglas--Rachford maps, on the non-unit spectrum, since Assumption~\ref{assump:local} fails for basis pursuit and in five of the LASSO runs) or from the closed classes of the chain (PageRank).

\begin{table}[h]
\centering\scriptsize
\setlength{\tabcolsep}{3pt}
\caption{Scope of the theoretical statements per instance. ``Predicted'': $\log q(\alpha)/\log\rho^2$ at the best fixed $\alpha$ of Table~\ref{tab:main} (the parameter that was run; for the first three rows and the small OT instance, the minimax on a grid of step $10^{-3}$), from the computed spectrum; ``measured'': ratio of the $T$-calls of $T^2$ and of fixed-$\alpha$ PAPF in Table~\ref{tab:main}.}
\label{tab:scope}
\begin{tabular}{lp{6.4cm}rr}
\toprule
Instance & Status of the assumptions & Predicted & Measured \\
\midrule
Toy linear & affine map; hold & 9.188 & 9.000 \\
Complex-dominant & affine map; hold & 97.19 & 87.44 \\
Power method & normalized power map, Theorem~\ref{thm:pm-papf}; hold & 31.26 & 30.20 \\
Markov chain & same & 17.66 & 17.31 \\
PageRank & same & 17.66 & 16.83 \\
Synthetic $\pi/4$ & same & 17.75 & 17.20 \\
Quad-OT ($6{\times}5$), warm start & locally affine at $z^\star$; strict complementarity, connected active graph, and $\rho(G)<1$ verified (Table~\ref{tab:ot-diagnostics}) & 1.883 & 1.907 \\
$T_{\mathrm{cp}}$ (FNE controls) & FNE; real dominant modes on the small instance & no gain & none (best $\alpha=0$) \\
\midrule
Quad-OT ($50{\times}50$) & Assumption~\ref{assump:local} fails ($40$ unit eigenvalues); empirical & -- & 1.20 \\
Iris OT & Assumption~\ref{assump:local} fails ($36$ unit eigenvalues); empirical & -- & 1.42 \\
Quad-OT ($200{\times}200$) & Assumption~\ref{assump:local} fails ($75$ unit eigenvalues); criterion fails on $19$ pairs of the non-unit spectrum; empirical & no asymptotic gain & 1.085 at $10^{-10}$ \\
\bottomrule
\end{tabular}
\end{table}

\end{document}